\documentclass{amsart}

\usepackage[mathscr]{eucal}
\usepackage{amsmath}
\usepackage{amsthm}
\usepackage{amssymb}
\usepackage{mathtools}
\usepackage{enumitem}
\usepackage{tikz-cd}
\usepackage{array}
\usepackage{float}
\usepackage{booktabs}
\usepackage[colorlinks, bookmarks=true]{hyperref}
\numberwithin{equation}{section}
\newtheorem{theorem}{Theorem}[section]
\newtheorem{corollary}[theorem]{Corollary}
\newtheorem{lemma}[theorem]{Lemma}
\newtheorem{proposition}[theorem]{Proposition}
\theoremstyle{definition}
\newtheorem{definition}[theorem]{Definition}
\newtheorem{construction}[theorem]{Construction}
\newtheorem{example}[theorem]{Example}
\newtheorem{remark}[theorem]{Remark}

\newcommand{\thistheoremname}{}
\theoremstyle{plain}
\newtheorem*{genericthm*}{\thistheoremname}
\newenvironment{namedthm*}[1]
  {\renewcommand{\thistheoremname}{#1}%
   \begin{genericthm*}}
  {\end{genericthm*}}
\newcommand{\blank}{\hspace{0.04cm} \rule{2.4mm}{.4pt} \hspace{0.04cm} }

\DeclareMathOperator{\Ker}{\mathrm{Ker}}
\DeclareMathOperator{\Cok}{\mathrm{Coker}}
\DeclareMathOperator{\Hom}{\mathrm{Hom}}
\DeclareMathOperator{\Ext}{\mathrm{Ext}}
\DeclareMathOperator{\Tor}{\mathrm{Tor}}
\DeclareMathOperator{\Imr}{\mathrm{Im}}
\DeclareMathOperator{\id}{\mathrm{id}}

\newcommand{\Z}{\mathbb{Z}}
\newcommand{\Q}{\mathbb{Q}}
\newcommand{\ab}{\mathbf{Ab}}
\newcommand{\free}{\mathbf{Free}}
\newcommand{\lra}{\longrightarrow}

\newcommand{\cM}{\mathcal{M}}
\newcommand{\cW}{\mathcal{W}}
\newcommand{\cI}{\mathcal{I}}
\newcommand{\cJ}{\mathcal{J}}
\newcommand{\cC}{\mathcal{C}}
\newcommand{\Ho}{\mathrm{Ho}}
\newcommand{\ov}[1]{\overline{#1}}

\makeatletter
\@namedef{subjclassname@2020}{\textup{2020} Mathematics Subject Classification}
\makeatother

\begin{document}

\title[Deconstructing Auslander's formulas, II]{Deconstructing Auslander's formulas, II. Universal coefficients in homotopy theory and homological algebra}

\author{Alex Martsinkovsky}
\address{Mathematics Department\\
Northeastern University\\
Boston, MA 02115, USA}
\email{a.martsinkovsky@northeastern.edu}
\thanks{The author was supported in part by the Shota Rustaveli National Science Foundation of Georgia Grants NFR-18-10849 and FR-24-8249.}

\date{December 30, 2026}


\begin{abstract}
Part~I of this series associated with every additive functor fundamental sequences tying together its derived functors, satellites, and stabilizations, and used them to free Auslander's formulas from the finitely presented setting. An unexpected byproduct was a new approach to universal coefficient theorems. In the present paper, we show that these sequences explain when such theorems are functorial in the coefficients, when they split naturally, and what obstructs both. For homotopy groups with coefficients, Hilton's universal coefficient sequence becomes the first row of the right fundamental sequence of $\pi_{n}(\blank;B)$ on the homotopy category of Moore spaces. This explains Hilton's non-unique induced homomorphisms through the Hopf map, and shows that the theorem descends to abelian groups, and the sequence splits naturally, precisely when composition with the Hopf map factors through an injective group. Following Fuchs and Shvarts, we prove the dual, Tor-type theorem for the stable homotopy of $M(G,n) \wedge X$, whose descent criterion is a phantom condition in the sense of Herzog. For the homology of a flat complex with flat boundaries over an arbitrary ring, the universal coefficient sequence splits naturally if and only if its $k$-invariant is pure, equivalently, a composite of two phantom maps in the derived category. In shape homology, the fundamental sequences remain exact where the traditional universal coefficient formula fails, and the failure is that of the coefficient functors to preserve infinite direct sums. Finally, we show that fundamental sequences retain information that spectral sequences discard: for an acyclic complex of projectives, a universal coefficient spectral sequence in the derived category has a zero target, while the fundamental sequences recover the cohomology of the $\Hom$ complex; for a complete resolution, this gives Tate cohomology in all degrees.
\end{abstract}

\maketitle
\newpage
\tableofcontents

\section{Introduction}\label{S:intro}

\subsection{The idea in brief}\label{SS:intro-idea}
This subsection is written for any mathematician; Subsection~\ref{SS:intro-results} states the results in technical terms.

Every topologist and every algebraist knows the universal coefficient theorem: for a complex~$\mathbf{C}$ of free abelian groups and an abelian group~$G$, there is a short exact sequence
\[
0 \lra H_{n}(\mathbf{C}) \otimes G \lra H_{n}(\mathbf{C} \otimes G) \lra \Tor\big(H_{n-1}(\mathbf{C}), G\big) \lra 0,
\]
natural in~$\mathbf{C}$ and~$G$, which splits, although not naturally in~$\mathbf{C}$; a dual sequence, with $\Hom$ and~$\Ext$, computes cohomology. Many other results bear the same name: Hilton's theorem for homotopy groups with coefficients, the theorem of Rosenberg and Schochet in $KK$-theory~\cite{RS}, and formulas for homology theories in shape theory, among others. Yet there is no generally accepted definition of a universal coefficient theorem. The name records a resemblance between results established in different settings, typically that the outer terms of an exact sequence look like $\Hom$ and $\Ext$, or tensor products and $\Tor$, of suitable invariants, rather than their identification with a common intrinsic construction. Without a definition, it is not even clear what it means for such a theorem to fail, although some do (Section~\ref{S:shape}).

In Part~I of this series~\cite{Dec}, we associated with an additive functor four long sequences, its \emph{fundamental sequences}, which tie together its derived functors, its satellites, and its stabilizations; the stabilizations measure the difference between the functor and its zeroth derived functors. Their primary purpose was to free Auslander's formulas from the finitely presented setting: for Hom and tensor functors on finitely presented modules, they recover Auslander's formulas, but they hold for arbitrary rings and modules. An unexpected byproduct was a new approach to universal coefficient theorems: those for the homology and cohomology of complexes appeared there as first rows of fundamental sequences.

This suggests a definition. Following Grothendieck's dictum ``assume less and prove more''\footnote{The slogan belongs to mathematical folklore; the author learned it from the late Jan Strooker. Its documented form is a recollection of Murre: speaking of the earlier work on the Picard variety, Grothendieck said that its authors ``made too strong assumptions and tried to prove too little'', and that he ``would make less assumptions and prove more''~\cite[reprint, p.~59]{Pe}.}, we take the coefficient functor itself, such as $G \mapsto H_{n}(\mathbf{C} \otimes G)$, as the primary object. In the sense of this series, a universal coefficient theorem \emph{is} a fundamental sequence of ours, namely, the fundamental sequence of a functor regarded as a functor of the coefficients. The textbook universal coefficient theorems, and their many traditional variants, are fragments of fundamental sequences, and a fragment may or may not be exact. The fundamental sequences themselves exist for every additive functor and are exact for half-exact functors; in this sense, they are universal coefficient theorems without any assumptions on the functor~\cite{Dec}. The familiar short exact sequences with $\Hom$ and $\Ext$, or tensor products and $\Tor$, of homology modules are their first rows.

In the present paper, we show that this point of view does more than produce universal coefficient theorems: it explains them. Each term of the first row acquires an intrinsic meaning, and this answers three questions that a universal coefficient theorem by itself leaves open. Is its middle term a functor of the coefficients at all? Does the sequence split naturally in the coefficients? And what obstructs both?

\enlargethispage{2\baselineskip}
Here is the guiding example. For a space~$B$, an abelian group~$G$, and $n \geq 3$, the homotopy groups with coefficients $\pi_{n}(G;B)$ consist of the homotopy classes of maps into~$B$ from the Moore space $M(G,n)$, a space whose only nonzero reduced homology group is~$G$, in degree~$n$. Hilton's universal coefficient theorem gives a short exact sequence
\[
0 \lra \Ext(G, \pi_{n+1}B) \lra \pi_{n}(G;B) \lra \Hom(G, \pi_{n}B) \lra 0.
\]
Surprisingly, $\pi_{n}(G;B)$ is not, in general, a functor of~$G$: a homomorphism of groups is induced by a map of Moore spaces, but not by a unique one, and different choices can act differently on $\pi_{n}(G;B)$. We show that $\pi_{n}(\blank;B)$ is a functor of the coefficient group precisely when composition with the Hopf map, a homomorphism $\pi_{n}(B) \otimes \Z/2 \to \pi_{n+1}(B)$, factors through an injective group, and that this happens precisely when Hilton's sequence splits naturally (Theorem~C). The obstruction is a single, explicit invariant of~$B$.

The same principle governs the other instances treated here. For the homology of a complex over an arbitrary ring, the universal coefficient sequence splits naturally in the coefficients precisely when the $k$-invariant of the complex is a pure extension (Theorem~E). For homology theories in shape theory, the traditional formula fails for infinitely generated coefficient groups, as Prasolov showed~\cite{Pr}, whereas the fundamental sequences remain exact; the failure is that of the coefficient functors to preserve infinite direct sums (Section~\ref{S:shape}). Finally, fundamental sequences retain information that spectral sequences discard: for a complete resolution, a universal coefficient spectral sequence in the derived category has a zero target, while the fundamental sequences recover Tate cohomology in all degrees (Section~\ref{S:spectral}).

\emph{How to read this paper.} Section~\ref{S:recollections} recalls the basic constructions of Part~I. Readers interested mainly in homotopy theory may continue with Sections~\ref{S:Moore}--\ref{S:phantoms}, on Moore spaces, Hilton's theorem, its dual, and phantom maps; readers interested mainly in homological algebra may go from Section~\ref{S:recollections} directly to Sections~\ref{S:homology-UCT}--\ref{S:spectral}, referring back where needed. Subsection~\ref{SS:intro-results} gives a detailed overview of the results and compares our approach with other general frameworks.

\subsection{Overview of the results}\label{SS:intro-results}
Substantial general frameworks for universal coefficient theorems have been developed in triangulated categories by Christensen~\cite{Ch} and by Meyer and Nest~\cite{MN, Me2}, using projective classes and homological ideals. They yield universal coefficient spectral sequences. If an object~$A$ has a projective resolution of length one relative to a homological ideal~$\mathcal{J}$, and there are no nonzero morphisms from~$A$ to $\mathcal{J}$-contractible objects, they also yield natural short exact sequences for arbitrary homological and cohomological functors and for morphism groups~\cite[Theorem~66]{MN}; this contains the universal coefficient theorem of Rosenberg and Schochet~\cite{RS}, and, applied to the derived category of abelian groups, the textbook universal coefficient theorems for complexes. Their sequence for a homological functor~$F$, namely $0 \to L_{0}F_{*}(A) \to F_{*}(A) \to L_{1}F_{*-1}(A) \to 0$, with relative derived functors~$L_{i}$, has the same shape as the first rows of our fundamental sequences, for instance in Theorem~\ref{T:shape-UCT}. The point of departure of this series is different: we take the coefficient functor itself as the primary object (Subsection~\ref{SS:intro-idea}) and associate with it sequences that link its derived functors, its satellites, and its stabilizations. No triangulated structure and no choice of an ideal is needed, the sequences exist without any hypothesis on projective dimensions, they apply to functors that do not pass through a derived category (Proposition~\ref{P:acyclic-complex}), and they explain why a traditional formula fails (Section~\ref{S:shape}).

Once a universal coefficient sequence is recognized as the first row of a fundamental sequence, each of its terms acquires an intrinsic meaning. The ``Hom'' or ``tensor'' term is a zeroth derived functor, and the ``Ext'' or ``Tor'' term is a stabilization. In each instance treated here, the answers to the three questions of Subsection~\ref{SS:intro-idea} are read off the fundamental sequence, and the obstruction turns out to be a single explicit invariant: composition with the Hopf map in homotopy theory, and the non-pure part of a $k$-invariant in algebra.

The mechanism comes entirely from the formalism of Part~I. The outer terms of the universal coefficient sequences considered here are computed from the values of the functors on projectives, or on whatever plays their role, and they therefore depend only on the coefficients; the middle term need not. When the middle term fails to be a functor of the coefficients, the failure is the action of an ideal of morphisms that the outer terms do not see, and this action passes through the outer terms (Lemma~\ref{L:ideal-action}). Natural splitting, on the other hand, is decided by the homological nature of the outer terms in a category of functors. A representable functor is projective, and the Yoneda lemma splits the sequence. A tensor functor is, in general, not injective, and the splitting must come instead from splitting the object being tensored, as far as the coefficient functor can see it; the obstruction is a $k$-invariant.

\smallskip

\textbf{Homotopy groups with coefficients}. Our first instance is the universal coefficient theorem for homotopy groups with coefficients. Let $G$ be an abelian group, $n \geq 2$, and let $M(G,n)$ be a Moore space of type $(G,n)$, denoted $K'(G,n)$ in~\cite{H}. Following Hilton~\cite[p.~10]{H}, the $n$th homotopy group of a pointed space~$B$ with coefficients in~$G$ is the group 
\[
\pi_{n}(G;B) := [M(G,n), B]
\]
of pointed homotopy classes of maps. In his notes on the joint work with Eckmann, Hilton~\cite[Chapter~5]{H} establishes a natural exact sequence, see also~\cite{EH58},
\begin{equation}\label{Eq:Hilton-UCT}
0 \lra \Ext(G, \pi_{n+1}B) \overset{\bar{\eta}}\lra \pi_{n}(G;B) \overset{\eta}\lra \Hom(G, \pi_{n}B) \lra 0,
\end{equation}
where $\eta$ assigns to the class of a map $M(G,n) \to B$ the homomorphism it induces on~$\pi_{n}$, and $\pi_{n}M(G,n)$ is identified with $G$ by the Hurewicz theorem.

The sequence~\eqref{Eq:Hilton-UCT} presents an immediate difficulty for a functorial treatment: $\pi_{n}(G;B)$ is not, in general, a functor of~$G$. A homomorphism $h : G_{1} \to G_{2}$ is induced by a map $M(G_{1},n) \to M(G_{2},n)$, but the homotopy class of such a map is not determined by~$h$, see~\cite[p.~27]{H}. Accordingly, Hilton speaks of homomorphisms $h^{*}$ ``associated with''~$h$ and describes the indeterminacy of~$h^{*}$~\cite[p.~30]{H}. Nor can the difficulty be removed by a clever choice of Moore spaces: there is no functor $s : \ab \to \cM_{n}$ with $H \circ s \simeq \id$, because $H$ is part of a linear extension of categories that does not split, even over finitely generated abelian groups~\cite[(1.3.11) and Remark~1.5.5]{Ba}. We therefore work in the homotopy category~$\cM_{n}$ of Moore spaces of type $(\blank, n)$, on which $\pi_{n}(\blank;B) = [\blank, B]$ is an honest additive functor, and compare~$\cM_{n}$ with~$\ab$ by means of the homology functor $H : \cM_{n} \to \ab$. This is also the point of view of Baues, who notes that homotopy groups with coefficients are contravariant functors on~$\cM_{n}$, but not on~$\ab$~\cite[Section~1.3]{Ba}. 

The results of~\cite{Dec} are stated for abelian categories and therefore cannot be quoted in this setting, but their proofs can be followed, because the constructions involved use only the values of the functor on projectives. In~$\cM_{n}$, the role of projectives is played by wedges of $n$-spheres, on which the functor~$H$ is an equivalence onto free abelian groups, and the constructions of Part~I become intrinsic to the pair consisting of~$\cM_{n}$ and its subcategory~$\cW_{n}$ of wedges: the zeroth right-derived functor is the right Kan extension from wedges, and the sub-stabilization is the largest subfunctor that vanishes on wedges (Proposition~\ref{P:Kan}). To summarize: over~$\ab$, one can quote the results of~\cite{Dec}; over Moore spaces, one follows their proofs. The second route works for every~$B$. The first route is open precisely when $\pi_{n}(\blank;B)$ descends to~$\ab$, see Theorem~C below, and then both routes lead to the same sequence.

In Sections~\ref{S:Moore}--\ref{S:phantoms}, we assume that $n \geq 3$; see the conventions at the end of this section.

\begin{namedthm*}{Theorem A}
\textup{(Theorem~\ref{T:UCT})} For every pointed CW complex~$B$, the sequence~\eqref{Eq:Hilton-UCT} is the first row of the right fundamental sequence of the contravariant functor $F_{n} := \pi_{n}(\blank;B)$ on~$\cM_{n}$. More precisely, there is an exact sequence of functors on~$\cM_{n}$
\[
0 \lra S^{1}F_{n+1} \overset{\partial}\lra F_{n} \overset{\rho}\lra R_{0}F_{n} \lra 0,
\]
in which $R_{0}F_{n} \simeq \Hom(\blank, \pi_{n}B) \circ H$ is the zeroth right-derived functor of~$F_{n}$, the zeroth right-derived transformation $\rho$ is Hilton's~$\eta$, the image of~$\partial$ is the sub-stabilization $\ov{F_{n}}$, and $\partial$, which is induced by the Puppe connecting map, identifies $\ov{F_{n}}$ with the first satellite of the neighboring functor $F_{n+1} := \pi_{n+1}(\blank;B)$; moreover, $S^{1}F_{n+1} \simeq \Ext(\blank, \pi_{n+1}B) \circ H$.
\end{namedthm*}

Theorem~A is the starting point: it identifies the three terms of Hilton's sequence with the zeroth derived functor, the sub-stabilization, and a satellite. Everything else is read off this identification.

\begin{namedthm*}{Theorem B}
\textup{(Corollary~\ref{C:I-squared}, Proposition~\ref{P:I}, and Theorem~\ref{T:chi})} Let $\cI$ be the ideal of~$\cM_{n}$ consisting of the morphisms that induce zero in homology. Then $\cI\big(M(G_{1},n), M(G_{2},n)\big) \simeq \Ext(G_{1}, G_{2} \otimes \Z/2)$, $\cI^{2} = 0$, and $\cI$ acts on $F_{n}$ only across the sequence of Theorem~A: for $\varphi \in \cI$, we have $F_{n}(\varphi) = \partial \circ \chi(\varphi) \circ \rho$, where 
\[
\chi(\varphi)(u) = \Ext\big(G_{1}, \eta_{B} \circ (u \otimes \Z/2)\big)[\varphi]
\]
and $\eta_{B} : \pi_{n}(B) \otimes \Z/2 \to \pi_{n+1}(B)$ is composition with the Hopf map. This sharpens Hilton's description of the indeterminacy of~$h^{*}$.
\end{namedthm*}

The statements of Theorem~B are known: they go back to Barratt~\cite{Bar1, Bar2} and are found in Baues~\cite[Corollary~1.3.10, (1.3.11), and (1.3.13)]{Ba}; see also Strickland~\cite{St} and Saihi~\cite{Sa}, who embed the category of Moore spectra into abelian categories of diagrams. The point here is that they follow from Theorem~A: the indeterminacy is the action of~$\cI$, and, since the outer terms of the fundamental sequence descend to~$\ab$, this action passes through them.

\begin{namedthm*}{Theorem C}
\textup{(Theorem~\ref{T:descent})} The functor $\pi_{n}(\blank;B)$ descends along~$H$ to a functor on~$\ab$ if and only if $\eta_{B}$ factors through an injective abelian group, that is, if and only if every element $a \circ \eta_{n}$, $a \in \pi_{n}(B)$, lies in the maximal divisible subgroup of $\pi_{n+1}(B)$. In that case, Hilton's sequence is literally the first row of the right fundamental sequence of a functor on~$\ab$, and it splits naturally in~$G$; conversely, a natural splitting on~$\cM_{n}$ forces descent \textup{(Corollary~\ref{C:split})}.
\end{namedthm*}

The sufficiency of the condition $\eta_{B} = 0$ can be extracted from~\cite[(1.3.14)]{Ba}; we have not found the equivalence in Theorem~C in the literature. The condition holds for products of Eilenberg--MacLane spaces, which recovers Hilton's splitting for infinite symmetric products~\cite[p.~31]{H}, and it fails for spheres and for the mod~2 Moore space; for the latter, the sequence does not split at all (Example~\ref{EG:mod-2}). It is strictly weaker than $\eta_{B} = 0$ (Example~\ref{EG:nonzero-Hopf}). Thus the fundamental sequence decides when Hilton's theorem is a statement about abelian groups, and the answer is a condition on a single natural transformation. After descent, the natural splitting comes from the projectivity of the representable functor $\Hom(\blank, \pi_{n}B)$ on~$\ab$, and Hilton's sequence becomes a sequence in the defect recollement of Dean and Russell (Remark~\ref{R:defect-recollement}).

\smallskip

\textbf{Duality}. The Eckmann--Hilton dual of Theorem~A, obtained by replacing Moore spaces with Eilenberg--MacLane spaces, is the universal coefficient theorem for cohomology; there, the obstacle described above disappears, and the results of~\cite{Dec} can be quoted as stated. In 1961, Fuchs proposed that Eckmann--Hilton duality should be understood as a duality of functors rather than of spaces~\cite{F61, F66}. With Shvarts (also spelled Schwarz), he made this precise, and Shvarts extended the duality of functors to a wide class of categories, including abelian groups and Banach spaces~\cite{FS62, Sh63, MS}. We call the resulting principle, that a duality of objects should be replaced by a duality of functors, \emph{Fuchs's thesis}. His duality operator is defined by $DS(A) = \{S \to A \wedge \blank\}$, and in abelian groups it becomes $DS(C) = \operatorname{Nat}(S, C \otimes \blank)$~\cite{F67}, the formula that, years later, defined the duality of Auslander, Gruson, and Jensen~\cite{A84, GJ}. Under Fuchs's duality, the functor $[M(G,n), \blank]$ is paired with $M(G,n) \wedge \blank$, and Hilton's theorem acquires a second dual, which we prove in Section~\ref{S:Fuchs-dual}:

\begin{namedthm*}{Theorem A$^{*}$}
\textup{(Theorems~\ref{T:UCT-dual} and~\ref{T:descent-dual})} For a pointed CW complex~$X$, the stable homotopy groups $T_{k} = \pi^{s}_{k}(\blank \wedge X)$ form a covariant functor on~$\cM_{n}$, and, with $m := k - n$, the first row of its left fundamental sequence is the short exact sequence
\[
0 \lra G \otimes \pi^{s}_{m}(X) \lra \pi^{s}_{m+n}\big(M(G,n) \wedge X\big) \lra \Tor\big(G, \pi^{s}_{m-1}(X)\big) \lra 0,
\]
whose third term is the quot-stabilization of~$T_{k}$, identified with the first left satellite of~$T_{k-1}$. The functor $T_{k}$ descends to~$\ab$ if and only if multiplication by the Hopf class, $\pi^{s}_{m-1}(X) \to \pi^{s}_{m}(X)$, is a phantom morphism in the sense of Herzog, that is, kills all elements of finite order.
\end{namedthm*}

The sequence in Theorem~A$^{*}$ is classical~\cite[(1.2)]{Sa}; what is new is its reading as the first row of a left fundamental sequence, and the descent and splitting criteria that this reading yields. Theorem~C and the descent criterion of Theorem~A$^{*}$ correspond under the exchange of $\Ext$ and $\Tor$, and of injective and flat groups, that the AGJ duality suggests. For natural splitting, however, the two cases differ, and the difference is again dictated by the fundamental sequence. In Hilton's case, the outer term becomes, after descent, the representable functor $\Hom(\blank, \pi_{n}B)$, which is projective. In the dual case, the outer term is a tensor functor, which is not injective in general, so the Yoneda lemma is not available, and we split a Postnikov section of~$X$ instead.

\begin{namedthm*}{Theorem D}
\textup{(Theorem~\ref{T:dual-splitting})} If multiplication by the Hopf class kills all elements of finite order in $\pi^{s}_{m-1}(X)$, then the sequence of Theorem~A$^{*}$ splits naturally in~$G$; no finiteness assumption on the torsion subgroup is needed. Conversely, if it splits naturally on~$\cM_{n}$, then $T_{k}$ descends to~$\ab$.
\end{namedthm*}

The two-stage Postnikov section itself need not split: only its pullback to the torsion subgroup of $\pi^{s}_{m-1}(X)$ does, and that is all the coefficient functor sees (Example~\ref{EG:torsion-part-splits}).

\smallskip

\textbf{The homology universal coefficient theorem revisited}. The same principle applies to the universal coefficient theorem for homology from Part~I. There, the tensor functor is not injective either, and the splitting was obtained, over hereditary rings, by splitting a short exact sequence built from the complex. In Section~\ref{S:homology-UCT}, we determine exactly how far this argument reaches.

\begin{namedthm*}{Theorem E}
\textup{(Theorems~\ref{T:hom-UCT-splitting} and~\ref{T:hom-long-exact}, Corollary~\ref{C:hom-UCT-phantom})} Let $\mathbf{C}$ be a complex of flat right modules with flat boundaries over an arbitrary ring, and let $\kappa_{n}(\mathbf{C}) \in \Ext^{2}\big(H_{n-1}(\mathbf{C}), H_{n}(\mathbf{C})\big)$ be its $k$-invariant. There is a homomorphism~$\Theta$, whose kernel is the image of the pure extensions $\mathrm{Pext}^{2}\big(H_{n-1}(\mathbf{C}), H_{n}(\mathbf{C})\big)$, that sends $\kappa_{n}(\mathbf{C})$ to the class of the universal coefficient sequence
\[
0 \lra H_{n}(\mathbf{C}) \otimes \blank \lra H_{n}(\mathbf{C} \otimes \blank) \lra \Tor_{1}\big(H_{n-1}(\mathbf{C}), \blank\big) \lra 0
\]
in a category of functors; $\Theta$ is part of a long exact sequence relating ordinary extensions, pure extensions, and extensions of functors. In particular, this sequence splits naturally in the coefficient module if and only if $\kappa_{n}(\mathbf{C})$ is pure, that is, if and only if $\kappa_{n}(\mathbf{C})$, regarded as a morphism in the derived category, is a composite of two phantom maps.
\end{namedthm*}

The universal coefficient sequence itself exists without any hypothesis on the ring; Part~I proved its natural splitting over hereditary rings, and Theorem~E replaces that hypothesis by a necessary and sufficient condition. It is the algebraic counterpart of Theorem~D. The argument of Part~I is the ``if'' part of Theorem~E, transplanted to a projective presentation, and the ``only if'' part shows that, up to the pure part of the $k$-invariant, which the coefficient functor cannot see, splitting the object is the only source of natural splittings.

\smallskip

\textbf{Shape homology}. In Section~\ref{S:shape}, we look at an instance where the traditional formula fails. Prasolov~\cite{Pr} showed that pro-homology, strong homology, and a balanced version of strong homology violate the universal coefficient formula with tensor products and $\Tor$ of integral homology for infinitely generated coefficient groups, while satisfying it for finitely generated ones. In the sense of this series, the universal coefficient theorem holds for all of them: the fundamental sequences of the coefficient functors are exact (Theorem~\ref{T:shape-UCT} and Corollary~\ref{C:shape}). What fails is a fragment, namely the identification of the outer terms of the first row with the tensor product and the $\Tor$ group of integral homology, and the obstruction is the failure of the coefficient functor to commute with infinite direct sums (Theorem~\ref{T:sums-criterion}). By lemmas of Kernchen~\cite{Ke}, the colimit extension of strong homology from finitely generated coefficient groups is the unique theory with the properties Prasolov asked for (Remark~\ref{R:shape-colimit}).

\smallskip

\textbf{Spectral sequences}. In Section~\ref{S:spectral}, we compare fundamental sequences with the traditional route to universal coefficient theorems through spectral sequences, in particular Grothendieck's spectral sequence of a composite functor. Where both apply, the spectral sequence produces the first row of the fundamental sequence, with the same maps, up to the conventional sign (Proposition~\ref{P:spectral-dictionary}). But fundamental sequences need neither acyclicity nor boundedness, they apply to functors that are not derived functors of a composite, such as Hilton's, and they identify extension classes that spectral sequences leave open, such as that of the homology universal coefficient sequence. In particular, fundamental sequences retain information that spectral sequences discard. The sharpest instance is an acyclic complex of projectives (Proposition~\ref{P:acyclic-complex}): it is zero in the derived category, so a universal coefficient spectral sequence constructed there has a zero target, while the fundamental sequences recover the cohomology of its $\Hom$ complex. For a complete resolution, this yields Tate cohomology in all degrees (Example~\ref{EG:complete-resolution}).

\smallskip

\textbf{One principle, four criteria}. The four criteria can be juxtaposed as follows.
\begin{center}
\small
\renewcommand{\arraystretch}{1.25}
\begin{tabular}{@{}>{\raggedright\arraybackslash}p{0.22\textwidth}>{\raggedright\arraybackslash}p{0.25\textwidth}>{\raggedright\arraybackslash}p{0.27\textwidth}>{\raggedright\arraybackslash}p{0.17\textwidth}@{}}
Setting & Obstruction & Condition & Property controlled \\
\hline
Hilton's theorem (Theorem~C) & the Hopf map $\eta_{B}$ & $\eta_{B}$ factors through an injective group & descent and natural splitting \\
its Fuchs dual (Theorems~A$^{*}$ and~D) & multiplication by the Hopf class on $\pi^{s}_{m-1}(X)$ & it factors through a flat group & descent and natural splitting \\
homology of flat complexes (Theorem~E) & the $k$-invariant $\kappa_{n}(\mathbf{C})$ & $\kappa_{n}(\mathbf{C})$ is pure & natural splitting \\
shape homology (Section~\ref{S:shape}) & failure to preserve infinite direct sums & the coefficient functors preserve direct sums of copies of~$\Z$ & description of the terms by $\otimes$ and $\Tor$ \\
\end{tabular}
\end{center}
In the first three cases, the criterion is that the obstruction be invisible to the relevant coefficient functor: to $\Ext$, to $\Tor$, or to the tensor embedding of modules into functors. For shape homology, the obstruction is always invisible on finitely generated coefficient groups, and the criterion is that the coefficient functors preserve direct sums of copies of~$\Z$.

\smallskip

\textbf{Phantoms and Auslander's formula}. In Section~\ref{S:phantoms}, we observe that the ideal~$\cI$ is a phantom ideal: the sub-stabilization of the restriction of a representable functor to~$\cM_{n}$ consists of the maps that vanish on all wedges of $n$-spheres, just as classical phantom maps vanish on all finite complexes. In an abelian category, the corresponding part of a representable functor is zero, by Auslander's formula; in~$\cM_{n}$, it is~$\cI$. Thus Hilton's indeterminacy measures the failure of Auslander's formula on the non-abelian category of Moore spaces (Remark~\ref{R:Auslander-formula}), which gives the title of this series a concrete meaning. The phantom point of view also places Theorem~A next to the universal coefficient theorem of Meyer and Nest for homological ideals in triangulated categories~\cite[Theorem~66]{MN} and next to Milnor's $\lim^{1}$ sequence~\cite{Mi}. These will be treated in Part~IV, where the relative fundamental sequences of Part~III~\cite{Dec3} are expected to be needed.

\smallskip

\textbf{Organization}. Section~\ref{S:recollections} recalls what we use from Part~I. Sections~\ref{S:Moore}--\ref{S:Ab} treat Hilton's theorem: Moore spaces and the transfer of the constructions of Part~I (Sections~\ref{S:Moore} and~\ref{S:functors}), Theorem~A (Section~\ref{S:UCT}, which also contains the versions for maps and the mod~$k$ form), Theorem~B (Section~\ref{S:indeterminacy}), and Theorem~C (Section~\ref{S:Ab}). Section~\ref{S:EH} is devoted to duality and Fuchs's thesis, Section~\ref{S:Fuchs-dual} to Theorems~A$^{*}$ and~D, Section~\ref{S:phantoms} to phantom maps, Section~\ref{S:homology-UCT} to Theorem~E, Section~\ref{S:shape} to shape homology, and Section~\ref{S:spectral} to the comparison with spectral sequences.

\smallskip

\textbf{Conventions}. In Sections~\ref{S:Moore}--\ref{S:phantoms}, all spaces are pointed CW complexes, and all maps and homotopies are pointed. For spaces $X$ and $Y$, $[X,Y]$ denotes the set of homotopy classes of maps $X \to Y$, and we use the same letter for a map and its homotopy class. When the degree is omitted, $\Ext$ and $\Tor$ denote the first extension and torsion functors. In those sections, $n \geq 3$. This ensures that all homotopy groups with coefficients in sight are abelian, that all maps between Moore spaces are suspensions, and that the homotopy groups of Moore spaces we need are in the stable range. The letter~$\eta$ appears in two roles. Hilton's $\eta : \pi_{n}(G;B) \to \Hom(G, \pi_{n}B)$ is the canonical homomorphism of his universal coefficient theorem~\cite{H}; in our setting, it is the zeroth right-derived transformation~$\rho$ (Theorem~A). All other uses refer to the Hopf map: $\eta_{n} \in \pi_{n+1}(S^{n})$ is the suspended Hopf map, $\eta$ also denotes its stable class, and $\eta_{B}$, $\eta'_{B}$, $\eta_{X}$, and their variants are homomorphisms induced by composition with it. The case $n = 2$, for which Hilton notes that a similar statement holds~\cite[p.~30]{H}, is not considered here: $\pi_{2}(G;B)$ need not be abelian, maps between Moore spaces of type $(\blank, 2)$ need not be suspensions, and the homotopy category of such Moore spaces is a non-split linear extension of~$\ab$ by $\Ext(\blank, \Gamma(\blank))$, where $\Gamma$ is Whitehead's quadratic functor~\cite[Proposition~2.2]{BH}. For instance, the self-maps of $M(\Z/p^{r}, 2)$ that induce zero in mod~$p^{r}$ homology form a group isomorphic to $\Z/p^{r}$, while for $n \geq 3$ the corresponding group is $\Z/2$ or zero~\cite[Proposition~6.1.4]{Ne}. We distinguish three kinds of naturality: on~$\cM_{n}$, that is, with respect to all morphisms of Moore spaces; in the coefficient group, which makes sense only for functors that descend to~$\ab$; and in the space or spectrum $B$ or~$X$. As in~\cite{Dec}, all functors are additive, and $\ab$ denotes the category of abelian groups. We write $\free$ for its full subcategory of free abelian groups.

\section{Recollections on contravariant functors}\label{S:recollections}

We recall the relevant material from~\cite[Section~9]{Dec}. Let $\mathcal{A}$ be an abelian category with enough projectives, and let $F : \mathcal{A} \lra \ab$ be a contravariant functor. For an object~$G$ of~$\mathcal{A}$, choose a projective resolution 
\[
\ldots \lra P_{1} \overset{d_{1}}\lra P_{0} \overset{\pi}\lra G \lra 0
\]
and an epi-mono factorization $d_{1} = me$ with $e : P_{1} \to \Omega G$ and $m : \Omega G \to P_{0}$. Then:
\begin{itemize}[leftmargin=*]
\item the zeroth right-derived functor of~$F$ is given by $R_{0}F(G) = \Ker F(d_{1})$, and the zeroth right-derived transformation $\rho_{F} : F \lra R_{0}F$ is induced by~$F(\pi)$;
\item the sub-stabilization $\ov{F}$ of~$F$ is the kernel of~$\rho_{F}$, so that $\ov{F}(G) = \Ker F(\pi)$; it is the largest subfunctor of~$F$ vanishing on projectives;
\item the first right satellite of~$F$ is given by $S^{1}F(G) = \Cok F(m)$.
\end{itemize}
These functors fit into the right fundamental sequence of~$F$ \cite[(9.1)]{Dec}, whose first two rows are
\begin{equation}\label{Eq:rfs}
0 \lra \ov{F} \lra F \overset{\rho_{F}}\lra R_{0}F \overset{\beta_{F}}\lra \ov{F} \circ \Omega \lra S^{1}F \lra R_{1}F \lra \ldots
\end{equation}
By~\cite[Theorem~9.2]{Dec}, this sequence is a complex of functors, exact except possibly at the derived functors $R_{i}F$, and it is exact if $F$ is half-exact. By~\cite[Remark~9.4]{Dec}, if $\mathcal{A}$ is the category of left modules over a ring~$\Lambda$ and $F$ carries coproducts to products, then $R_{i}F \simeq \Ext^{i}\big(\blank, F(\Lambda)\big)$ and $\rho_{F}$ is the canonical transformation $F \to \Hom\big(\blank, F(\Lambda)\big)$. Finally, \cite[Corollary~9.5]{Dec} shows that, over a left hereditary ring, the first row of~\eqref{Eq:rfs} for a finitely presented half-exact functor is a split exact sequence
\[
0 \lra \ov{F} \lra F \overset{\rho_{F}}\lra \Hom\big(\blank, F(\Lambda)\big) \lra 0,
\]
the splitting coming from the fact that representable functors are projective objects in the functor category.

We shall only need the case $\mathcal{A} = \ab$. Since $\Z$ is hereditary, a projective resolution of an abelian group~$G$ can be chosen in the form of a free presentation
\begin{equation}\label{Eq:free-pres}
0 \lra P_{1} \overset{d}\lra P_{0} \overset{\pi}\lra G \lra 0,
\end{equation}
so that $\Omega G = P_{1}$, $m = d$, and 
\begin{equation}\label{Eq:formulas-Ab}
R_{0}F(G) = \Ker F(d), \qquad S^{1}F(G) = R_{1}F(G) = \Cok F(d), \qquad \ov{F}(G) = \Ker F(\pi).
\end{equation}

\begin{remark}\label{R:only-projectives}
The first two formulas in~\eqref{Eq:formulas-Ab} involve only the values of~$F$ on free abelian groups. Thus, if $F^{\flat} : \free^{op} \to \ab$ is any functor defined only on free abelian groups, these formulas define functors $R_{0}F^{\flat}$ and $S^{1}F^{\flat}$ on all of~$\ab$, independent, up to canonical isomorphism, of the choice of free presentations; the usual comparison argument applies verbatim. In contrast, $\rho_{F}$ and $\ov{F}$ require $F$ to be defined on all of~$\ab$. This simple observation is what makes the passage to Moore spaces possible.
\end{remark}

\begin{example}\label{EG:Hom-on-free}
Let $A$ be an abelian group and $F^{\flat} := \Hom(\blank, A)|_{\free}$. By the left-exactness of~$\Hom$ and the long exact $\Ext$ sequence associated with~\eqref{Eq:free-pres}, 
\[
R_{0}F^{\flat} \simeq \Hom(\blank, A) \qquad\text{and}\qquad S^{1}F^{\flat} \simeq \Ext(\blank, A).
\]
This is the case $\Lambda = \Z$ of~\cite[Remark~9.4]{Dec}.
\end{example}

\section{The homotopy category of Moore spaces}\label{S:Moore}

A \emph{Moore space of type $(G,n)$} is a simply connected CW complex~$X$ with $H_{n}(X) \simeq G$ and $\widetilde{H}_{i}(X) = 0$ for $i \neq n$. We denote such a space by $M(G,n)$. A wedge of $n$-spheres is a Moore space of type $(P, n)$ with $P$ free abelian. We collect the standard facts that will be used.

\begin{lemma}\label{L:standard}
Let $n \geq 3$.
\begin{enumerate}[label=\textup{(\arabic*)}, leftmargin=*]
\item\label{I:existence} \textup{(Existence and uniqueness)} For every free presentation~\eqref{Eq:free-pres} of~$G$, there is a map $j : W_{1} \to W_{0}$ of wedges of $n$-spheres with $H_{n}(W_{i}) = P_{i}$ and $H_{n}(j) = d$, and the cofiber of any such map is a Moore space of type $(G,n)$. Any two Moore spaces of type $(G,n)$ are homotopy equivalent~\cite[p.~9]{H}.
\item\label{I:Hurewicz} \textup{(Hurewicz)} If $X$ is a Moore space of type $(G,n)$, then $\pi_{i}(X) = 0$ for $i < n$, and the Hurewicz homomorphism $\pi_{n}(X) \to H_{n}(X)$ is an isomorphism.
\item\label{I:wedges} \textup{(Wedges)} If $W$ is a wedge of $n$-spheres and $Y$ is any space, then $f \mapsto \pi_{n}(f)$ is an isomorphism of groups $[W, Y] \to \Hom\big(\pi_{n}(W), \pi_{n}(Y)\big)$.
\item\label{I:suspension} \textup{(Suspension)} If $X$ and $X'$ are Moore spaces of types $(G_{1}, n)$ and $(G_{2},n)$, then every map $X \to X'$ is homotopic to a suspension, and the suspension map $[X, X'] \to [\Sigma X, \Sigma X']$ is bijective. For every space~$Y$, $[X, Y]$ is an abelian group~\cite[p.~10]{H}, and composition with any map $X \to X'$ is a homomorphism $[X', Y] \to [X, Y]$.
\item\label{I:Puppe} \textup{(Puppe sequences)} If $A \overset{f}\to C \overset{g}\to X \overset{k}\to \Sigma A \overset{\Sigma f}\lra \Sigma C$ is a cofiber sequence and $Y$ is a space, then the induced sequence
\[
[\Sigma C, Y] \overset{(\Sigma f)^{*}}\lra [\Sigma A, Y] \overset{k^{*}}\lra [X, Y] \overset{g^{*}}\lra [C, Y] \overset{f^{*}}\lra [A, Y]
\]
is exact. If $A' \to C' \to X' \to \Sigma A'$ is another cofiber sequence and $a : A \to A'$, $c : C \to C'$ satisfy $f'a = cf$, then there is a map $x : X \to X'$ with $xg = g'c$ and $k'x = (\Sigma a) k$~\cite{Pu}; see also~\cite[Chapter~III, (6.18)--(6.21)]{Wh}.
\end{enumerate}
\end{lemma}

\begin{proof}[Comments on the proof]
For~\ref{I:existence}, a map~$j$ exists by~\ref{I:wedges} and~\ref{I:Hurewicz}, and the cellular chain complex of its cofiber is $P_{1} \overset{d}\to P_{0}$, concentrated in degrees $n+1$ and~$n$. Part~\ref{I:suspension} follows from the Freudenthal suspension theorem: $X$ is the suspension of a Moore space of type $(G_{1}, n-1)$, whose dimension~$n$ does not exceed $2(n-2)+1$, and $X$ is homotopy equivalent, by part~\ref{I:existence}, to a complex of dimension $n+1 \leq 2(n-1)$. Hence every map $X \to X'$ is a suspension, and therefore a co-H-map with respect to the co-H-structure of~$X$, which is unique for $n \geq 3$~\cite[p.~10]{H}. 
\end{proof}

\begin{definition}\label{D:M_n}
Let $\Ho$ be the pointed homotopy category of CW complexes. We denote by $\cM_{n}$ the full subcategory of~$\Ho$ whose objects are the Moore spaces of type $(G,n)$, $G$ arbitrary, and by $\cW_{n}$ its full subcategory of wedges of $n$-spheres. The homology functor $H_{n}$ restricts to a functor 
\[
H : \cM_{n} \lra \ab,
\]
and we denote by $\cI$ the ideal of~$\cM_{n}$ consisting of the morphisms $\varphi$ with $H(\varphi) = 0$.
\end{definition}

\begin{lemma}\label{L:Mn}
Let $n \geq 3$.
\begin{enumerate}[label=\textup{(\alph*)}, leftmargin=*]
\item\label{I:additive} $\cM_{n}$ is an additive category, with finite biproducts given by wedges, and $H$ is an additive functor, which is full and essentially surjective.
\item\label{I:equivalence} $H$ restricts to an equivalence $\cW_{n} \to \free$.
\item\label{I:test} For every $X$ in~$\cM_{n}$ and every free presentation~\eqref{Eq:free-pres} of $H(X)$, there is a cofiber sequence 
\begin{equation}\label{Eq:test}
W_{1} \overset{j}\lra W_{0} \overset{\alpha}\lra X \overset{q}\lra \Sigma W_{1} \overset{\Sigma j}\lra \Sigma W_{0}
\end{equation}
with $W_{0}$ and $W_{1}$ in~$\cW_{n}$, $H(W_{i}) = P_{i}$, $H(j) = d$, and $H(\alpha) = \pi$. We call~\eqref{Eq:test} a \emph{test presentation} of~$X$.
\item\label{I:lifts} A morphism $\beta : W \to X$ with $W$ in~$\cW_{n}$ is determined by~$H(\beta)$, and it lifts against~$\alpha$: there is $\beta' : W \to W_{0}$ with $\alpha\beta' = \beta$.
\item\label{I:ideal} For a morphism $\varphi : X \to X'$ in~$\cM_{n}$, the following are equivalent: $\varphi \in \cI$; $\varphi\alpha = 0$ for some test presentation of~$X$; $\varphi\beta = 0$ for every morphism $\beta$ from an object of~$\cW_{n}$ to~$X$.
\end{enumerate}
\end{lemma}

\begin{proof}
We prove~\ref{I:equivalence} first. Let $W$ and~$W'$ be wedges of $n$-spheres. By Lemma~\ref{L:standard}\ref{I:wedges} and~\ref{I:Hurewicz}, $H$ induces a bijection $[W, W'] \to \Hom\big(H(W), H(W')\big)$. Moreover, every free abelian group is the image under~$H$ of a wedge of $n$-spheres.

\ref{I:additive} By Lemma~\ref{L:standard}\ref{I:suspension}, the sets of morphisms are abelian groups and composition is bilinear. Wedges are coproducts in~$\Ho$, hence biproducts in~$\cM_{n}$, and $H_{n}$ of a wedge is the direct sum. Essential surjectivity follows from Lemma~\ref{L:standard}\ref{I:existence}. For fullness, it suffices, by the uniqueness part of Lemma~\ref{L:standard}\ref{I:existence}, to realize a homomorphism $h : H(C) \to H(C')$, where $C$ and~$C'$ are the cofibers of maps $j : W_{1} \to W_{0}$ and $j' : W'_{1} \to W'_{0}$ in~$\cW_{n}$ with $H(j)$ and $H(j')$ monic. Let $g : W_{0} \to C$ and $g' : W'_{0} \to C'$ be the canonical maps into the cofibers, so that $H(j)$ and $\pi := H(g)$, respectively $H(j')$ and $\pi' := H(g')$, form free presentations of $H(C)$ and~$H(C')$. Lift $h$ to a morphism $(f_{0}, f_{1})$ of the free presentations and realize $f_{0}$ and~$f_{1}$ by morphisms $w_{0}$ and~$w_{1}$ in~$\cW_{n}$, using part~\ref{I:equivalence}. Then $j'w_{1} = w_{0}j$, as both sides have the same image under~$H$, and Lemma~\ref{L:standard}\ref{I:Puppe} provides a map $x : C \to C'$ with $x g = g' w_{0}$. Hence $H(x)\pi = \pi' f_{0} = h \pi$, and $H(x) = h$ because $\pi$ is an epimorphism; see also~\cite[p.~27]{H}.

\ref{I:test} By part~\ref{I:equivalence}, choose $j$ with $H(j) = d$, and let $g : W_{0} \to C$ be the canonical map into its cofiber. By Lemma~\ref{L:standard}\ref{I:existence}, $C$ is a Moore space, and $H(g)$ induces an isomorphism $\Cok d \simeq H(C)$. By part~\ref{I:additive}, there is a map $e : C \to X$ with $H(e) H(g) = \pi$; it induces an isomorphism on~$H_{n}$, hence it is a homotopy equivalence by Whitehead's theorem, as both spaces are simply connected. Replacing $C$ by~$X$ by means of~$e$ gives~\eqref{Eq:test} with $\alpha := eg$.

\ref{I:lifts} By Lemma~\ref{L:standard}\ref{I:wedges} and~\ref{I:Hurewicz}, a morphism $W \to X$ is determined by its effect on $\pi_{n} \simeq H_{n}$. Since $H(W)$ is free, $H(\beta)$ lifts against the epimorphism $\pi = H(\alpha)$, and the lifting is realized by a morphism $\beta' : W \to W_{0}$ by part~\ref{I:equivalence}. Then $\alpha\beta'$ and $\beta$ have the same image under~$H$, hence coincide.

\ref{I:ideal} If $\varphi \in \cI$, then $H(\varphi\beta) = 0$, so $\varphi\beta = 0$ by part~\ref{I:lifts}. If $\varphi\alpha = 0$, then $H(\varphi)\pi = 0$, so $H(\varphi) = 0$ since $\pi$ is an epimorphism.
\end{proof}

\begin{remark}\label{R:spectra}
By Lemma~\ref{L:standard}\ref{I:suspension}, suspension is an equivalence $\cM_{n} \to \cM_{n+1}$ for $n \geq 3$, compatible with~$H$, see also~\cite[(1.3.6)]{Ba}. Thus, for $n \geq 3$, $\cM_{n}$ is equivalent to the full subcategory of Moore spectra in the stable homotopy category, and the ideal~$\cI$ does not depend on~$n$. Baues shows that $H : \cM_{n} \to \ab$ is a linear extension of categories by the bifunctor $\Ext(\blank, \blank \otimes \Z/2)$~\cite[Corollary~1.3.10 and (1.3.11)]{Ba} and that this extension does not split~\cite[Remark~1.5.5]{Ba}. Proposition~\ref{P:I} and Corollary~\ref{C:I-squared} below recover the first statement from Theorem~\ref{T:UCT}. Strickland~\cite[Theorem~1.4]{St} and Saihi~\cite[Proposition~2.3]{Sa} embed the category of Moore spectra as a full subcategory of an abelian category of diagrams, and Saihi uses this embedding to prove universal coefficient sequences that are natural in the Moore spectrum~\cite[Theorem~1.6]{Sa}. Here we work with~$\cM_{n}$ itself and with fundamental sequences relative to wedges of spheres.
\end{remark}

We shall need two further facts. The first is due to J.H.C. Whitehead~\cite{WhCE}, see also~\cite[(1.3.7) and Corollary~2.1.23]{Ba}; we include a sketch of the proof for completeness. Let $\eta_{n} \in \pi_{n+1}(S^{n}) \simeq \Z/2$ be the (suspended) Hopf map. Since $n \geq 3$, $\eta_{n}$ is a suspension and $2\eta_{n} = 0$, so, for every space~$Y$, composition with~$\eta_{n}$ defines a homomorphism
\begin{equation}\label{Eq:eta}
\eta_{Y} : \pi_{n}(Y) \otimes \Z/2 \lra \pi_{n+1}(Y), \qquad a \otimes 1 \longmapsto a \circ \eta_{n},
\end{equation}
which is natural in~$Y$.

\begin{lemma}\label{L:pi_n+1}
If $X$ is a Moore space of type $(G,n)$ and $n \geq 3$, then $\eta_{X}$ is an isomorphism. In particular, $\pi_{n+1}(X) \simeq G \otimes \Z/2$, naturally in~$X$.
\end{lemma}

\begin{proof}[Sketch of proof]
For a wedge $W$ of $n$-spheres, $\pi_{n+1}(W)$ is the direct sum of the groups $\pi_{n+1}(S^{n}) \simeq \Z/2$, because the Whitehead products appear only in degree $2n-1 > n+1$; hence $\eta_{W}$ is an isomorphism. For a test presentation~\eqref{Eq:test} of~$X$, the cofiber sequence lies in the stable range and induces an exact sequence
\[
\pi_{n+1}(W_{1}) \lra \pi_{n+1}(W_{0}) \lra \pi_{n+1}(X) \lra \pi_{n}(W_{1}) \overset{d}\lra \pi_{n}(W_{0}).
\]
Since $d$ is a monomorphism, $\pi_{n+1}(X)$ is the cokernel of $d \otimes \Z/2$, which is $G \otimes \Z/2$, and the naturality of~$\eta$ shows that this identification is given by~$\eta_{X}$.
\end{proof}

The second fact is that morphisms in~$\cI$ are invisible to spaces that are more highly connected than Moore spaces; the proof shows the role of the Hopf map.

\begin{lemma}\label{L:n-connected}
Let $\varphi : X \to X'$ be a morphism in~$\cI$ and $Y$ an $n$-connected space. Then $g\varphi = 0$ for every map $g : X' \to Y$.
\end{lemma}

\begin{proof}
Choose a test presentation~\eqref{Eq:test} of~$X$. Since $\varphi\alpha = 0$ by Lemma~\ref{L:Mn}\ref{I:ideal}, the Puppe sequence gives $\varphi = \psi q$ for some $\psi : \Sigma W_{1} \to X'$. By Lemma~\ref{L:pi_n+1}, every element of $\pi_{n+1}(X')$ is of the form $a \circ \eta_{n}$ with $a \in \pi_{n}(X')$, and $g \circ a \circ \eta_{n} = 0$ because $\pi_{n}(Y) = 0$. Hence $\pi_{n+1}(g) = 0$. As $\Sigma W_{1}$ is a wedge of $(n+1)$-spheres, $g\psi$ is determined by $\pi_{n+1}(g\psi) = \pi_{n+1}(g)\pi_{n+1}(\psi) = 0$, so $g\psi = 0$ and $g\varphi = g\psi q = 0$.
\end{proof}

\section{Homotopy groups with coefficients as functors}\label{S:functors}

Fix a pointed CW complex~$B$. We define contravariant functors on~$\cM_{n}$ by
\[
F_{n} := [\blank, B] \qquad\text{and}\qquad F_{n+1} := [\Sigma\blank, B].
\]
By Lemma~\ref{L:standard}\ref{I:suspension}, they take values in~$\ab$, and they are additive, as composition in~$\cM_{n}$ is bilinear. For a Moore space $X = M(G,n)$, we have $F_{n}(X) = \pi_{n}(G;B)$ and, since $\Sigma X$ is a Moore space of type $(G, n+1)$, also $F_{n+1}(X) = \pi_{n+1}(G;B)$. When $B$ needs to be indicated, we write $F_{n}^{B}$ and~$F_{n+1}^{B}$.

\begin{lemma}\label{L:values-on-wedges}
For $W$ in~$\cW_{n}$, there are isomorphisms
\[
F_{n}(W) \simeq \Hom\big(H(W), \pi_{n}B\big) \qquad\text{and}\qquad F_{n+1}(W) \simeq \Hom\big(H(W), \pi_{n+1}B\big),
\]
given by $\xi \mapsto \pi_{n}(\xi)$ and $\xi \mapsto \pi_{n+1}(\xi)$ composed with the Hurewicz isomorphisms $\pi_{n}(W) \simeq H(W)$ and $\pi_{n+1}(\Sigma W) \simeq H_{n+1}(\Sigma W) \simeq H(W)$. They are natural on~$\cW_{n}$.
\end{lemma}

\begin{proof}
Apply Lemma~\ref{L:standard}\ref{I:wedges} to the wedges $W$ and~$\Sigma W$, and Lemma~\ref{L:standard}\ref{I:Hurewicz}.
\end{proof}

In the language of~\cite[Remark~9.4]{Dec}, Lemma~\ref{L:values-on-wedges} says that $F_{n}$ and~$F_{n+1}$ carry coproducts of copies of $S^{n} = M(\Z, n)$ to products, and that their values at $S^{n}$ are $\pi_{n}B$ and $\pi_{n+1}B$, respectively. Hilton's remark that $\eta$ is an isomorphism when $G$ is free~\cite[p.~30]{H} is the first of these isomorphisms.

Next we transfer the constructions recalled in Section~\ref{S:recollections} to~$\cM_{n}$, with wedges of $n$-spheres in place of projectives and test presentations in place of projective resolutions.

\begin{construction}\label{C:transfer}
Let $F : \cM_{n} \to \ab$ be a contravariant additive functor, and let $X$ be an object of~$\cM_{n}$ with a test presentation~\eqref{Eq:test}. Since $\alpha j = 0$, the homomorphism $F(\alpha)$ takes values in $\Ker F(j)$. We put
\[
R_{0}F(X) := \Ker F(j), \qquad S^{1}F(X) := \Cok F(j),
\]
we let $\rho_{F}(X) : F(X) \to R_{0}F(X)$ be the corestriction of~$F(\alpha)$, and we put $\ov{F}(X) := \Ker \rho_{F}(X) = \Ker F(\alpha)$.
\end{construction}

\begin{lemma}\label{L:transfer}
In Construction~\ref{C:transfer}, $R_{0}F$, $S^{1}F$, and~$\ov{F}$ are, up to canonical isomorphism, independent of the test presentations, and they are functors on~$\cM_{n}$; moreover, $\rho_{F} : F \to R_{0}F$ is a natural transformation and $\ov{F}$ is a subfunctor of~$F$. Let $F^{\flat} : \free^{op} \to \ab$ be the restriction of~$F$ to~$\cW_{n}$, transported to~$\free$ by the equivalence of Lemma~\ref{L:Mn}\ref{I:equivalence}. Then 
\[
R_{0}F \simeq R_{0}F^{\flat} \circ H \qquad\text{and}\qquad S^{1}F \simeq S^{1}F^{\flat} \circ H,
\]
where $R_{0}F^{\flat}$ and $S^{1}F^{\flat}$ are as in Remark~\ref{R:only-projectives}. In particular, $R_{0}F$ and $S^{1}F$ vanish on~$\cI$, that is, they descend along~$H$.
\end{lemma}

\begin{proof}
Let $\varphi : X \to X'$ be a morphism in~$\cM_{n}$, and choose test presentations of $X$ and~$X'$. Lift $H(\varphi)$ to a morphism $(f_{0}, f_{1})$ of the underlying free presentations, and let $w_{0}$ and~$w_{1}$ be the morphisms in~$\cW_{n}$ with $H(w_{i}) = f_{i}$. Then $j'w_{1} = w_{0}j$, because both sides have the same image under~$H$ and $H$ is faithful on~$\cW_{n}$. Similarly, $\alpha' w_{0} = \varphi\alpha$ by Lemma~\ref{L:Mn}\ref{I:lifts}, because both sides are morphisms $W_{0} \to X'$ with image $\pi' f_{0} = H(\varphi)\pi$ under~$H$. Applying~$F$, we see that $F(w_{0})$ maps $\Ker F(j')$ to $\Ker F(j)$, that $F(w_{1})$ induces a homomorphism $\Cok F(j') \to \Cok F(j)$, and that $F(w_{0})F(\alpha') = F(\alpha)F(\varphi)$, so that $F(\varphi)$ maps $\Ker F(\alpha')$ to $\Ker F(\alpha)$. 

If $(f'_{0}, f'_{1})$ is another lifting of~$H(\varphi)$, then, as usual, there is a homomorphism $s : P_{0} \to P'_{1}$ with $f_{0} - f'_{0} = d's$ and $f_{1} - f'_{1} = sd$. Realizing~$s$ by a morphism~$\sigma$ in~$\cW_{n}$ and using the additivity of~$F$, we have $F(w_{0}) - F(w'_{0}) = F(\sigma)F(j')$, which vanishes on $\Ker F(j')$, and $F(w_{1}) - F(w'_{1}) = F(j)F(\sigma)$, which takes values in $\Imr F(j)$. Thus the induced maps on $R_{0}F$ and~$S^{1}F$ depend only on $H(\varphi)$. Taking $\varphi = \id_{X}$ with two test presentations of~$X$ shows independence of the test presentations, and the remaining claims follow. In particular, if $\varphi \in \cI$, we may take $f_{0} = 0$ and $f_{1} = 0$, so $R_{0}F(\varphi) = 0$ and $S^{1}F(\varphi) = 0$. The descriptions in terms of~$F^{\flat}$ are immediate from the definitions.
\end{proof}

The constructions are intrinsic to the pair $(\cM_{n}, \cW_{n})$. For $X$ in~$\cM_{n}$, write $\cM_{n}(\blank, X)|_{\cW_{n}}$ for the restriction of the representable functor to~$\cW_{n}$.

\begin{proposition}\label{P:Kan}
Let $F$ be a contravariant additive functor on~$\cM_{n}$ and $X$ an object of~$\cM_{n}$. There is an isomorphism, natural on~$\cM_{n}$,
\[
R_{0}F(X) \simeq \operatorname{Nat}\big(\cM_{n}(\blank, X)|_{\cW_{n}}, F|_{\cW_{n}}\big),
\]
under which $\rho_{F}(X)$ sends $x \in F(X)$ to the transformation $\beta \mapsto F(\beta)(x)$. Thus $R_{0}F$ is the right Kan extension of $F|_{\cW_{n}}$ along the inclusion $\cW_{n}^{op} \subseteq \cM_{n}^{op}$, $\rho_{F}$ is its canonical transformation, and $\ov{F}$ is the largest subfunctor of~$F$ that vanishes on~$\cW_{n}$. Dually, for a covariant additive functor~$T$, $L_{0}T$ is the left Kan extension of $T|_{\cW_{n}}$, and the quot-stabilization, the cokernel of the zeroth left-derived transformation $\lambda_{T} : L_{0}T \to T$, is the largest quotient of~$T$ that vanishes on~$\cW_{n}$.
\end{proposition}

\begin{proof}
Let \eqref{Eq:test} be a test presentation of~$X$. On~$\cW_{n}$, the sequence $\cM_{n}(\blank, W_{1}) \to \cM_{n}(\blank, W_{0}) \to \cM_{n}(\blank, X) \to 0$ is exact: every $\beta : W \to X$ with $W$ in~$\cW_{n}$ lifts against~$\alpha$ by Lemma~\ref{L:Mn}\ref{I:lifts}, and if $\alpha\beta' = 0$ for $\beta' : W \to W_{0}$, then $H(\beta')$ takes values in $\Ker \pi = \Imr d$, so $\beta'$ lifts against~$j$ by Lemma~\ref{L:Mn}\ref{I:equivalence}. By the Yoneda lemma on~$\cW_{n}$, $\operatorname{Nat}\big(\cM_{n}(\blank, X)|_{\cW_{n}}, F|_{\cW_{n}}\big)$ is therefore the kernel of $F(j) : F(W_{0}) \to F(W_{1})$, which is $R_{0}F(X)$, and the transformation $\beta \mapsto F(\beta)(x)$ corresponds to $F(\alpha)(x) = \rho_{F}(x)$. A subfunctor of~$F$ that vanishes on~$\cW_{n}$ is contained in $\Ker \rho_{F}$, and $\Ker \rho_{F} = \ov{F}$ vanishes on~$\cW_{n}$, because $\rho_{F}$ is an isomorphism there. The covariant case is dual.
\end{proof}

In particular, the independence of the test presentations in Lemma~\ref{L:transfer} also follows from Proposition~\ref{P:Kan}. The description of~$\ov{F}$ is the analogue of Dean's description of the largest subfunctor vanishing on projectives in the defect recollement~\cite[Section~1]{De2}, and the relative setting $(\cM_{n}, \cW_{n})$ is of the kind considered in Part~III~\cite{Dec3}.

\begin{remark}\label{R:quote-or-follow}
If $F = F' \circ H$ for a functor $F' : \ab^{op} \to \ab$, then the functors and the transformation of Construction~\ref{C:transfer} are those of~\cite[Section~9]{Dec} for~$F'$, composed with~$H$. In general, $\ov{F}$ need not descend along~$H$, and neither need~$F$; this is the reason we follow the proofs of~\cite{Dec} rather than quote its statements.
\end{remark}

\begin{proposition}\label{P:R0-and-S1}
Let $X$ be a Moore space of type $(G,n)$.
\begin{enumerate}[label=\textup{(\alph*)}, leftmargin=*]
\item\label{I:R0S1} There are isomorphisms, natural on~$\cM_{n}$,
\begin{align*}
R_{0}F_{n}(X) &\simeq \Hom(G, \pi_{n}B), & S^{1}F_{n}(X) &\simeq \Ext(G, \pi_{n}B),\\
R_{0}F_{n+1}(X) &\simeq \Hom(G, \pi_{n+1}B), & S^{1}F_{n+1}(X) &\simeq \Ext(G, \pi_{n+1}B).
\end{align*}
\item\label{I:rho-is-eta} Under the first of these isomorphisms, $\rho_{F_{n}}(X) : \pi_{n}(G;B) \to \Hom(G, \pi_{n}B)$ sends the class of a map $\xi : X \to B$ to $\pi_{n}(\xi)$, where $\pi_{n}(X)$ is identified with $G$ by the Hurewicz isomorphism. In other words, $\rho_{F_{n}}$ is Hilton's homomorphism~$\eta$.
\end{enumerate}
\end{proposition}

\begin{proof}
\ref{I:R0S1} By Lemmas~\ref{L:values-on-wedges} and~\ref{L:transfer}, the functors $F_{n}^{\flat}$ and $F_{n+1}^{\flat}$ are isomorphic to $\Hom(\blank, \pi_{n}B)$ and $\Hom(\blank, \pi_{n+1}B)$ restricted to~$\free$, and we apply Example~\ref{EG:Hom-on-free}.

\ref{I:rho-is-eta} Let $\xi : X \to B$. By definition, $\rho_{F_{n}}(\xi) = \xi\alpha \in F_{n}(W_{0})$, which corresponds to $\pi_{n}(\xi\alpha) = \pi_{n}(\xi)\pi_{n}(\alpha) = \pi_{n}(\xi)\pi$ in $\Hom(P_{0}, \pi_{n}B)$. The isomorphism $\Hom(G, \pi_{n}B) \simeq \Ker \Hom(d, \pi_{n}B)$ is given by composition with~$\pi$.
\end{proof}

Hilton's commutative diagram expressing the naturality of~$\eta$ with respect to the homomorphisms $h^{*} : \pi_{n}(G_{2};B) \to \pi_{n}(G_{1};B)$ ``associated with'' a homomorphism $h : G_{1} \to G_{2}$~\cite[p.~30]{H} is now the naturality of the transformation $\rho_{F_{n}}$ on~$\cM_{n}$.

\section{The universal coefficient theorem}\label{S:UCT}

We are now ready to establish the first main result of this paper.

\begin{theorem}\label{T:UCT}
Let $n \geq 3$ and let $B$ be a pointed CW complex. For every object $X$ of~$\cM_{n}$ with a test presentation~\eqref{Eq:test}, the homomorphism $q^{*} : F_{n+1}(W_{1}) \to F_{n}(X)$ induces an isomorphism 
\[
\partial : S^{1}F_{n+1}(X) \lra \ov{F_{n}}(X),
\]
which is natural on~$\cM_{n}$, and the sequence 
\begin{equation}\label{Eq:UCT}
0 \lra S^{1}F_{n+1} \overset{\partial}\lra F_{n} \overset{\rho_{F_{n}}}\lra R_{0}F_{n} \lra 0
\end{equation}
of functors on~$\cM_{n}$ is exact. Evaluated at $X = M(G,n)$ and combined with Proposition~\ref{P:R0-and-S1}, it becomes Hilton's universal coefficient sequence
\[
0 \lra \Ext(G, \pi_{n+1}B) \overset{\partial}\lra \pi_{n}(G;B) \overset{\rho}\lra \Hom(G, \pi_{n}B) \lra 0,
\]
with $\rho = \eta$ and $\partial = \bar{\eta}$ in the notation of~\cite[p.~30]{H}.
\end{theorem}

\begin{proof}
By Lemma~\ref{L:standard}\ref{I:Puppe}, the test presentation~\eqref{Eq:test} gives rise to an exact sequence 
\[
F_{n+1}(W_{0}) \overset{F_{n+1}(j)}\lra F_{n+1}(W_{1}) \overset{q^{*}}\lra F_{n}(X) \overset{F_{n}(\alpha)}\lra F_{n}(W_{0}) \overset{F_{n}(j)}\lra F_{n}(W_{1}),
\]
because $F_{n+1}(j) = (\Sigma j)^{*}$. This is Hilton's sequence~\cite[(5.1)]{H}. Exactness at $F_{n}(W_{0})$ says that the image of $F_{n}(\alpha)$ is $\Ker F_{n}(j) = R_{0}F_{n}(X)$, that is, $\rho_{F_{n}}$ is an epimorphism. Exactness at $F_{n}(X)$ says that $\ov{F_{n}}(X) = \Ker F_{n}(\alpha)$ is the image of~$q^{*}$. Exactness at $F_{n+1}(W_{1})$ says that the kernel of~$q^{*}$ is the image of $F_{n+1}(j)$. Hence $q^{*}$ induces an isomorphism from $S^{1}F_{n+1}(X) = \Cok F_{n+1}(j)$ onto $\ov{F_{n}}(X)$, and \eqref{Eq:UCT} is exact at each object. The identification with Hilton's maps follows from Proposition~\ref{P:R0-and-S1}\ref{I:rho-is-eta} and the definition of~$\bar{\eta}$ in~\cite[p.~30]{H}.

It remains to prove the naturality of~$\partial$. Let $\varphi : X \to X'$ be a morphism in~$\cM_{n}$, and let $w_{0}$ and~$w_{1}$ be as in the proof of Lemma~\ref{L:transfer}. By Lemma~\ref{L:standard}\ref{I:Puppe}, there is a map $\varphi'' : X \to X'$ with $\varphi''\alpha = \alpha' w_{0}$ and $q'\varphi'' = (\Sigma w_{1}) q$. Then $H(\varphi'')\pi = \pi' f_{0} = H(\varphi)\pi$, hence $H(\varphi'') = H(\varphi)$, and $\varphi - \varphi'' \in \cI$. If $\theta : \Sigma W'_{1} \to B$, then 
\[
F_{n}(\varphi)\big(\theta q'\big) = \theta q' \varphi = \theta q' \varphi'' + \theta q'(\varphi - \varphi'') = \theta (\Sigma w_{1}) q,
\]
because $q'(\varphi - \varphi'') = 0$ by Lemma~\ref{L:n-connected}, as $\Sigma W'_{1}$ is $n$-connected. Since $S^{1}F_{n+1}(\varphi)$ is induced by $F_{n+1}(w_{1}) = (\Sigma w_{1})^{*}$, this says that $F_{n}(\varphi)\, \partial = \partial\, S^{1}F_{n+1}(\varphi)$.
\end{proof}

As an exact sequence natural with respect to maps of Moore spaces, the theorem is also stated in~\cite[Proposition~1.3.4]{Ba}. What is new here is its identification with the first row of the right fundamental sequence of~$F_{n}$.

\begin{remark}\label{R:what-is-used}
Let us point out which parts of~\cite{Dec} the proof follows. The exactness of~\eqref{Eq:UCT} at~$F_{n}$ and at~$R_{0}F_{n}$ is the exactness of the first row of the right fundamental sequence~\eqref{Eq:rfs}, which is established in~\cite[Theorem~9.2]{Dec} for half-exact functors. Two features simplify matters here. First, half-exactness of~$F_{n}$ is used only on test presentations, where it is supplied by the Puppe sequence. Second, since syzygy modules of abelian groups are free, the term $\ov{F_{n}} \circ \Omega$ in~\eqref{Eq:rfs} vanishes: in~$\cM_{n}$, it is $\ov{F_{n}}(W_{1})$, and $\ov{F}(W) = 0$ for every $W$ in~$\cW_{n}$, because $W$ has the test presentation $0 \to W \overset{\id}\to W$. Thus $\rho_{F_{n}}$ must be an epimorphism. The identification of~$\ov{F_{n}}$ with the first satellite of the neighboring functor $F_{n+1}$, on the other hand, uses the connecting map~$q$ and has no counterpart in~\cite[Section~9]{Dec}. It is parallel to~\cite[Proposition~8.3]{Dec}, where a connecting homomorphism identifies the homology functor $H_{n+1}(\mathbf{C} \otimes \blank)$ of a flat complex with the first left satellite of $H_{n}(\mathbf{C} \otimes \blank)$.
\end{remark}

\begin{remark}\label{R:collapse}
The remaining terms of the right fundamental sequence of~$F_{n}$ can be computed in the same way, with the higher derived functors defined by applying $F_{n}$ to test presentations. Since test presentations have length one, $R_{i}F_{n} = 0$ for $i \geq 2$, while $S^{1}F_{n} \simeq R_{1}F_{n} \simeq \Ext(\blank, \pi_{n}B) \circ H$ by Proposition~\ref{P:R0-and-S1}. Thus the whole right fundamental sequence of~$F_{n}$ reduces to the universal coefficient sequence~\eqref{Eq:UCT} and the isomorphism $S^{1}F_{n} \simeq R_{1}F_{n}$. Note that, for $n \geq 4$ and via the equivalence $\cM_{n-1} \simeq \cM_{n}$ of Remark~\ref{R:spectra}, $S^{1}F_{n}$ is the kernel term of the universal coefficient sequence for $\pi_{n-1}(\blank;B)$, so that the satellites link the universal coefficient sequences of consecutive degrees.
\end{remark}

\begin{remark}[Maps in place of spaces]\label{R:maps}
Hilton also defines homotopy groups with coefficients of a map $\beta : B_{1} \to B_{2}$, namely $\pi_{m}(G;\beta) := \Pi_{1}\big(K'(G, m-1), \beta\big)$, the first homotopy group of the map~$\beta$ with source $K'(G,m-1)$~\cite[p.~26]{H}, and he observes that, in the exact sequence associated with an exact coefficient sequence, $B$ may be replaced by~$\beta$~\cite[p.~28]{H}. The same holds for Theorem~\ref{T:UCT}. If $\beta$ is a fibration with fiber~$B_{0}$, then $\pi_{m}(G;\beta) = \pi_{m-1}(G;B_{0})$~\cite[p.~27, Remark~2]{H}, and every map can be replaced by a fibration. Applying Theorem~\ref{T:UCT} to the homotopy fiber~$F_{\beta}$ of~$\beta$ in degree $n = m-1 \geq 3$, we obtain an exact sequence
\[
0 \lra \Ext\big(G, \pi_{m+1}(\beta)\big) \lra \pi_{m}(G;\beta) \lra \Hom\big(G, \pi_{m}(\beta)\big) \lra 0,
\]
where $\pi_{k}(\beta) := \pi_{k}(\Z;\beta) \simeq \pi_{k-1}(F_{\beta})$ are the homotopy groups of the map~$\beta$; if $\beta$ is an inclusion, these are the relative homotopy groups. The sequence is natural on~$\cM_{m-1}$ and with respect to maps of maps, as these induce maps of homotopy fibers, and the results of Sections~\ref{S:indeterminacy} and~\ref{S:Ab} apply with $B$ replaced by~$F_{\beta}$.
\end{remark}

\begin{remark}[The mod~$k$ form]\label{R:mod-k}
Much of the topological literature indexes homotopy groups with coefficients differently: for $k \geq 2$, one puts $\pi_{n}(X;\Z/k) := [P^{n}(k), X]$, where $P^{n}(k) = S^{n-1} \cup_{k} e^{n}$ is a Moore space of type $(\Z/k, n-1)$, see, e.g.,~\cite[Definition~1.1.6]{Ne}. Thus $\pi_{n}(X;\Z/k) = \pi_{n-1}(\Z/k; X)$ in Hilton's notation. Once a generator of~$\Z/k$ is fixed, there are isomorphisms $\Ext(\Z/k, A) \simeq A \otimes \Z/k$ and $\Hom(\Z/k, A) \simeq \Tor(A, \Z/k)$, natural in~$A$, and Theorem~\ref{T:UCT} becomes the familiar exact sequence
\[
0 \lra \pi_{n}(X) \otimes \Z/k \lra \pi_{n}(X;\Z/k) \lra \Tor\big(\pi_{n-1}(X), \Z/k\big) \lra 0, \qquad n \geq 4,
\]
which is~\cite[1.3.1]{Ne}, where it is proved for $n \geq 2$. In this form, the coefficient group is fixed, and the non-functoriality in the coefficients is not visible. It reappears in the action of the self-maps of~$P^{n}(k)$: the ideal $\cI\big(P^{n}(k), P^{n}(k)\big) \simeq \Ext(\Z/k, \Z/k \otimes \Z/2)$ is $\Z/2$ for even~$k$ and zero for odd~$k$, and its action on $\pi_{n}(X;\Z/k)$ is described by Theorem~\ref{T:chi}.

More generally, Neisendorfer defines $\pi_{n}(X;G) := [P^{n}(G), X]$ for a finitely generated abelian group $G = T \oplus F$, with $T$ finite and $F$ free, where $P^{n}(G)$ is a finite complex whose only nonzero reduced integral cohomology group is $G$, in degree~$n$; then $P^{n}(G)$ is homology equivalent to $M(F^{*}, n) \vee M(T^{*}, n-1)$, with $F^{*} = \Hom(F, \Z)$ and $T^{*} = \Hom(T, \Q/\Z)$~\cite[Proposition~1.1.5 and Definition~1.1.6]{Ne}. For an arbitrary~$G$, he extends the definition by a direct limit over the finitely generated subgroups~$H_{\alpha}$: each inclusion $H_{\alpha} \subseteq H_{\beta}$ is realized by a map $P^{n}(H_{\beta}) \to P^{n}(H_{\alpha})$, which need not be unique, and the limit is taken ``as long as we have sufficient uniqueness'', for instance in the cases of~\cite[Proposition~1.4.2]{Ne}; when $G$ is the union of a sequence of finitely generated subgroups, as for $\Q$, $\Z[1/p]$, $\Q/\Z$, and $\Z(p^{\infty})$, he chooses the realizations of the successive inclusions~\cite[Section~1.6]{Ne}. Thus Neisendorfer's groups are Hilton's groups with the coefficient group replaced by its dual, which turns the Hom-type sequence into the Tor-type sequence $0 \to \pi_{n}(X) \otimes G \to \pi_{n}(X;G) \to \Tor(\pi_{n-1}(X), G) \to 0$~\cite[Section~1.3, Exercise~1]{Ne}. In the language of Section~\ref{SS:object-functor}, this is conjugation by the object duality $T \mapsto T^{*}$ of finite abelian groups, extended by direct limits; stably, it is the Fuchs dual of Section~\ref{S:Fuchs-dual}. Neisendorfer points out that the maps $P^{n}(H) \to P^{n}(G)$ inducing a given homomorphism in cohomology are not unique in general, and he proves uniqueness in four cases, among them $G$ free, and $G$ finite of odd order with $n \geq 4$~\cite[Proposition~1.4.2]{Ne}; this is the vanishing of~$\cI$ for groups without elements of order~$2$, see Section~\ref{S:indeterminacy}. Theorems~\ref{T:descent} and~\ref{T:descent-dual} answer the complementary question: for which spaces~$X$ functoriality holds for all coefficient groups. In particular, if $X$ satisfies the conditions of Theorem~\ref{T:descent}, with $n-1$ in place of~$n$, then no choices are needed in Neisendorfer's direct limit, and the resulting groups are functorial in~$G$.
\end{remark}

\section{Hilton's indeterminacy}\label{S:indeterminacy}

As recalled in the introduction, a homomorphism $h : G_{1} \to G_{2}$ is induced by maps $M(G_{1},n) \to M(G_{2},n)$ whose homotopy classes are not determined by~$h$, so that Hilton's homomorphisms $h^{*} : \pi_{n}(G_{2};B) \to \pi_{n}(G_{1};B)$ ``associated with''~$h$ are not unique. Hilton shows that, for any two such homomorphisms $h^{*}$ and~$h^{**}$,
\[
h^{*} - h^{**} = \bar{\eta}_{1}\, \chi\, \eta_{2} \quad\text{for some}\quad \chi \in \Hom\big(\Hom(G_{2}, \pi_{n}B), \Ext(G_{1}, \pi_{n+1}B)\big),
\]
where the subscripts refer to the universal coefficient sequences for $G_{1}$ and~$G_{2}$~\cite[p.~30]{H}. Two maps inducing~$h$ differ by a morphism in~$\cI$, and $F_{n}$ is additive. Therefore, the indeterminacy of~$h^{*}$ is precisely the action of~$\cI$ on~$F_{n}$, which we now describe. The mechanism is elementary and is shared by the covariant functors of Section~\ref{S:Fuchs-dual}.

\begin{lemma}\label{L:ideal-action}
Let $\cJ$ be an ideal in an additive category~$\cC$, and let $0 \to K \overset{\iota}\to F \overset{p}\to L \to 0$ be an exact sequence of contravariant additive functors $\cC \to \ab$ such that $K$ and~$L$ vanish on~$\cJ$. Then, for every $\varphi : X \to X'$ in~$\cJ$, there is a unique homomorphism $\chi(\varphi) : L(X') \to K(X)$ with $F(\varphi) = \iota_{X} \circ \chi(\varphi) \circ p_{X'}$. The assignment $\varphi \mapsto \chi(\varphi)$ is additive, $\chi(\psi\varphi\psi') = K(\psi')\,\chi(\varphi)\,L(\psi)$ for all composable morphisms $\psi$ and~$\psi'$ of~$\cC$, and $F$ vanishes on~$\cJ^{2}$. The same holds for covariant functors, with $\chi(\varphi) : L(X) \to K(X')$ and $F(\varphi) = \iota_{X'} \circ \chi(\varphi) \circ p_{X}$.
\end{lemma}

\begin{proof}
We have $p_{X} F(\varphi) = L(\varphi) p_{X'} = 0$ and $F(\varphi) \iota_{X'} = \iota_{X} K(\varphi) = 0$. Hence $F(\varphi)$ takes values in $\iota_{X}K(X)$ and vanishes on $\iota_{X'}K(X')$, and $\chi(\varphi)$ exists; it is unique because $\iota_{X}$ is a monomorphism and $p_{X'}$ an epimorphism. Additivity and the formula for $\chi(\psi\varphi\psi')$ follow from uniqueness and the naturality of $\iota$ and~$p$. If $\varphi_{1}, \varphi_{2} \in \cJ$, then $\chi(\varphi_{2}\varphi_{1}) = K(\varphi_{1})\chi(\varphi_{2}) = 0$. The covariant case is dual.
\end{proof}

The lemma applies well beyond Hilton's theorem. If the outer terms of a short exact sequence of functors descend through the quotient by an ideal, then the entire obstruction to the descent of the middle term is the induced action~$\chi$ from one outer term to the other. This explains much of the structure of this paper.

\begin{proposition}\label{P:chi}
Let $\varphi : X \to X'$ be a morphism in~$\cI$. Then $F_{n}(\varphi)$ maps $F_{n}(X')$ into $\ov{F_{n}}(X)$ and vanishes on $\ov{F_{n}}(X')$. Consequently, there is a unique homomorphism
\[
\chi(\varphi) : R_{0}F_{n}(X') \lra S^{1}F_{n+1}(X) \quad\text{with}\quad F_{n}(\varphi) = \partial \circ \chi(\varphi) \circ \rho_{F_{n}}.
\]
The assignment $\varphi \mapsto \chi(\varphi)$ is additive. In particular, if $\varphi_{1}$ and $\varphi_{2}$ induce the same homomorphism in homology, then $F_{n}(\varphi_{1}) - F_{n}(\varphi_{2}) = \partial\, \chi(\varphi_{1} - \varphi_{2})\, \rho_{F_{n}}$, which is Hilton's formula.
\end{proposition}

\begin{proof}
By Lemma~\ref{L:transfer}, $R_{0}F_{n}$ and $S^{1}F_{n+1}$ vanish on~$\cI$, and $\partial : S^{1}F_{n+1} \to \ov{F_{n}}$ is a natural isomorphism by Theorem~\ref{T:UCT}. Hence Lemma~\ref{L:ideal-action} applies to the sequence~\eqref{Eq:UCT}. In particular, $F_{n}(\varphi)$ takes values in $\ov{F_{n}}(X)$ and vanishes on $\ov{F_{n}}(X')$.
\end{proof}

\begin{corollary}\label{C:I-squared}
The sub-stabilization $\ov{F_{n}}$ vanishes on~$\cI$, and $\cI^{2} = 0$.
\end{corollary}

\begin{proof}
The first statement is part of Proposition~\ref{P:chi}. For the second, let $\psi_{1} : X \to X'$ and $\psi_{2} : X' \to X''$ be morphisms in~$\cI$, and take $B := X''$. By Proposition~\ref{P:R0-and-S1}\ref{I:rho-is-eta}, $\rho_{F_{n}^{X''}}(\psi_{2}) = \pi_{n}(\psi_{2})$, which is $H(\psi_{2}) = 0$ up to the Hurewicz isomorphisms. Hence $\psi_{2} \in \ov{F^{X''}_{n}}(X')$, and $\psi_{2}\psi_{1} = F_{n}^{X''}(\psi_{1})(\psi_{2}) = 0$ by the first statement.
\end{proof}

Applied to $B = X'$, Theorem~\ref{T:UCT} computes the ideal~$\cI$ itself.

\begin{proposition}\label{P:I}
Let $X$ and~$X'$ be Moore spaces of types $(G_{1},n)$ and $(G_{2},n)$. Then $\cI(X, X') = \ov{F^{X'}_{n}}(X)$, and the isomorphism~$\partial$ of Theorem~\ref{T:UCT} for $B = X'$, combined with Lemma~\ref{L:pi_n+1}, yields an isomorphism
\[
\Ext(G_{1}, G_{2} \otimes \Z/2) \lra \cI(X, X'),
\]
natural on~$\cM_{n}$ in both variables. We denote the inverse image of $\varphi \in \cI(X,X')$ by $[\varphi] \in \Ext(G_{1}, G_{2} \otimes \Z/2)$.
\end{proposition}

\begin{proof}
By Proposition~\ref{P:R0-and-S1}\ref{I:rho-is-eta}, $\rho_{F^{X'}_{n}}$ is the homomorphism $[X, X'] \to \Hom(G_{1}, G_{2})$ induced by~$H$, up to the Hurewicz isomorphisms; its kernel is $\cI(X, X')$. By Theorem~\ref{T:UCT} and Proposition~\ref{P:R0-and-S1}\ref{I:R0S1}, $\ov{F^{X'}_{n}}(X) \simeq \Ext(G_{1}, \pi_{n+1}X')$, and $\pi_{n+1}X' \simeq G_{2} \otimes \Z/2$ by Lemma~\ref{L:pi_n+1}. Naturality in~$X$ is part of Theorem~\ref{T:UCT}, and naturality in~$X'$ follows from the naturality of the Puppe sequence in the target.
\end{proof}

The resulting short exact sequence
\[
0 \lra \Ext(G_{1}, G_{2} \otimes \Z/2) \lra [M(G_{1},n), M(G_{2},n)] \lra \Hom(G_{1}, G_{2}) \lra 0
\]
is due to Barratt and Baues, see the introduction; it also appears in~\cite[(1.1)]{Sa}, and, in the equivalent form with $\Hom(G_{1}[2], G_{2}/2G_{2})$ in place of $\Ext(G_{1}, G_{2} \otimes \Z/2)$, in~\cite[Proposition~2.1, Remark~2.2, and Corollary~3.20]{St}.

For $G_{1} = G_{2} = \Z/2$, we have $\cI(X,X') \simeq \Z/2$, in accordance with Hilton's example~\cite[p.~27]{H}. Since $G_{2} \otimes \Z/2$ is a vector space over~$\Z/2$, a computation with a free presentation of~$G_{1}$ gives 
\[
\Ext(G_{1}, G_{2} \otimes \Z/2) \simeq \Hom\big(\Tor(G_{1}, \Z/2), G_{2} \otimes \Z/2\big).
\]
Thus $\cI(X, X') = 0$ if $G_{1}$ has no elements of order~$2$ or if $G_{2}$ is $2$-divisible; for such groups, maps of Moore spaces are determined by their effect in homology. Proposition~\ref{P:I} and Corollary~\ref{C:I-squared} are known: they say that $H$ is a linear extension of~$\ab$ by the bifunctor $\Ext(\blank, \blank \otimes \Z/2)$, see~\cite[Corollary~1.3.10 and (1.3.11)]{Ba}, and they go back to Barratt's computations of track groups~\cite{Bar1, Bar2}. The point here is that they are consequences of Theorem~\ref{T:UCT}. The vanishing of~$\cI$ between Moore spaces of groups without elements of order~$2$, noted above, is the analogue for $n \geq 3$ of a splitting result of Baues and Hartl for $n = 2$~\cite[Corollary~5.2]{BH}. In Neisendorfer's convention (Remark~\ref{R:mod-k}), it appears as the uniqueness of maps between the complexes $P^{n}(G)$ for $G$ of odd order~\cite[Proposition~1.4.2(c), (d)]{Ne}.

Our next goal is to compute~$\chi$. Recall the homomorphism $\eta_{B} : \pi_{n}(B) \otimes \Z/2 \to \pi_{n+1}(B)$ from~\eqref{Eq:eta}.

\begin{theorem}\label{T:chi}
Let $X$ and~$X'$ be Moore spaces of types $(G_{1},n)$ and $(G_{2},n)$, and let $\varphi : X \to X'$ be a morphism in~$\cI$. Under the identifications of Proposition~\ref{P:R0-and-S1}, the homomorphism $\chi(\varphi) : \Hom(G_{2}, \pi_{n}B) \to \Ext(G_{1}, \pi_{n+1}B)$ is given by
\[
\chi(\varphi)(u) = \Ext\big(G_{1}, \eta_{B} \circ (u \otimes \Z/2)\big)\big([\varphi]\big).
\]
\end{theorem}

\begin{proof}
Choose a test presentation~\eqref{Eq:test} of~$X$. Since $\varphi\alpha = 0$ by Lemma~\ref{L:Mn}\ref{I:ideal}, the Puppe sequence for maps into~$X'$ shows that $\varphi$ extends along~$q$: there is $\psi : \Sigma W_{1} \to X'$ with $\varphi = \psi q$. By the definition of~$\partial$ for $B = X'$, the class $[\varphi]$ is the image of $\pi_{n+1}(\psi) \in \Hom(P_{1}, \pi_{n+1}X')$ in $\Ext(G_{1}, \pi_{n+1}X')$, where $\pi_{n+1}X'$ is identified with $G_{2} \otimes \Z/2$ by~$\eta_{X'}$.

Now let $\xi : X' \to B$ and $u := \rho_{F_{n}}(\xi) = \pi_{n}(\xi)$. Then $F_{n}(\varphi)(\xi) = \xi\psi q = \partial(\overline{\xi\psi})$, where $\overline{\xi\psi}$ is the image of $\pi_{n+1}(\xi\psi) = \pi_{n+1}(\xi)\pi_{n+1}(\psi)$ in $\Ext(G_{1}, \pi_{n+1}B)$. By the naturality of~\eqref{Eq:eta}, $\pi_{n+1}(\xi) \circ \eta_{X'} = \eta_{B} \circ (u \otimes \Z/2)$. Since the passage from $\Hom(P_{1}, \blank)$ to $\Ext(G_{1}, \blank)$ is natural, $\overline{\xi\psi} = \Ext\big(G_{1}, \eta_{B} \circ (u \otimes \Z/2)\big)([\varphi])$, and the claim follows from the uniqueness in Proposition~\ref{P:chi}.
\end{proof}

Theorem~\ref{T:chi} is the formula~(1.3.13) of Baues~\cite{Ba}, which he states in terms of the linear extension of the preceding paragraph. Here, it is obtained from the Puppe sequence used in the proof of Theorem~\ref{T:UCT}.

\begin{remark}\label{R:sharpening}
Theorem~\ref{T:chi} sharpens Hilton's statement: the homomorphisms~$\chi$ that occur are not arbitrary elements of $\Hom\big(\Hom(G_{2}, \pi_{n}B), \Ext(G_{1}, \pi_{n+1}B)\big)$; they are the images of the elements of $\Ext(G_{1}, G_{2} \otimes \Z/2)$, a group that does not depend on~$B$, under a homomorphism determined by composition with the Hopf map in~$B$.
\end{remark}

\section{The view from abelian groups}\label{S:Ab}

Over~$\ab$, one can quote the results of~\cite{Dec}; over Moore spaces, one follows their proofs. The following theorem says exactly when the first route is open. We say that $F_{n}$ \emph{descends along~$H$} if there is a functor $F' : \ab^{op} \to \ab$ with $F_{n} \simeq F' \circ H$.

\begin{theorem}\label{T:descent}
For a pointed CW complex~$B$ and $n \geq 3$, the following conditions are equivalent.
\begin{enumerate}[label=\textup{(\roman*)}, leftmargin=*]
\item\label{I:descends} $F_{n} = \pi_{n}(\blank;B)$ descends along~$H$.
\item\label{I:kills-I} $F_{n}(\varphi) = 0$ for every morphism $\varphi$ in~$\cI$.
\item\label{I:chi-zero} $\chi(\varphi) = 0$ for every morphism $\varphi$ in~$\cI$.
\item\label{I:Ext-zero} $\Ext(\blank, \eta_{B}) = 0$.
\item\label{I:injective} $\eta_{B} : \pi_{n}(B) \otimes \Z/2 \to \pi_{n+1}(B)$ factors through an injective abelian group.
\item\label{I:divisible} For every $a \in \pi_{n}(B)$, the element $a \circ \eta_{n}$ lies in the maximal divisible subgroup of~$\pi_{n+1}(B)$.
\end{enumerate}
In particular, if $\pi_{n+1}(B)$ is reduced, for instance finitely generated, these conditions are equivalent to $\eta_{B} = 0$.
\end{theorem}

\begin{proof}
\ref{I:descends}$\Rightarrow$\ref{I:kills-I}. If $F_{n} \simeq F' \circ H$, then $F'$ is additive, because $H$ is full and $F_{n}$ is additive; hence, by the naturality of the isomorphism $F_{n} \simeq F' \circ H$, the homomorphism $F_{n}(\varphi)$ corresponds to $F'(H\varphi) = F'(0) = 0$, and $F_{n}(\varphi) = 0$ for $\varphi \in \cI$. 

\ref{I:kills-I}$\Rightarrow$\ref{I:descends}. Since $H$ is full and essentially surjective, we may define $F'$ on an abelian group~$G$ as $F_{n}(X_{G})$ for a chosen Moore space $X_{G}$ of type $(G,n)$, and on a homomorphism~$h$ as $F_{n}(\varphi)$ for any~$\varphi$ inducing~$h$; by~\ref{I:kills-I} and the additivity of~$F_{n}$, this does not depend on the choice of~$\varphi$.

\ref{I:kills-I}$\Leftrightarrow$\ref{I:chi-zero}. This follows from $F_{n}(\varphi) = \partial\, \chi(\varphi)\, \rho_{F_{n}}$, as $\partial$ is a monomorphism and $\rho_{F_{n}}$ is an epimorphism.

\ref{I:chi-zero}$\Leftrightarrow$\ref{I:Ext-zero}. By Theorem~\ref{T:chi} and Proposition~\ref{P:I}, \ref{I:chi-zero} says that $\Ext\big(G_{1}, \eta_{B} \circ (u \otimes \Z/2)\big) = 0$ for all abelian groups $G_{1}$ and~$G_{2}$ and all homomorphisms $u : G_{2} \to \pi_{n}B$. This clearly follows from~\ref{I:Ext-zero}. Conversely, take $G_{2} = \pi_{n}B$ and $u = \id$.

\ref{I:Ext-zero}$\Leftrightarrow$\ref{I:injective}. Let $V := \pi_{n}(B) \otimes \Z/2$ and let $0 \to V \to J \to C \to 0$ be exact with $J$ injective. Under~\ref{I:Ext-zero}, the image of the class of this extension under $\Ext(C, \eta_{B})$ vanishes, that is, the pushout along~$\eta_{B}$ splits, and therefore $\eta_{B}$ extends along the embedding $V \to J$. Conversely, if $\eta_{B}$ factors through an injective abelian group~$J'$, then $\Ext(\blank, \eta_{B})$ factors through $\Ext(\blank, J') = 0$.

\ref{I:injective}$\Leftrightarrow$\ref{I:divisible}. Injective abelian groups are the divisible ones. The image of a divisible group is divisible, hence contained in the maximal divisible subgroup~$D$ of~$\pi_{n+1}(B)$; conversely, $D$ is itself injective. 
\end{proof}

\begin{remark}\label{R:descent-literature}
Baues considers, for every space~$X$, the subgroup $\pi'_{n}(A, X)$ of $\pi_{n}(A;X) = [M(A,n), X]$ consisting of the elements~$\xi$ with $\eta_{X} \circ (\rho(\xi) \otimes \Z/2) = 0$, and shows that $\pi'_{n}$ is a bifunctor on $\ab^{op} \times \Ho$~\cite[(1.3.14)]{Ba}. If $\eta_{X} = 0$, then $\pi'_{n}(A,X) = \pi_{n}(A;X)$, and one obtains the implication \ref{I:divisible}$\Rightarrow$\ref{I:descends} of Theorem~\ref{T:descent} in the case $\eta_{X} = 0$. Baues also describes $\pi_{n}(A;X)$ as a functor on~$\cM_{n}$ in terms of~$\eta_{X}$~\cite[Theorem~1.6.11]{Ba} and, for finitely generated $A$ and $\pi_{n}(X)$, gives a criterion for the pointwise splitting of the universal coefficient sequence~\cite[Corollary~1.6.12]{Ba}. The latter is a pointwise question, different from the descent question answered by Theorem~\ref{T:descent}. We have not found the equivalence of~\ref{I:descends} and~\ref{I:injective}, or the role of the maximal divisible subgroup, in the literature, including the work of Strickland~\cite{St} and Saihi~\cite{Sa} on the category of Moore spectra.
\end{remark}

\begin{corollary}\label{C:split}
Under the equivalent conditions of Theorem~\ref{T:descent}, let $F'$ be the functor on~$\ab$ with $F_{n} \simeq F' \circ H$. Then $F'$ is half-exact, Hilton's sequence~\eqref{Eq:Hilton-UCT} is the first row of the right fundamental sequence of~$F'$ in the sense of~\cite[Section~9]{Dec}, and it splits naturally in~$G$. Conversely, if the sequence~\eqref{Eq:UCT} splits naturally on~$\cM_{n}$, then the conditions of Theorem~\ref{T:descent} hold.
\end{corollary}

\begin{proof}
Half-exactness of~$F'$ follows from the Puppe sequence of a cofiber sequence realizing a short exact sequence of abelian groups~\cite[p.~28]{H}. By Remark~\ref{R:quote-or-follow}, the sequence~\eqref{Eq:UCT} is obtained from the first row of the right fundamental sequence of~$F'$ by composing with~$H$; in particular, $R_{0}F' \simeq \Hom(\blank, \pi_{n}B)$ is representable. For the splitting, we use the argument of~\cite[Corollary~9.5]{Dec}: representable functors are projective. Explicitly, choose $\xi_{0} \in F'(\pi_{n}B)$ with $\rho_{F'}(\xi_{0}) = \id_{\pi_{n}B}$, which is possible since $\rho_{F'}$ is an epimorphism, and put $\sigma_{G}(u) := F'(u)(\xi_{0})$ for $u \in \Hom(G, \pi_{n}B)$. By the naturality of~$\rho_{F'}$, $\rho_{F'}\sigma_{G}(u) = \id_{\pi_{n}B} \circ u = u$, and $\sigma$ is natural in~$G$ by construction. Conversely, a natural splitting of~\eqref{Eq:UCT} on~$\cM_{n}$ gives $F_{n} \simeq S^{1}F_{n+1} \oplus R_{0}F_{n}$, and both summands descend along~$H$ by Lemma~\ref{L:transfer}.
\end{proof}

Thus Hilton's sequence splits naturally in the coefficient group exactly when $\pi_{n}(\blank;B)$ is a functor on abelian groups, and Theorem~\ref{T:descent} says when this happens.

The splitting depends on the choice of~$\xi_{0}$, that is, on the choice of a map $M(\pi_{n}B, n) \to B$ inducing the identity on~$\pi_{n}$; it is natural in~$G$, and the construction does not give naturality in~$B$.

\begin{remark}\label{R:defect-recollement}
After descent, Hilton's sequence is an instance of the defect recollement of Dean and Russell. For an abelian category~$\mathcal{A}$ with enough projectives, let $w : \mathrm{fp}(\mathcal{A}^{op}, \ab) \to \mathcal{A}$ be Auslander's defect, the exact left adjoint of the Yoneda embedding~$Y$, and $\mathrm{fp}_{0}(\mathcal{A}^{op}, \ab)$ its kernel. In the resulting recollement~\cite[Section~1]{De2}, $Y \circ w$ is the zeroth right-derived functor~$R_{0}$, the unit of the adjunction is~$\rho$, and the right adjoint of the inclusion of $\mathrm{fp}_{0}$ sends~$F$ to the largest subfunctor $F_{0}$ of~$F$ in $\mathrm{fp}_{0}$, described in~\cite{De2} as the set of elements annihilated by all morphisms that factor through a projective; this is the sub-stabilization~$\ov{F}$. Under the conditions of Theorem~\ref{T:descent}, the functor~$F'$ of Corollary~\ref{C:split} is finitely presented, being isomorphic to $\Ext(\blank, \pi_{n+1}B) \oplus \Hom(\blank, \pi_{n}B)$; indeed, an injective copresentation $0 \to \pi_{n+1}B \to I^{0} \to I^{1} \to 0$ exhibits $\Ext(\blank, \pi_{n+1}B)$ as the cokernel of $\Hom(\blank, I^{0}) \to \Hom(\blank, I^{1})$, a morphism of representable functors; its defect is $wF' = \pi_{n}(B)$, and Hilton's sequence is the sequence $0 \to F'_{0} \to F' \to Y w F' \to 0$ of the recollement. Since $\ab$ is hereditary, the defect recollement is a MacPherson--Vilonen construction, glued along $0 \to \underline{Y}$, where $\underline{Y}A = \underline{\Hom}(\blank, A)$ is the functor of homomorphisms modulo those that factor through a projective~\cite[Theorem~2.9]{De2}, and $\underline{\Hom}(\blank, A)$ is projective in $\mathrm{fp}_{0}(\ab^{op}, \ab)$~\cite[Corollary~2.3]{De2}. In these terms, $F'$ corresponds to a morphism $g : F'^{0} \to \underline{\Hom}(\blank, wF')$ with kernel~$F'_{0}$; as $\rho_{F'}$ is an epimorphism, so is~$g$, and the natural splitting of Corollary~\ref{C:split} can also be obtained by splitting~$g$, using this projectivity.
\end{remark}

\begin{example}\label{EG:GEM}
Let $B$ be a (weak) product of Eilenberg--MacLane spaces, $B = \prod_{m} K(A_{m}, m)$. For $a \in \pi_{n}(B)$, the components of $a \circ \eta_{n}$ in $\pi_{n+1}K(A_{m}, m)$ vanish for $m \neq n+1$, and the component in $K(A_{n+1}, n+1)$ vanishes because $a$ has a null-homotopic component there. Thus $\eta_{B} = 0$, and Corollary~\ref{C:split} applies. By the Dold--Thom theorem, the infinite symmetric product $SP^{\infty}Y$ of a connected CW complex~$Y$ has the homotopy type of such a product, with $A_{m} = H_{m}(Y)$~\cite[p.~31]{H}. Hilton considers the groups $H_{r}(G;Y) := [M(G,r), SP^{\infty}Y]$ and the resulting exact sequence
\[
0 \lra \Ext\big(G, H_{r+1}(Y)\big) \lra H_{r}(G; Y) \lra \Hom\big(G, H_{r}(Y)\big) \lra 0,
\]
which he shows to split~\cite[pp.~30--31]{H}. For $r \geq 3$, Corollary~\ref{C:split} shows, in addition, that $H_{r}(\blank;Y)$ is a functor on abelian groups and that the splitting can be chosen natural in~$G$. This is consistent with Baues' identification of $H_{r}(G;Y)$ with the group of homotopy classes of chain maps $C_{*}M(G,r) \to C_{*}Y$ between cellular chain complexes~\cite[(2.4.14)]{Ba}, which is visibly functorial in~$G$.
\end{example}

\begin{example}\label{EG:sphere}
Let $B$ be a Moore space of type $(A, n)$, for instance $B = S^{n}$. By Lemma~\ref{L:pi_n+1}, $\eta_{B}$ is an isomorphism onto $\pi_{n+1}(B) \simeq A \otimes \Z/2$, a vector space over~$\Z/2$, which has no nonzero divisible subgroups. Hence $\pi_{n}(\blank; B)$ descends along~$H$ if and only if $A$ is $2$-divisible. This can also be seen directly: if $0 \neq \varphi \in \cI(X, B)$, which exists for $X = M(\Z/2, n)$ when $A \otimes \Z/2 \neq 0$, then $F_{n}(\varphi)(\id_{B}) = \varphi \neq 0$. For $B = S^{n}$ and $X = M(\Z/2,n)$, the morphism~$\varphi$ is the composition of the map $M(\Z/2, n) \to S^{n+1}$ collapsing the $n$-skeleton with $\eta_{n}$.
\end{example}

\begin{example}\label{EG:mod-2}
Let $B = M(\Z/2, n)$ be the mod~$2$ Moore space. Then $\pi_{n}(\Z/2; B) = [B, B]$ is cyclic of order~$4$: the identity map of the mod~$2$ Moore space has order~$4$, see~\cite[Proposition~1.6.5 and Corollary~1.4.10]{Ba}, \cite{Bar2}, \cite[Propositions~4.8.1, 4.8.2, and Corollary~4.8.3]{Ne}, \cite[Proposition~4.1]{St}, and~\cite[Proposition~4]{Sch10}; for self-maps of mod~$p^{r}$ Moore spaces, see~\cite[Propositions~6.1.4, 6.1.5, and~6.1.7]{Ne}. Theorem~\ref{T:UCT} presents this group as an extension of $\Hom(\Z/2, \Z/2) \simeq \Z/2$ by $\Ext(\Z/2, \Z/2 \otimes \Z/2) \simeq \Z/2$, which therefore does not split. Here $2 \cdot \id_{B}$ is the nonzero element of $\cI(B,B)$; by Proposition~\ref{P:I}, it corresponds to the generator of $\Ext(\Z/2, \Z/2)$, and Theorem~\ref{T:UCT} identifies it with the composition $B \to S^{n+1} \overset{\eta_{n}}\lra S^{n} \to B$ of the collapse map, the Hopf map, and the inclusion of the bottom cell, as in~\cite[Proposition~4.8.2]{Ne}. In particular, the functor $R_{0}F_{n} \simeq \Hom(\blank, \Z/2) \circ H$ is not a projective object in the category of additive functors on~$\cM_{n}$, for otherwise the epimorphism $\rho_{F_{n}}$ would split; compare the proof of Corollary~\ref{C:split}.
\end{example}

\begin{example}\label{EG:nonzero-Hopf}
The condition of Theorem~\ref{T:descent} is strictly weaker than $\eta_{B} = 0$. For abelian groups $A$ and~$C$ and a homomorphism $\theta : A/2A \to C$, there is a spectrum~$E$ with $\pi_{0}(E) = A$, $\pi_{1}(E) = C$, and $\pi_{i}(E) = 0$ otherwise, on which multiplication by the Hopf class $\eta \in \pi^{s}_{1}$ is $\theta$ composed with the projection $A \to A/2A$~\cite[Lemma~6.5 and Proposition~6.2]{St}. Take $A = \Z/2$, $C = \Q/\Z \oplus \Z/2$, and $\theta(1) = (\tfrac{1}{2}, 0)$, and let $B := \Omega^{\infty}\Sigma^{n}E$. Then $\pi_{n}(B) = \Z/2$ and $\pi_{n+1}(B) = \Q/\Z \oplus \Z/2$, and, since composition with~$\eta_{n}$ on the homotopy of an infinite loop space is multiplication by~$\eta$, $\eta_{B}$ sends the generator to $(\tfrac{1}{2}, 0) \neq 0$. This element lies in the divisible subgroup~$\Q/\Z$, so $\pi_{n}(\blank; B)$ descends along~$H$ by Theorem~\ref{T:descent}. Both outer terms of Hilton's sequence, $\Ext(G, \pi_{n+1}B) \simeq \Ext(G, \Z/2)$ and $\Hom(G, \Z/2)$, are nonzero for $G = \Z/2$.
\end{example}

\section{Eckmann--Hilton duality and Fuchs's thesis}\label{S:EH}

\subsection{Duality of spaces}\label{SS:EH-spaces}
Hilton's notes~\cite{H} are devoted to the duality of Eckmann and Hilton, under which Moore spaces correspond to Eilenberg--MacLane spaces. The dual of the group $\pi_{n}(G;B) = [M(G,n), B]$ is the cohomology group $H^{n}(A;G) = [A, K(G,n)]$ of a space~$A$~\cite[p.~8]{H}, and the dual of Hilton's sequence~\eqref{Eq:Hilton-UCT} is the universal coefficient sequence for cohomology
\[
0 \lra \Ext\big(H_{n-1}(A), G\big) \lra H^{n}(A;G) \lra \Hom\big(H_{n}(A), G\big) \lra 0.
\]
The variances are reversed: $H^{n}(A;G)$ is covariant in the coefficient group, and the outer terms involve the homology of the fixed space~$A$ rather than the homotopy of~$B$. More importantly, the obstacle described in the introduction disappears. A homomorphism $G_{1} \to G_{2}$ is induced by a map $K(G_{1}, n) \to K(G_{2},n)$ whose homotopy class is determined by it~\cite[p.~26]{H}, \cite[Chapter~V, Theorem~(7.2)]{Wh}; in other words, $\pi_{n}$ is an equivalence from the homotopy category of Eilenberg--MacLane spaces of type $(\blank, n)$ onto~$\ab$, see also~\cite[Section~2]{BH}. Consequently, $G \mapsto H^{n}(A;G)$ is a functor on~$\ab$, and the dual theorem can be treated over~$\ab$, quoting the results of~\cite{Dec} as stated. In fact, it is a special case of the universal coefficient theorem for the cohomology of complexes established in~\cite[Section~5]{Dec}, where the sequence above appears as the first row of the right fundamental sequence of the covariant functor $H^{n}(\mathbf{C}, \blank)$, with $\mathbf{C}$ the singular chain complex of~$A$. In this picture, the role of the wedges of $n$-spheres, which are the Moore spaces of free abelian groups, is played by the Eilenberg--MacLane spaces of injective abelian groups, and the role of test presentations is played by the fiber sequences $K(G,n) \to K(I^{0},n) \to K(I^{1},n)$ realizing injective coresolutions $0 \to G \to I^{0} \to I^{1} \to 0$.

\subsection{Duality of functors: Fuchs's thesis}\label{SS:EH-functors}
Fuchs~\cite{F61} proposed that the duality of Eckmann and Hilton should be understood as a duality of functors rather than of spaces. With Shvarts, he made this precise: theorems that are dual in the sense of Eckmann and Hilton are those that follow from mutually dual theorems about functors~\cite{FS62}. Shvarts then constructed the duality of functors in a wide class of categories, which includes abelian groups, topological spaces with and without base point, sets, partially ordered sets, lattices, and, through their unit balls, Banach spaces~\cite{Sh63}; Mityagin and Shvarts developed it for Banach spaces~\cite{MS}. We refer to the resulting principle, that a duality of objects should be replaced by a duality of functors, as \emph{Fuchs's thesis}.

The setting of~\cite{Sh63} is, in today's terms, a concrete closed symmetric monoidal category with limits: there is an internal Hom $H(X,Y)$ whose underlying set is the set of morphisms $X \to Y$, a symmetric tensor product adjoint to it, and a unit object~$I$ with $H(I, \blank) \simeq \id$. Put $\Omega_{A} := H(A, \blank)$ and $\Sigma_{A} := A \otimes \blank$. For a functor~$F$ compatible with the internal Homs, the dual functor is
\[
DF(A) := H(F, \Sigma_{A}),
\]
the object of natural maps from~$F$ to~$\Sigma_{A}$. The enriched Yoneda lemma $H(\Omega_{A}, F) = F(A)$ gives $D\Omega_{A} = \Sigma_{A}$ and $D\Sigma_{A} = \Omega_{A}$, and there is a natural correspondence between $H(G, DF)$ and $H(F, DG)$~\cite[Propositions~3--5]{Sh63}. In based spaces, where $\Sigma_{A} X = A \wedge X$ and $\Omega_{A} X = X^{A}$, these statements are due to Fuchs~\cite{F61}, who also showed that they characterize~$D$~\cite[Theorem~3.1]{F66}; the Yoneda lemma in this form was found independently by Hilton and Rees~\cite[Lemma~1.1]{HiR}, see~\cite[\S1]{F66}. A functor~$F$ is \emph{reflexive} if the canonical map $F \to D^{2}F$ is an isomorphism; in Fuchs's view, the reflexive functors form the proper domain of the duality. The note~\cite{F61} also states that $D^{3} = D$~\cite[Theorem~1]{F61}; in~\cite[\S3]{F66}, Fuchs points out that this was not proved and that he does not know whether it holds in general. Fuchs's motivation is stated at the outset of~\cite{F61}: Eckmann--Hilton duality had no precise definition, the dual of a theorem required a separate proof, and some theorems, the K\"unneth formula among them, could not be dualized at all. In abelian groups, Fuchs's definition reads $DS(C) = \operatorname{Nat}(S, C \otimes \blank)$~\cite{F67}, which is the formula that defines the duality of Auslander, Gruson, and Jensen on finitely presented functors~\cite{A84, GJ}, see also~\cite{DR, MR-2}. In the model theory of modules, the same duality appears as the elementary duality~$D$ of pp formulas, and Dean expresses the defect of a pp-pair through it: $w(\varphi/\psi) \simeq (D\psi)R/(D\varphi)R$~\cite[Section~5]{De2}.

Fuchs and Shvarts also developed a homotopy theory of functors~\cite{FS62}. They define homotopy and cohomology groups $\pi_{i}(S,T)$ and $H^{i}(S,T)$ of a functor~$S$ with coefficients in a functor~$T$, prove that $\pi_{i}(S,T) = H^{i}(DS, DT)$ for reflexive~$S$, and show that the long exact sequences of fibrations and cofibrations of functors are carried into each other by~$D$. Among the special cases they list are the exact sequences of homotopy and cohomology groups induced by an exact coefficient sequence $0 \to G' \to G \to G'' \to 0$, that is, the sequences of~\cite[Chapter~4]{H} on which Hilton's proof of~\eqref{Eq:Hilton-UCT} is based. They also state a composition theorem, $D(T \circ U) = DT \circ DU$ for reflexive~$U$, without proof; in abelian groups, Fuchs proves such a formula under finiteness conditions~\cite[Theorems~3 and~5]{F67}.

\subsection{Object duality and functor duality}\label{SS:object-functor}
Fuchs's thesis is supported by a precise comparison. Suppose that the category has an object~$J$, and put $\widehat{X} := H(X, J)$. Shvarts calls $J$ \emph{universal} if the canonical morphism $X \to \widehat{\widehat{X}}$ is a normal embedding for every~$X$. For such~$J$, the natural morphism
\[
DF(A) \lra \widehat{F(\widehat{A})}
\]
is a normal embedding for every functor~$F$ and every object~$A$~\cite[Theorem~1$'$]{Sh63}: an isometry for Banach spaces, with $\widehat{A}$ the conjugate space; a monomorphism for abelian groups, with $\widehat{A}$ the Pontryagin dual regarded as a discrete group; and a homeomorphism onto a subspace for completely regular based spaces, with $\widehat{A}$ the space of maps of~$A$ into an interval. Thus the functor dual is always contained in the conjugate of~$F$ by the object duality. If the object duality is perfect, that is, $X \simeq \widehat{\widehat{X}}$ for all~$X$, the two coincide, $DF(A) = \widehat{F(\widehat{A})}$, and $D$ is reflexive~\cite[\S1]{F67}. Examples are Pontryagin duality for locally compact abelian groups~\cite[\S1]{F67} and finite abelian groups with $J = \Q/\Z$, where $D^{2} = \id$ for all functors~\cite[Theorem~1]{F67}. For Banach spaces, $DF(X)$ is isometric to a subspace of $F(X^{*})^{*}$; in a category of reflexive spaces closed under duals, equality holds for finite-dimensional~$X$ and, for all~$X$, for functors of type~$\Sigma$~\cite[Theorems~8--10]{MS}. In module categories, the same pattern describes the AGJ duality.

\begin{example}\label{EG:AGJ-Matlis}
Let $\Lambda$ be an artin algebra over a commutative artinian ring~$k$, and let $\mathsf{D} = \Hom_{k}(\blank, E)$ be the Matlis duality, where $E$ is an injective envelope of $k/\operatorname{rad} k$. For every finitely presented functor~$F$ on finitely generated left $\Lambda$-modules and every finitely generated right $\Lambda$-module~$M$, the AGJ dual of~$F$ is given by
\[
F^{\vee}(M) = \operatorname{Nat}(F, M \otimes_{\Lambda} \blank) \simeq \mathsf{D}\,F(\mathsf{D}M),
\]
naturally in $F$ and~$M$. Indeed, both sides are exact contravariant functors of~$F$, the left side by~\cite{A84, GJ} and the right side because $\mathsf{D}$ is exact. On representable functors they agree: for $F = \Hom_{\Lambda}(X, \blank)$, adjunction gives $\mathsf{D}\Hom_{\Lambda}(X, \mathsf{D}M) \simeq \mathsf{D}\mathsf{D}(M \otimes_{\Lambda} X) \simeq M \otimes_{\Lambda} X$, naturally in~$X$. As every finitely presented functor has a presentation by representable functors, the two sides agree in general. Thus, over an artin algebra, the AGJ duality is conjugation by the Matlis duality; over an arbitrary ring, where no such object duality exists, only the duality of functors remains. In the form $F^{*} \simeq (F^{\vee})_{*}$, where $F^{*}(M) = \mathsf{D}F(M)$ and $(F^{\vee})_{*}(M) = F^{\vee}(\mathsf{D}M)$, this description is due to Dean~\cite[Proposition~3.28]{De}.
\end{example}

In the same way, for finite spectra, maps out of~$A$ are the same as smashing with the Spanier--Whitehead dual of~$A$, so that the duality of functors is conjugation by Spanier--Whitehead duality. Where no appropriate object duality is available, as for abelian groups in general, modules over arbitrary rings, and based spaces, only the duality of functors survives; in abelian groups, Fuchs then obtains $D^{3} = D$, and only under boundedness conditions~\cite[Theorems~2 and~4]{F67}.

\subsection{Two duals of Hilton's theorem}\label{SS:two-duals}
Under Fuchs's duality, Hilton's group $\pi_{n}(G;B)$, which is $\pi_{0}$ of $\Omega_{A}B$ with $A = M(G,n)$, is paired not with the cohomology $H^{n}(A;G)$ but with the functor $\Sigma_{A} B = M(G,n) \wedge B$. Note the change of variable: Fuchs's operator~$D$ acts on $\Omega_{A}$ and~$\Sigma_{A}$ as functors of the space variable, with $A = M(G,n)$ fixed, while the fundamental sequences of Theorems~\ref{T:UCT} and~\ref{T:UCT-dual} are taken in the variable~$A$, on~$\cM_{n}$. Accordingly, by the Fuchs dual of Hilton's theorem we mean the universal coefficient theorem for the paired functor; we do not claim a general theorem carrying the fundamental sequences of a functor into those of its dual, see Remark~\ref{R:AGJ-mechanism}. The universal coefficient theorem for the latter is the Tor-type sequence for stable homotopy with coefficients,
\[
0 \lra G \otimes \pi^{s}_{m}(X) \lra \pi^{s}_{m+n}\big(M(G,n) \wedge X\big) \lra \Tor\big(G, \pi^{s}_{m-1}(X)\big) \lra 0,
\]
which we treat in Section~\ref{S:Fuchs-dual} as the first row of a left fundamental sequence. Thus Hilton's theorem has two duals, which play different roles:
\begin{center}
\footnotesize
\setlength{\tabcolsep}{3pt}
\begin{tabular}{>{\raggedright\arraybackslash}p{1.9cm}>{\raggedright\arraybackslash}p{3.2cm}>{\raggedright\arraybackslash}p{3.2cm}>{\raggedright\arraybackslash}p{3.2cm}}
\toprule
 & Hilton (Thm.~\ref{T:UCT}) & dual of spaces & dual of functors (Thm.~\ref{T:UCT-dual}) \\
\midrule
functor of~$G$ & $[M(G,n), B]$ & $[A, K(G,n)]$ & $\pi^{s}_{m+n}(M(G,n) \wedge X)$ \\
variance, domain & contravariant, $\cM_{n}$ & covariant, $\ab$ & covariant, $\cM_{n}$ \\
fund.\ sequence & right & right & left \\
algebraic term & $\Hom(G, \pi_{n}B) = R_{0}$ & $\Hom(H_{n}A, G) = R^{0}$ & $G \otimes \pi^{s}_{m}X = L_{0}$ \\
other term & $\Ext(G, \pi_{n+1}B)$: sub-stab. & $\Ext(H_{n-1}A, G)$: sub-stab. & $\Tor(G, \pi^{s}_{m-1}X)$: quot-stab. \\
descent criterion & Theorem~\ref{T:descent} & not needed & Theorem~\ref{T:descent-dual} \\
\bottomrule
\end{tabular}
\end{center}
For finite~$G$, the Hom-type and the Tor-type sequences agree up to a shift of degree: since $G$ is a finite direct sum of cyclic groups, it suffices to observe that $\Ext(\Z/k, A) \simeq A \otimes \Z/k$ and $\Hom(\Z/k, A) \simeq \Tor(A, \Z/k)$ (Remark~\ref{R:mod-k}); this reflects the Spanier--Whitehead self-duality of the mod~$k$ Moore spectrum up to suspension, so that, for finite~$G$, the functor duality is conjugation by an object duality (Section~\ref{SS:object-functor}). For $G = \Q$ they differ: the algebraic terms are $\Hom(\Q, \pi_{n}B)$ and $\Q \otimes \pi^{s}_{m}X$. This mirrors Fuchs's results in abelian groups, where $D$ is a perfect duality on finite groups, while beyond them only weaker statements hold.

\begin{remark}\label{R:AGJ-mechanism}
In the introduction to~\cite{Dec}, it was noted that it is unclear how to use the AGJ duality in the study of fundamental sequences beyond heuristics. Fuchs's thesis suggests a mechanism: where $D$ is exact, it should carry the right fundamental sequence of a functor to the left fundamental sequence of its dual, interchanging the zeroth right- and left-derived functors, the sub- and quot-stabilizations, and the right and left satellites. The theorem of~\cite{MR-2} that the AGJ functor carries the cotorsion functor to the torsion functor is an instance of this pattern. Theorems~\ref{T:UCT} and~\ref{T:UCT-dual}, and the descent criteria of Theorems~\ref{T:descent} and~\ref{T:descent-dual}, exhibit it in topology: the conditions $\Ext(\blank, \eta) = 0$ and $\Tor(\blank, \eta) = 0$, factorization through an injective and through a flat group, correspond to each other under the exchange of $\Ext$ and $\Tor$, and of injective and flat groups, suggested by the AGJ duality. At the level of long exact sequences, this is what Fuchs and Shvarts did in topology~\cite{FS62}; what is new here is the level of fundamental sequences and stabilizations. We plan to develop this mechanism elsewhere.
\end{remark}

\section{The Fuchs dual of Hilton's theorem}\label{S:Fuchs-dual}

In this section, $\pi^{s}_{k}(Y) := \operatorname{colim}_{j} \pi_{k+j}(\Sigma^{j} Y)$ denotes the $k$th stable homotopy group of a pointed CW complex~$Y$. Stable homotopy is a homology theory: $\pi^{s}_{k}(\bigvee_{i} Y_{i}) = \bigoplus_{i} \pi^{s}_{k}(Y_{i})$ for arbitrary wedges, a cofiber sequence induces a long exact sequence, and $\pi^{s}_{k+1}(\Sigma Y) \simeq \pi^{s}_{k}(Y)$. In particular, $\pi^{s}_{*}$ is additive on maps out of suspensions. We fix a pointed CW complex~$X$ and put, for $k \in \Z$,
\[
T_{k} := \pi^{s}_{k}(\blank \wedge X) : \cM_{n} \lra \ab.
\]
This is a covariant additive functor, and $T_{k}\big(M(G,n)\big)$ is the stable homotopy group of~$X$ with coefficients in~$G$, in the sense of smash products, in degree $m := k - n$. By Section~\ref{SS:two-duals}, $T_{k}$ is obtained from the functor dual to $\Omega_{M(G,n)}$ in the sense of Fuchs. If $X$ is $(c-1)$-connected, then $\pi^{s}_{k}$ may be replaced by~$\pi_{k}$ for $k \leq 2(n + c - 1)$, by the Freudenthal suspension theorem.

\subsection{Covariant functors}
We recall from~\cite[Section~6]{Dec} the constructions for a covariant functor~$F$ on an abelian category with enough projectives, in the notation of Section~\ref{S:recollections}. The zeroth left-derived functor is given by $L_{0}F(G) = \Cok F(d_{1})$, the zeroth left-derived transformation $\lambda_{F} : L_{0}F \to F$ is induced by~$F(\pi)$, the quot-stabilization is $\underline{F} := \Cok \lambda_{F}$, so that $\underline{F}(G) = \Cok F(\pi)$, and the first left satellite is $S_{1}F(G) = \Ker F(m)$. They fit into the left fundamental sequence~\cite[(6.1)]{Dec}, which ends with
\[
\ldots \lra S_{1}F \lra \underline{F} \circ \Omega \overset{\alpha_{F}}\lra L_{0}F \overset{\lambda_{F}}\lra F \lra \underline{F} \lra 0,
\]
and is exact if $F$ is half-exact~\cite[Theorem~6.2]{Dec}. If $F$ is a functor on modules that preserves direct sums, then $L_{i}F \simeq \Tor_{i}(F(\Lambda), \blank)$~\cite[Remark~6.4]{Dec}. Over~$\Z$, a free presentation~\eqref{Eq:free-pres} gives $L_{0}F(G) = \Cok F(d)$, $S_{1}F(G) = L_{1}F(G) = \Ker F(d)$, and $\alpha_{F} = 0$.

For a covariant additive functor $F : \cM_{n} \to \ab$ and an object~$M$ of~$\cM_{n}$ with a test presentation~\eqref{Eq:test}, we put
\[
L_{0}F(M) := \Cok F(j), \qquad S_{1}F(M) := \Ker F(j), \qquad \underline{F}(M) := \Cok F(\alpha),
\]
and we let $\lambda_{F}(M) : L_{0}F(M) \to F(M)$ be induced by~$F(\alpha)$. The proof of Lemma~\ref{L:transfer} applies verbatim: $L_{0}F$ and $S_{1}F$ are functors on~$\cM_{n}$, independent of the test presentations, they descend along~$H$, and they are computed from the restriction of~$F$ to~$\cW_{n}$; moreover, $\lambda_{F}$ is natural and $\underline{F}$ is a quotient functor of~$F$.

\begin{lemma}\label{L:T-on-wedges}
For $W$ in~$\cW_{n}$, there is an isomorphism $T_{k}(W) \simeq H(W) \otimes \pi^{s}_{k-n}(X)$, natural on~$\cW_{n}$. Consequently,
\[
L_{0}T_{k} \simeq \big(\blank \otimes \pi^{s}_{k-n}(X)\big) \circ H \qquad\text{and}\qquad S_{1}T_{k} \simeq \Tor\big(\blank, \pi^{s}_{k-n}(X)\big) \circ H.
\]
\end{lemma}

\begin{proof}
For a wedge $W$ of $n$-spheres, $W \wedge X$ is a wedge of copies of $\Sigma^{n} X$, and $\pi^{s}_{k}(\Sigma^{n} X) \simeq \pi^{s}_{k-n}(X)$. A map of wedges acts through its matrix of degrees, by additivity. The second statement follows from the exact sequence $0 \to \Tor(G, A) \to P_{1} \otimes A \to P_{0} \otimes A \to G \otimes A \to 0$ associated with a free presentation.
\end{proof}

\begin{theorem}\label{T:UCT-dual}
Let $n \geq 3$ and let $X$ be a pointed CW complex. For every object~$M$ of~$\cM_{n}$ with a test presentation~\eqref{Eq:test}, the map $(q \wedge 1)_{*} : T_{k}(M) \to \pi^{s}_{k}(\Sigma W_{1} \wedge X) \simeq T_{k-1}(W_{1})$ induces an epimorphism $\delta : T_{k}(M) \to S_{1}T_{k-1}(M)$, natural on~$\cM_{n}$, and the sequence
\[
0 \lra L_{0}T_{k} \overset{\lambda}\lra T_{k} \overset{\delta}\lra S_{1}T_{k-1} \lra 0
\]
of functors on~$\cM_{n}$ is exact. In other words, the first row of the left fundamental sequence of~$T_{k}$ is short exact, and the quot-stabilization of~$T_{k}$ is the first left satellite of the neighboring functor~$T_{k-1}$. Evaluated at $M = M(G,n)$, with $m = k - n$, it becomes
\[
0 \lra G \otimes \pi^{s}_{m}(X) \lra \pi^{s}_{m+n}\big(M(G,n) \wedge X\big) \lra \Tor\big(G, \pi^{s}_{m-1}(X)\big) \lra 0.
\]
\end{theorem}

The exact sequence itself is classical; for generalized homology theories with coefficients in a Moore spectrum, see, e.g.,~\cite[(1.2)]{Sa}. What is new is its reading as the first row of a left fundamental sequence on~$\cM_{n}$, which leads to the descent and splitting criteria below.

\begin{proof}
Smashing the test presentation with~$X$ gives a cofiber sequence $W_{1} \wedge X \to W_{0} \wedge X \to M \wedge X \to \Sigma W_{1} \wedge X \to \Sigma W_{0} \wedge X$, and hence an exact sequence
\[
T_{k}(W_{1}) \overset{T_{k}(j)}\lra T_{k}(W_{0}) \overset{T_{k}(\alpha)}\lra T_{k}(M) \overset{(q \wedge 1)_{*}}\lra T_{k-1}(W_{1}) \overset{T_{k-1}(j)}\lra T_{k-1}(W_{0}),
\]
where we have used the suspension isomorphism; the sign it may introduce is irrelevant. Exactness at $T_{k}(W_{0})$ says that $\lambda$ is a monomorphism, exactness at $T_{k}(M)$ says that the image of~$\lambda$ is the kernel of $(q \wedge 1)_{*}$, and exactness at $T_{k-1}(W_{1})$ says that the image of $(q \wedge 1)_{*}$ is $\Ker T_{k-1}(j) = S_{1}T_{k-1}(M)$. The values at $M(G,n)$ follow from Lemma~\ref{L:T-on-wedges}.

For naturality, let $\varphi : M \to M'$, and let $w_{0}$, $w_{1}$, and~$\varphi''$ be as in the proof of Theorem~\ref{T:UCT}, so that $q'\varphi'' = (\Sigma w_{1}) q$ and $\varphi - \varphi'' \in \cI$. Then $(q' \wedge 1)_{*} T_{k}(\varphi'') = T_{k-1}(w_{1}) (q \wedge 1)_{*}$, and $(q' \wedge 1)_{*} T_{k}(\varphi - \varphi'') = \big(q'(\varphi - \varphi'') \wedge 1\big)_{*} = 0$, because $q'(\varphi - \varphi'') = 0$ by Lemma~\ref{L:n-connected}.
\end{proof}

\begin{remark}\label{R:Lemma-pi-n+1-recovered}
For $X = S^{0}$ and $k = n+1$, Theorem~\ref{T:UCT-dual} gives $\pi_{n+1}M(G,n) \simeq G \otimes \pi^{s}_{1} = G \otimes \Z/2$, since $\pi^{s}_{0} = \Z$ is torsion-free and $\pi_{n+1} = \pi^{s}_{n+1}$ on Moore spaces for $n \geq 3$. This is Lemma~\ref{L:pi_n+1}, and the proof given there is the proof of Theorem~\ref{T:UCT-dual} in this case.
\end{remark}

\subsection{The action of~\texorpdfstring{$\cI$}{I} and descent}
For abelian groups $G$, $V$, and~$A$, there is a pairing
\[
\langle \blank, \blank \rangle : \Ext(G, V) \otimes \Tor(G, A) \lra V \otimes A,
\]
defined by $\langle [f], t \rangle := (f \otimes A)(t)$, where a free presentation~\eqref{Eq:free-pres} of~$G$ is used to represent $[f] \in \Ext(G, V)$ by $f : P_{1} \to V$ and $t \in \Tor(G, A)$ by an element of $\Ker(d \otimes A) \subseteq P_{1} \otimes A$. It is well defined: if $f = gd$, then $(f \otimes A)(t) = (g \otimes A)(d \otimes A)(t) = 0$. We write $\eta \cdot a \in \pi^{s}_{m}(X)$ for the product of $a \in \pi^{s}_{m-1}(X)$ with the stable Hopf class $\eta \in \pi^{s}_{1}$, and
\[
\eta'_{X} : \pi^{s}_{m-1}(X) \lra \pi^{s}_{m}(X), \quad a \longmapsto \eta \cdot a, \qquad \eta^{s}_{X} : \Z/2 \otimes \pi^{s}_{m-1}(X) \lra \pi^{s}_{m}(X)
\]
for the induced homomorphisms; the latter is defined since $2\eta = 0$.

\begin{proposition}\label{P:chi-dual}
Let $M = M(G_{1}, n)$, $M' = M(G_{2}, n)$, and $\varphi \in \cI(M, M')$. Then $T_{k}(\varphi)$ vanishes on the image of~$\lambda$ and takes values in the image of~$\lambda'$, so that $T_{k}(\varphi) = \lambda' \circ \chi^{*}(\varphi) \circ \delta$ for a unique homomorphism $\chi^{*}(\varphi) : \Tor\big(G_{1}, \pi^{s}_{m-1}(X)\big) \to G_{2} \otimes \pi^{s}_{m}(X)$. It is given by
\[
\chi^{*}(\varphi)(t) = (G_{2} \otimes \eta^{s}_{X})\big(\langle [\varphi], t \rangle\big),
\]
where $[\varphi] \in \Ext(G_{1}, G_{2} \otimes \Z/2)$ is the class of Proposition~\ref{P:I}, up to the sign conventions for products with~$\eta$.
\end{proposition}

\begin{proof}
Since $L_{0}T_{k}$ descends along~$H$, we have $T_{k}(\varphi) \lambda = \lambda' L_{0}T_{k}(\varphi) = 0$, and $\delta' T_{k}(\varphi) = 0$ by the naturality argument in the proof of Theorem~\ref{T:UCT-dual}. As $\lambda'$ is a monomorphism and $\delta$ an epimorphism, $\chi^{*}(\varphi)$ exists and is unique. For the formula, write $\varphi = \psi q$ with $\psi : \Sigma W_{1} \to M'$, as in the proof of Theorem~\ref{T:chi}, so that $[\varphi]$ is the class of $\pi_{n+1}(\psi) : P_{1} \to \pi_{n+1}(M') = G_{2} \otimes \Z/2$. Then $T_{k}(\varphi) = T_{k}(\psi) \circ (q \wedge 1)_{*}$, and we compute $T_{k}(\psi)$ on $\pi^{s}_{k}(\Sigma W_{1} \wedge X) = P_{1} \otimes \pi^{s}_{m-1}(X)$. For a basis element~$e$ of~$P_{1}$, the restriction of~$\psi$ to the corresponding sphere $S^{n+1}_{e}$ is a sum of composites $\iota_{g} \circ \eta_{n}$, with $\iota_{g} : S^{n} \to M'$ representing $g \in G_{2}$, by Lemma~\ref{L:pi_n+1}. Since $(\eta_{n} \wedge 1)_{*}$ is multiplication by~$\eta$ under the suspension isomorphisms, and $(\iota_{g} \wedge 1)_{*}$ sends $a \in \pi^{s}_{k}(S^{n} \wedge X) = \pi^{s}_{m}(X)$ to $\lambda'(g \otimes a)$, we get $T_{k}(\psi)(e \otimes a) = \lambda'\big((G_{2} \otimes \eta^{s}_{X})(\pi_{n+1}(\psi)(e) \otimes a)\big)$, which is the claim.
\end{proof}

\begin{theorem}\label{T:descent-dual}
For a pointed CW complex~$X$, $n \geq 3$, and $m = k - n$, the following conditions are equivalent.
\begin{enumerate}[label=\textup{(\roman*)}, leftmargin=*]
\item\label{I:d-descends} $T_{k}$ descends along~$H$ to a functor on~$\ab$.
\item\label{I:d-kills-I} $T_{k}(\varphi) = 0$ for every morphism~$\varphi$ in~$\cI$.
\item\label{I:d-chi} $\chi^{*}(\varphi) = 0$ for every morphism~$\varphi$ in~$\cI$.
\item\label{I:d-torsion} $\eta \cdot a = 0$ for every element~$a$ of finite order in $\pi^{s}_{m-1}(X)$.
\item\label{I:d-Tor} $\Tor(\blank, \eta'_{X}) = 0$.
\item\label{I:d-flat} $\eta'_{X}$ factors through a flat, that is, torsion-free, abelian group.
\end{enumerate}
Condition~\ref{I:d-Tor} says that $\eta'_{X}$ is a phantom morphism in the sense of Herzog~\cite{He}.
\end{theorem}

\begin{proof}
The equivalences \ref{I:d-descends}$\Leftrightarrow$\ref{I:d-kills-I}$\Leftrightarrow$\ref{I:d-chi} are proved as in Theorem~\ref{T:descent}, using Proposition~\ref{P:chi-dual}. Put $A := \pi^{s}_{m-1}(X)$, and let $tA$ be its torsion subgroup. A homomorphism $f : A \to B$ satisfies $\Tor(\blank, f) = 0$ if and only if $f(tA) = 0$, because $\Tor(\Z/k, f)$ is the restriction of~$f$ to the elements of order dividing~$k$; and $f(tA) = 0$ if and only if $f$ factors through the torsion-free group $A/tA$, while every map from~$A$ to a torsion-free group kills~$tA$. This proves \ref{I:d-torsion}$\Leftrightarrow$\ref{I:d-Tor}$\Leftrightarrow$\ref{I:d-flat}.

\ref{I:d-torsion}$\Rightarrow$\ref{I:d-chi}. Since $P_{1}$ is free, $\Tor(G_{1}, A) = \Tor(G_{1}, tA)$ lies in $P_{1} \otimes tA \subseteq P_{1} \otimes A$. Hence $\langle [\varphi], t \rangle$ lies in the image of $G_{2} \otimes \Z/2 \otimes tA$, on which $G_{2} \otimes \eta^{s}_{X}$ vanishes by~\ref{I:d-torsion}.

\ref{I:d-chi}$\Rightarrow$\ref{I:d-torsion}. An element of finite order is the sum of an element of odd order and an element of $2$-power order, so it suffices to treat these two cases. If $a$ has odd order~$k$, then $\eta \cdot a$ is killed by $2$ and by~$k$, hence vanishes. Let $2^{r}a = 0$. Take $G_{1} = \Z/2^{r}$, $G_{2} = \Z$, and the free presentation $0 \to \Z \overset{2^{r}}\to \Z \to \Z/2^{r} \to 0$. The projection $f : \Z \to \Z/2$ represents the generator of $\Ext(\Z/2^{r}, \Z/2) \simeq \Z/2$, which is $[\varphi]$ for some $\varphi \in \cI(M(\Z/2^{r}, n), S^{n})$ by Proposition~\ref{P:I}. The element $t := a \in \Ker(2^{r} \otimes A) = \Tor(\Z/2^{r}, A)$ gives $\langle [\varphi], t \rangle = 1 \otimes a$, and $\chi^{*}(\varphi)(t) = \eta \cdot a$.
\end{proof}

\begin{remark}\label{R:compare-descent}
Theorem~\ref{T:descent} can be stated in the same form. Let $\eta'_{B} : \pi_{n}(B) \to \pi_{n+1}(B)$ be composition with~$\eta_{n}$. Since $\pi_{n}(B) \to \pi_{n}(B) \otimes \Z/2$ is an epimorphism and $\Ext(G, \blank)$ preserves epimorphisms, $\Ext(\blank, \eta'_{B}) = 0$ if and only if $\Ext(\blank, \eta_{B}) = 0$. Thus Hilton's functor descends if and only if $\Ext(\blank, \eta'_{B}) = 0$, that is, $\eta'_{B}$ factors through an injective group, while its Fuchs dual descends if and only if $\Tor(\blank, \eta'_{X}) = 0$, that is, $\eta'_{X}$ factors through a flat group.
\end{remark}

\begin{example}\label{EG:dual-examples}
(a) If $\pi^{s}_{m-1}(X)$ is torsion-free, for instance if $X$ is rational, then $T_{k}$ descends. For $X = S^{0}$ and $m = 1$, this is the functoriality of $\pi_{n+1}M(G,n) \simeq G \otimes \Z/2$ (Remark~\ref{R:Lemma-pi-n+1-recovered}).

(b) For $X = S^{0}$ and $m = 2$, the group $\pi^{s}_{1} = \Z/2$ is generated by~$\eta$, and $\eta^{2} \neq 0$ in $\pi^{s}_{2} \simeq \Z/2$. Hence $G \mapsto \pi^{s}_{n+2}\big(M(G,n)\big)$ does not descend to a functor on abelian groups. For $G = \Z/2$, the sequence $0 \to \Z/2 \to \pi^{s}_{n+2}\big(M(\Z/2, n)\big) \to \Z/2 \to 0$ does not split, the middle group being cyclic of order~$4$. Indeed, let $M = M(\Z/2, n)$, and let $x \in \pi^{s}_{n+2}(M)$ with $\delta(x) = \eta$. By Example~\ref{EG:mod-2}, $2 \cdot \id_{M} = \iota \circ \eta_{n} \circ q$, where $q$ collapses the bottom cell and $\iota$ includes it. Hence $2x = (\iota \wedge 1)_{*}(\eta \cdot \eta) = \lambda(1 \otimes \eta^{2}) \neq 0$, as $\lambda$ is injective. This is the well-known isomorphism $\pi_{2}(S/2) \simeq \Z/4$ for the mod~$2$ Moore spectrum, see, e.g., \cite[Example~2.18]{CF}.
\end{example}

\subsection{Natural splitting}\label{SS:dual-splitting}
In Corollary~\ref{C:split}, the epimorphism~$\rho$ onto a representable functor splits by the Yoneda lemma. Here, $\lambda$ is a monomorphism out of the tensor functor $\blank \otimes \pi^{s}_{m}(X)$. On finitely presented groups, a tensor functor $\blank \otimes C$ is always fp-injective, but it is injective only when $C$ is pure-injective~\cite[Proposition~1.2]{GJ}, \cite[Theorem~12.20]{Pre}, see also~\cite[Section~10]{MR-1}. So the Yoneda argument does not apply in general, and we use Postnikov sections instead. This is the topological counterpart of the argument for homology in~\cite[Section~8]{Dec}, where the tensor functor is not injective either and the splitting comes from splitting a short exact sequence built from the complex itself, rather than a sequence of functors; see Section~\ref{S:homology-UCT}, in particular Remark~\ref{R:hom-Part-I}. For this, we work in the stable homotopy category and write $E := \Sigma^{\infty}X$, so that $T_{k}(M) = \pi_{k}(M \wedge E)$, where $M$ also denotes the suspension spectrum of a Moore space. Theorem~\ref{T:UCT-dual} and its proof hold verbatim for an arbitrary spectrum~$E$ in place of~$\Sigma^{\infty}X$, naturally in~$E$, and so does Proposition~\ref{P:chi-dual}. For an abelian group~$C$, we write $HC$ for its Eilenberg--MacLane spectrum.

For abelian groups $A'$ and~$B$, Strickland gives an isomorphism
\[
[HA', \Sigma^{2}HB] \simeq \Hom(A'/2A', B),
\]
under which the $k$-invariant of a spectrum with homotopy groups $A'$ and~$B$ in degrees $0$ and~$1$ corresponds to the action of~$\eta$~\cite[Lemma~6.5]{St}. The following lemma is a consequence. We give two proofs, which illustrate two approaches: the first detects the $k$-invariant on maps out of~$H\Z$ and compares it with the Postnikov section of the sphere spectrum, while the second uses Strickland's computation of the whole group of $k$-invariants.

\begin{lemma}\label{L:k-invariant}
Let $Q$ be a spectrum with $\pi_{i}(Q) = 0$ for $i \neq 0, 1$, and put $A' := \pi_{0}(Q)$ and $B := \pi_{1}(Q)$. Then $Q \simeq HA' \vee \Sigma HB$ if and only if $\eta \cdot a = 0$ for every $a \in A'$.
\end{lemma}

\begin{proof}[First proof]
The spectrum~$Q$ is the fiber of its $k$-invariant $\kappa : HA' \to \Sigma^{2}HB$, and $Q$ splits if and only if $\kappa = 0$. If $Q$ splits, then every $a \in A'$ lifts to a map $S \to HA' \vee \Sigma HB$ with zero component in~$\Sigma HB$, and its composition with~$\eta$ vanishes because $\pi_{1}(HA') = 0$. 

Conversely, suppose that $\eta \cdot a = 0$ for all~$a$. For $a \in A'$, let $\hat{a} : H\Z \to HA'$ be the induced map, and let $Q_{a}$ be the fiber of $\kappa\hat{a}$. Then $\pi_{0}(Q_{a}) = \Z$ and $\pi_{1}(Q_{a}) = B$, and the induced map $Q_{a} \to Q$ sends $1$ to~$a$ and is the identity on~$\pi_{1}$. A map $u : S \to Q_{a}$ representing~$1$ exists, since $[S, \Sigma^{2}HB] = 0$, and it factors through the Postnikov section $S[0,1]$ of the sphere spectrum, whose homotopy is $\Z$ in degree~$0$ and $\Z/2 = \langle \eta \rangle$ in degree~$1$. By the naturality of $k$-invariants, $\kappa\hat{a} = \Sigma^{2}H(\pi_{1}u) \circ \kappa_{S[0,1]}$, because $\pi_{0}(u)$ is the identity. As $\pi_{1}(u)(\eta) = \eta \cdot 1$ corresponds to $\eta \cdot a = 0$, we get $\kappa\hat{a} = 0$ for all~$a$.

It remains to show that the maps $\hat{a}$ detect~$\kappa$. Choose a free presentation $0 \to R \to P_{0} \to A' \to 0$ with $P_{0}$ free on the elements of~$A'$. The cofiber sequence $HR \to HP_{0} \to HA'$ gives an exact sequence
\[
[\Sigma HR, \Sigma^{2}HB] \lra [HA', \Sigma^{2}HB] \lra [HP_{0}, \Sigma^{2}HB] = \prod_{a \in A'} [H\Z, \Sigma^{2}HB],
\]
in which the second map sends $\kappa$ to $(\kappa\hat{a})_{a}$. The first group is a product of copies of $[H\Z, \Sigma HB] = H^{1}(H\Z; B)$, which vanishes by the universal coefficient theorem, as $H_{0}(H\Z) = \Z$ and $H_{1}(H\Z) = 0$. Hence $\kappa = 0$.
\end{proof}

\begin{proof}[Second proof]
By~\cite[Lemma~6.5]{St}, the isomorphism displayed above carries the $k$-invariant~$\kappa$ of~$Q$ to the homomorphism $A'/2A' \to B$ induced by multiplication by~$\eta$. Hence $\kappa = 0$ if and only if $\eta \cdot a = 0$ for every $a \in A'$, and $Q$ splits if and only if $\kappa = 0$.
\end{proof}

\begin{lemma}\label{L:two-stage}
Let $E$ be a spectrum, and let $P$ be the spectrum obtained from the $(m-2)$-connected cover of~$E$ by killing its homotopy groups above degree~$m$. Then the natural maps induce isomorphisms $\pi_{m+n}(M \wedge E) \simeq \pi_{m+n}(M \wedge P)$, natural on~$\cM_{n}$ and compatible with the sequences of Theorem~\ref{T:UCT-dual}.
\end{lemma}

\begin{proof}
Let $C$ be the cofiber of the cover $E\langle m-1 \rangle \to E$, so that $\pi_{i}(C) = 0$ for $i \geq m-1$, and let $F$ be the fiber of $E\langle m-1 \rangle \to P$, so that $\pi_{i}(F) = 0$ for $i \leq m$. For every spectrum~$Y$ and every~$j$, a test presentation of~$M$ gives an exact sequence $\bigoplus \pi_{j-n}(Y) \to \pi_{j}(M \wedge Y) \to \bigoplus \pi_{j-n-1}(Y)$, so $\pi_{j}(M \wedge Y) = 0$ whenever $\pi_{j-n}(Y) = \pi_{j-n-1}(Y) = 0$. Hence $\pi_{m+n}(M \wedge C) = \pi_{m+n+1}(M \wedge C) = 0$ and $\pi_{m+n}(M \wedge F) = \pi_{m+n-1}(M \wedge F) = 0$, and the long exact sequences give the claim. Compatibility holds because the sequences of Theorem~\ref{T:UCT-dual} are natural in the spectrum.
\end{proof}

\begin{theorem}\label{T:dual-splitting}
Assume the equivalent conditions of Theorem~\ref{T:descent-dual}, and let $A := \pi^{s}_{m-1}(X)$ and $B := \pi^{s}_{m}(X)$. Then there is an isomorphism of functors on~$\cM_{n}$
\[
T_{k} \simeq \big((\blank \otimes B) \oplus \Tor(\blank, A)\big) \circ H,
\]
under which $\lambda$ and~$\delta$ become the inclusion and the projection. In particular, the sequence of Theorem~\ref{T:UCT-dual} splits naturally in~$G$. Conversely, if this sequence splits naturally on~$\cM_{n}$, then $T_{k}$ descends along~$H$.
\end{theorem}

\begin{proof}
By Lemma~\ref{L:two-stage}, we may replace $E = \Sigma^{\infty}X$ by the spectrum~$P$, with $\pi_{m-1}(P) = A$, $\pi_{m}(P) = B$, and the same action of~$\eta$. Let $tA$ be the torsion subgroup of~$A$, let $P_{t}$ be the fiber of the composition $\Sigma^{m-1}H(tA) \to \Sigma^{m-1}HA \to \Sigma^{m+1}HB$ of the inclusion with the $k$-invariant of~$P$, and let $P_{t} \to P$ be the induced map. It induces the inclusion $tA \to A$ on $\pi_{m-1}$ and the identity on~$\pi_{m}$. By condition~\ref{I:d-torsion} of Theorem~\ref{T:descent-dual}, $\eta$ acts trivially on $tA = \pi_{m-1}(P_{t})$, so Lemma~\ref{L:k-invariant}, applied to $\Sigma^{1-m}P_{t}$, gives $P_{t} \simeq \Sigma^{m-1}H(tA) \vee \Sigma^{m}HB$. Hence, for $M$ in~$\cM_{n}$,
\[
\pi_{m+n}(M \wedge P_{t}) \simeq H_{n+1}(M; tA) \oplus H_{n}(M; B) \simeq \Tor\big(H(M), tA\big) \oplus H(M) \otimes B,
\]
naturally on~$\cM_{n}$, by the universal coefficient theorem for homology, as $H_{n+1}(M) = 0$. Under this isomorphism, $\lambda$ is the inclusion of the second summand, because $\pi_{m+n}(W_{0} \wedge \Sigma^{m-1}H(tA)) = 0$, and $\delta$ is the projection onto the first, because $\pi_{m+n}(\Sigma W_{1} \wedge \Sigma^{m}HB) = 0$. The map $P_{t} \to P$ induces a morphism of the sequences of Theorem~\ref{T:UCT-dual} which is the identity on $G \otimes B$ and the isomorphism $\Tor(G, tA) \to \Tor(G, A)$ on the other end; by the five lemma, it is an isomorphism. 

Conversely, if the sequence splits naturally on~$\cM_{n}$, then $T_{k} \simeq L_{0}T_{k} \oplus S_{1}T_{k-1}$, and both summands descend along~$H$. The isomorphism depends on the choice of a splitting of~$P_{t}$, which is unique only up to $[\Sigma^{m-1}H(tA), \Sigma^{m}HB] \simeq \Ext(tA, B)$; we make no claim of naturality in~$X$.
\end{proof}

\begin{remark}\label{R:dual-splitting}
When $tA$ is finite, there is also an elementary argument in the spirit of Corollary~\ref{C:split}: then $\Tor(\blank, A) \simeq \Hom(F, \blank)$ with $F := \Hom(tA, \Q/\Z)$, a finite group, so $\Tor(\blank, A)$ is representable, hence projective, so the epimorphism~$\delta$ has a natural section. In general, the roles of the two outer terms are interchanged in comparison with Corollary~\ref{C:split}, and the Postnikov argument replaces the Yoneda lemma. Theorem~\ref{T:dual-splitting} also shows that, under the conditions of Theorem~\ref{T:descent-dual}, the functor~$T_{k}$ depends only on the groups $\pi^{s}_{m-1}(X)$ and $\pi^{s}_{m}(X)$. We have not found Theorems~\ref{T:descent-dual} and~\ref{T:dual-splitting} in the literature, including~\cite{St} and~\cite{Sa}.
\end{remark}

\begin{example}\label{EG:torsion-part-splits}
The two-stage spectrum in the proof of Theorem~\ref{T:dual-splitting} need not split; only its pullback to the torsion subgroup does. Let $N \geq 3$, $X = S^{N} \vee K(\Z/2, N)$, and $m - 1 = N$. The map $\Sigma^{\infty}K(\Z/2, N) \to \Sigma^{N}H\Z/2$ induces an isomorphism on homology in degrees below~$2N$, hence on homotopy in degrees below $2N - 1$, so $\pi^{s}_{N}K(\Z/2,N) = \Z/2$ and $\pi^{s}_{N+1}K(\Z/2,N) = 0$. Thus $A = \pi^{s}_{N}(X) = \Z \oplus \Z/2$, $\pi^{s}_{N+1}(X) = \Z/2$, and multiplication by~$\eta$ is nonzero on the free summand and zero on the torsion summand. Condition~\ref{I:d-torsion} of Theorem~\ref{T:descent-dual} holds, and Theorem~\ref{T:dual-splitting} gives $T_{k}\big(M(G,n)\big) \simeq G \otimes \Z/2 \oplus \Tor(G, \Z/2)$, naturally in~$G$, with a nonzero $\Tor$ term for $G = \Z/2$. Yet, by Lemma~\ref{L:k-invariant}, the two-stage section of $\Sigma^{\infty}X$ in degrees $N$ and $N+1$ is not a product of Eilenberg--MacLane spectra, since $\eta$ acts nontrivially.
\end{example}

\section{Phantom maps}\label{S:phantoms}

A map $f : X \to Y$ of CW complexes is classically called a \emph{phantom map} if its restriction to every finite subcomplex of~$X$ is null-homotopic, equivalently, if $f\beta = 0$ for every map~$\beta$ from a finite complex to~$X$. The sub-stabilizations of Section~\ref{S:functors} admit a description of the same kind, with wedges of $n$-spheres playing the role of finite complexes.

\begin{proposition}\label{P:phantom}
For every object~$X$ of~$\cM_{n}$, $\ov{F_{n}}(X)$ consists of the classes of maps $\xi : X \to B$ such that $\xi\beta = 0$ for every morphism~$\beta$ from an object of~$\cW_{n}$ to~$X$. In particular, for $B = X'$ in~$\cM_{n}$, we have $\ov{F^{X'}_{n}}(X) = \cI(X, X')$.
\end{proposition}

\begin{proof}
By definition, $\ov{F_{n}}(X) = \Ker F_{n}(\alpha)$ for a test presentation~\eqref{Eq:test}. If $\xi\alpha = 0$ and $\beta : W \to X$ with $W$ in~$\cW_{n}$, then $\beta = \alpha\beta'$ by Lemma~\ref{L:Mn}\ref{I:lifts}, so $\xi\beta = \xi\alpha\beta' = 0$. The converse is clear, and the last statement follows from Lemma~\ref{L:Mn}\ref{I:ideal}.
\end{proof}

Thus the sub-stabilization of the restriction to~$\cM_{n}$ of the representable functor $[\blank, B]$ consists of ``phantom maps relative to wedges of $n$-spheres'', and $\cI$ is the corresponding ideal of phantom maps between Moore spaces. In an abelian category, the sub-stabilization of a contravariant representable functor is zero, because such a functor carries epimorphisms to monomorphisms~\cite[Theorem~9.2]{Dec}. In~$\cM_{n}$, it need not vanish, because the morphism $\alpha$ of a test presentation is not, in general, an epimorphism: for the mod~$2$ Moore space~$B$, we have $(2 \cdot \id_{B}) \alpha = 0$, while $2 \cdot \id_{B} \neq 0$ (Example~\ref{EG:mod-2}). In this sense, phantom maps measure the failure of test presentations to be epimorphic, and Theorem~\ref{T:UCT} identifies them with a satellite of the neighboring functor. In module categories, phantom morphisms in the sense of Herzog~\cite{He} have been studied from the point of view of stabilizations in~\cite{HR}.

\begin{remark}\label{R:Auslander-formula}
There is an analogy with Auslander's formula, which gives the title of the series a concrete meaning for~$\cM_{n}$. For an abelian category~$\mathcal{A}$ with enough projectives, Auslander's formula $\mathcal{A} \simeq \mathrm{fp}(\mathcal{A}^{op}, \ab)/\mathrm{fp}_{0}(\mathcal{A}^{op}, \ab)$ is part of the defect recollement (Remark~\ref{R:defect-recollement}), and the part $(\Hom(\blank, A))_{0}$ of a representable functor lying in $\mathrm{fp}_{0}$ is zero, because the unit of the adjunction is an isomorphism on representable functors. In~$\cM_{n}$, the corresponding part of the representable functor $\cM_{n}(\blank, X')$ is $\cI(\blank, X')$, by Proposition~\ref{P:phantom}, and $H$ induces an equivalence $\cM_{n}/\cI \simeq \ab$. In this sense, Hilton's indeterminacy ideal plays the role, for the non-abelian category~$\cM_{n}$, of the part of a representable functor that Auslander's formula sees as zero. The analogy is not a comparison theorem: Auslander's formula is a Serre quotient of an abelian category of functors, while $\cM_{n}/\cI$ is the quotient of an additive category by an ideal of morphisms, and the defect is not defined on~$\cM_{n}$.
\end{remark}

The terminology is consistent with that of Christensen~\cite{Ch} and of Meyer and Nest~\cite{MN}. If $\mathcal{I}$ is a homological ideal in a triangulated category~$\mathcal{T}$, that is, the kernel on morphisms of a stable homological functor, Meyer and Nest, following Christensen, call the morphisms in~$\mathcal{I}$ the \emph{$\mathcal{I}$-phantom maps}. Their universal coefficient theorem~\cite[Theorem~66]{MN} states that if an object~$A$ has an $\mathcal{I}$-projective resolution of length one and $\mathcal{T}(A, B') = 0$ for all $\mathcal{I}$-contractible~$B'$, then, for every cohomological functor~$\widetilde{F}$, there is a natural short exact sequence
\[
0 \lra R^{1}\widetilde{F}^{*-1}(A) \lra \widetilde{F}^{*}(A) \lra R^{0}\widetilde{F}^{*}(A) \lra 0,
\]
which, for $\widetilde{F} = \mathcal{T}(\blank, B)$, specializes to an exact sequence
\[
0 \lra \Ext^{1}_{\mathcal{T}, \mathcal{I}}(\Sigma A, B) \lra \mathcal{T}(A, B) \lra \Ext^{0}_{\mathcal{T}, \mathcal{I}}(A, B) \lra 0,
\]
and contains the universal coefficient theorem of Rosenberg and Schochet for Kasparov's $KK$-theory~\cite{RS}. Theorem~\ref{T:UCT} has the same shape. We do not know, however, whether Hilton's theorem is literally a special case of~\cite[Theorem~66]{MN}. The category~$\cM_{n}$ is not triangulated: the cofiber of a morphism~$\varphi$ in~$\cM_{n}$ is a Moore space of type $(\blank, n)$ only if $H(\varphi)$ is a monomorphism. The obvious triangulated category containing~$\cM_{n}$ is the stable homotopy category, in which $\cM_{n}$ becomes the category of Moore spectra (Remark~\ref{R:spectra}). There, the natural ideal to consider is the ideal of ghosts, the maps inducing zero on stable homotopy groups. But the cofiber sequence of a free presentation of~$G$ is not exact with respect to this ideal as soon as $\Tor(\pi^{s}_{k}, G) \neq 0$ for some~$k$, which happens already for $k = 1$ and every~$G$ with elements of order~$2$.

Finally, classical phantom maps appear in a universal coefficient sequence of exactly the same type. If $X$ is the union of an increasing sequence of subcomplexes~$X_{k}$, the mapping telescope provides a cofiber sequence $\bigvee_{k} X_{k} \to \bigvee_{k} X_{k} \to X$, which plays the role of a test presentation, and, if $Y$ is an infinite loop space, so that all the terms below are abelian groups, the corresponding Puppe sequence yields Milnor's exact sequence~\cite{Mi}
\[
0 \lra {\lim_{k}}^{1}\, [\Sigma X_{k}, Y] \lra [X, Y] \lra \lim_{k}\, [X_{k}, Y] \lra 0.
\] Here $\lim$ plays the role of the zeroth right-derived functor, ${\lim}^{1}$ that of the first satellite of the neighboring functor $[\Sigma\blank, Y]$, and the kernel consists of the phantom maps when the~$X_{k}$ are finite. We treat this instance in Part~IV of this series.

\section{The homology universal coefficient theorem revisited}\label{S:homology-UCT}

In this section, we return to the universal coefficient theorem for homology from~\cite[Section~8]{Dec}. Throughout, $\Lambda$ is an arbitrary ring and $\mathbf{C}$ is a complex of flat right $\Lambda$-modules with flat boundaries. As in~\cite{Dec}, $Z_{i}$ and~$B_{i}$ denote the cycles and the boundaries of~$\mathbf{C}$ in degree~$i$; the cycles are flat as well. We fix~$n$ and put
\[
A := H_{n-1}(\mathbf{C}), \qquad N := H_{n}(\mathbf{C}).
\]
The exact sequences
\begin{equation}\label{Eq:hom-eps-delta}
0 \lra N \lra C_{n}/B_{n} \overset{\delta}\lra B_{n-1} \lra 0
\end{equation}
and
\begin{equation}\label{Eq:hom-boundary}
0 \lra B_{n-1} \lra Z_{n-1} \lra A \lra 0
\end{equation}
have flat terms $B_{n-1}$ and~$Z_{n-1}$; in particular, $A$ has flat dimension at most one. In~\cite[Section~8]{Dec}, the homology functor $H_{n}(\mathbf{C} \otimes \blank)$ on left modules is shown to fit into a natural exact sequence
\begin{equation}\label{Eq:hom-UCT}
0 \lra N \otimes \blank \lra H_{n}(\mathbf{C} \otimes \blank) \lra \Tor_{1}(A, \blank) \lra 0,
\end{equation}
which is the first row of its left fundamental sequence, and~\eqref{Eq:hom-UCT} is shown to split if $\Lambda$ is right hereditary and $\mathbf{C}$ is a complex of projectives, because~\eqref{Eq:hom-eps-delta} then splits.\footnote{In~\cite[Section~8]{Dec}, this hypothesis appears as ``left hereditary''. Since $\mathbf{C}$ consists of right modules, ``right hereditary'' is what the argument requires.} The Yoneda argument that splits the universal coefficient sequence for cohomology~\cite[Section~5]{Dec} is not available here, since the functor $N \otimes \blank$ need not be injective~\cite[Section~7]{Dec}. As in Subsection~\ref{SS:dual-splitting}, the splitting is obtained by splitting an object, here the sequence~\eqref{Eq:hom-eps-delta}, rather than a sequence of functors. We now determine exactly when~\eqref{Eq:hom-UCT} splits naturally in the coefficient module.

We denote by $\kappa_{n}(\mathbf{C})$ the Yoneda product of the classes of~\eqref{Eq:hom-eps-delta} and~\eqref{Eq:hom-boundary}, an element of $\Ext^{2}_{\Lambda}(A, N)$; it is the class of the exact sequence $0 \to N \to C_{n}/B_{n} \to Z_{n-1} \to A \to 0$. It is the $k$-invariant of the truncation of~$\mathbf{C}$ to degrees $n-1$ and~$n$ in the derived category. We write $\mathrm{Pext}^{i}_{\Lambda}$ for the pure extension groups, computed from pure-injective resolutions, and $\mathrm{Pext}^{i}_{\Lambda} \to \Ext^{i}_{\Lambda}$ for the canonical map, which regards a pure extension as an extension. Let $\Phi := (\Lambda\text{-}\mathrm{mod}, \ab)$ be the category of additive functors on finitely presented left modules; for a right module~$M$, we write $M \otimes \blank$ also for the restriction of the tensor functor to $\Lambda$-$\mathrm{mod}$.

\begin{theorem}\label{T:hom-UCT-splitting}
Let $A$ be a right module of flat dimension at most one and $N$ a right module. There is a homomorphism
\[
\Theta : \Ext^{2}_{\Lambda}(A, N) \lra \Ext^{1}_{\Phi}\big(\Tor_{1}(A, \blank), N \otimes \blank\big),
\]
independent of choices, such that the sequence
\[
\mathrm{Pext}^{2}_{\Lambda}(A, N) \lra \Ext^{2}_{\Lambda}(A, N) \overset{\Theta}\lra \Ext^{1}_{\Phi}\big(\Tor_{1}(A, \blank), N \otimes \blank\big)
\]
is exact at its middle term. For a complex~$\mathbf{C}$ as above, with $A = H_{n-1}(\mathbf{C})$ and $N = H_{n}(\mathbf{C})$, $\Theta$ sends $\kappa_{n}(\mathbf{C})$ to the class of the restriction of~\eqref{Eq:hom-UCT} to $\Lambda$-$\mathrm{mod}$. Consequently, \eqref{Eq:hom-UCT} splits naturally in the coefficient module if and only if $\kappa_{n}(\mathbf{C})$ lies in the image of $\mathrm{Pext}^{2}_{\Lambda}(A, N)$; in particular, it splits naturally if $\kappa_{n}(\mathbf{C}) = 0$.
\end{theorem}

\begin{proof}
\emph{Step~1: a projective presentation.} Choose an exact sequence
\begin{equation}\label{Eq:hom-proj-pres}
0 \lra P_{1} \overset{d}\lra P_{0} \overset{p}\lra A \lra 0
\end{equation}
with $P_{0}$ projective; then $P_{1}$ is flat, as $A$ has flat dimension at most one. Since $\Ext^{1}(P_{0}, N) = \Ext^{2}(P_{0}, N) = 0$, the connecting homomorphism $\partial : \Ext^{1}(P_{1}, N) \to \Ext^{2}(A, N)$ of~\eqref{Eq:hom-proj-pres} is an isomorphism. Lift $p$ to $f_{0} : P_{0} \to Z_{n-1}$, let $f_{1} : P_{1} \to B_{n-1}$ be the induced map, and let $E' : 0 \to N \to Y \to P_{1} \to 0$ be the pullback of~\eqref{Eq:hom-eps-delta} along~$f_{1}$, with $g : Y \to C_{n}/B_{n}$ the induced map. Since $(f_{0}, f_{1})$ is a morphism from~\eqref{Eq:hom-proj-pres} to~\eqref{Eq:hom-boundary} over~$\id_{A}$, the class of~\eqref{Eq:hom-boundary} is the pushout of~\eqref{Eq:hom-proj-pres} along~$f_{1}$, and therefore $\kappa_{n}(\mathbf{C}) = \partial[E']$.

Let $G$ be a left module. Since $B_{n-1}$ and $P_{1}$ are flat, $\eqref{Eq:hom-eps-delta} \otimes G$ and $E' \otimes G$ are exact. By~\cite[Section~8]{Dec}, $H_{n}(\mathbf{C} \otimes G)$ is the kernel of $(C_{n}/B_{n}) \otimes G \to Z_{n-1} \otimes G$, and~\eqref{Eq:hom-UCT} is the pullback of $\eqref{Eq:hom-eps-delta} \otimes G$ along $\Tor_{1}(A, G) = \Ker(B_{n-1} \otimes G \to Z_{n-1} \otimes G)$. Likewise, the kernel of $Y \otimes G \to P_{0} \otimes G$ is the pullback of $E' \otimes G$ along $\Tor_{1}(A, G) = \Ker(P_{1} \otimes G \to P_{0} \otimes G)$. The chain map $(g, f_{0}) : (Y \to P_{0}) \to (C_{n}/B_{n} \to Z_{n-1})$ induces a morphism between these two extensions of $\Tor_{1}(A, G)$ by $N \otimes G$, which is the identity on $N \otimes G$ and on $\Tor_{1}(A, G)$, the latter because $(f_{1}, f_{0})$ compares two flat resolutions of~$A$ over~$\id_{A}$. By the five lemma, it is an isomorphism, natural in~$G$. Hence the sequence~\eqref{Eq:hom-UCT} is isomorphic to the pullback of $E' \otimes \blank$ along the inclusion $\Tor_{1}(A, \blank) \to P_{1} \otimes \blank$.

\emph{Step~2: the functor category.} Restriction to $\Lambda$-$\mathrm{mod}$ is an equivalence between the additive functors on all left modules that commute with filtered colimits and~$\Phi$, see~\cite[Section~10]{MR-1} for the mirror-image statement. The three functors in~\eqref{Eq:hom-UCT} commute with filtered colimits, so~\eqref{Eq:hom-UCT} splits naturally if and only if its restriction splits in~$\Phi$. By~\cite[Proposition~1.3]{GJ}, stated there without proof, see also~\cite[Section~10]{MR-1}, tensoring induces isomorphisms
\[
\mathrm{Pext}^{i}_{\Lambda}(M, M') \simeq \Ext^{i}_{\Phi}(M \otimes \blank, M' \otimes \blank).
\]
The proof is the usual one: the tensor embedding is fully faithful, it carries pure exact sequences to exact sequences, and it carries pure-injective modules to injective objects~\cite[Proposition~1.2]{GJ}, see also~\cite[Section~12.3 and Theorem~12.20]{Pre}, so it carries a pure-injective resolution of~$M'$ to an injective resolution of $M' \otimes \blank$.

Every exact sequence ending in a flat module is pure. Hence $\mathrm{Pext}^{1}(P_{1}, N)$ and $\Ext^{1}(P_{1}, N)$ coincide, and the class of $E' \otimes \blank$ in~$\Phi$ corresponds to~$[E']$. With $j : \Tor_{1}(A, \blank) \to P_{1} \otimes \blank$ the inclusion, we define $\Theta$ as the composite of~$\partial^{-1}$, this identification, and~$j^{*}$. Two projective presentations of~$A$ are compared by a morphism over~$\id_{A}$, with which all three maps are compatible, so $\Theta$ does not depend on the presentation. By Step~1, $\Theta(\kappa_{n}(\mathbf{C})) = j^{*}[E' \otimes \blank]$ is the class of~\eqref{Eq:hom-UCT}.

\emph{Step~3: the obstruction.} Let $I \subseteq P_{0} \otimes \blank$ be the image of $d \otimes \blank$. There are exact sequences
\[
0 \lra \Tor_{1}(A, \blank) \overset{j}\lra P_{1} \otimes \blank \overset{q}\lra I \lra 0,
\qquad
0 \lra I \lra P_{0} \otimes \blank \lra A \otimes \blank \lra 0
\]
in~$\Phi$. By exactness of the long exact sequence for the first one, the kernel of~$j^{*}$ is the image of
\[
q^{*} : \Ext^{1}_{\Phi}(I, N \otimes \blank) \lra \Ext^{1}_{\Phi}(P_{1} \otimes \blank, N \otimes \blank).
\]
The functor $P_{0} \otimes \blank$ is projective in~$\Phi$, being a direct summand of a coproduct of copies of $\Lambda \otimes \blank \simeq \Hom_{\Lambda}(\Lambda, \blank)$. So the second sequence gives isomorphisms $\Ext^{1}_{\Phi}(I, N \otimes \blank) \simeq \Ext^{2}_{\Phi}(A \otimes \blank, N \otimes \blank) \simeq \mathrm{Pext}^{2}_{\Lambda}(A, N)$. It remains to show that, under these identifications and~$\partial$, the map~$q^{*}$ becomes the canonical map $\mathrm{Pext}^{2}(A, N) \to \Ext^{2}(A, N)$. Let $\xi$ be represented by an exact sequence $0 \to N \to U \to V \to A \to 0$ whose short exact pieces $0 \to N \to U \to W \to 0$ and $0 \to W \to V \to A \to 0$ are pure. Tensoring gives an exact sequence representing~$\xi$ in~$\Phi$. Lift~$p$ to $h_{0} : P_{0} \to V$, with induced map $h_{1} : P_{1} \to W$. The corresponding element of $\Ext^{1}_{\Phi}(I, N \otimes \blank)$ is the pullback of $0 \to N \otimes \blank \to U \otimes \blank \to W \otimes \blank \to 0$ along the map $I \to W \otimes \blank$ induced by~$h_{0}$, and its image under~$q^{*}$ is the pullback along $h_{1} \otimes \blank$, which corresponds to $h_{1}^{*}[0 \to N \to U \to W \to 0] \in \Ext^{1}(P_{1}, N)$. Applying~$\partial$, as in Step~1, gives the class of $0 \to N \to U \to V \to A \to 0$ in $\Ext^{2}(A, N)$. Hence the kernel of~$\Theta$ is the image of $\mathrm{Pext}^{2}(A, N)$, and~\eqref{Eq:hom-UCT} splits naturally if and only if $\kappa_{n}(\mathbf{C})$ lies in this image.
\end{proof}

Thus $\Theta$ identifies the part of $\Ext^{2}_{\Lambda}(A, N)$ that is invisible to the coefficient functor: it is the image of the pure extensions. Theorem~\ref{T:hom-UCT-splitting} is a fragment of a longer exact sequence, which we now derive from the tensor embedding; this description is fitting for a paper on fundamental sequences.

\begin{theorem}\label{T:hom-long-exact}
Let $A$ be a right module of flat dimension at most one and $N$ a right module. There is a long exact sequence
\[
\begin{aligned}
0 &\lra \mathrm{Pext}^{1}(A,N) \lra \Ext^{1}(A,N) \lra \Hom_{\Phi}\big(\Tor_{1}(A,\blank), N \otimes \blank\big)\\
&\lra \mathrm{Pext}^{2}(A,N) \lra \Ext^{2}(A,N) \overset{\Theta}\lra \Ext^{1}_{\Phi}\big(\Tor_{1}(A,\blank), N \otimes \blank\big)\\
&\lra \mathrm{Pext}^{3}(A,N) \lra \Ext^{3}(A,N) \lra \Ext^{2}_{\Phi}\big(\Tor_{1}(A,\blank), N \otimes \blank\big) \lra \cdots,
\end{aligned}
\]
natural in $A$ and~$N$, in which the maps $\mathrm{Pext}^{i} \to \Ext^{i}$ are the canonical ones and the map $\Ext^{2} \to \Ext^{1}_{\Phi}$ agrees with~$\Theta$ up to sign.
\end{theorem}

\begin{proof}
Let $P_{\bullet} \to A$ be a projective resolution, and let $\mathbf{L}T(A)$ be the complex $P_{\bullet} \otimes \blank$ in~$\Phi$. Its terms are projective, and, as $A$ has flat dimension at most one, its homology is $A \otimes \blank$ in degree~$0$ and $\Tor_{1}(A, \blank)$ in degree~$1$. Truncation therefore gives an exact triangle
\[
\Tor_{1}(A, \blank)[1] \lra \mathbf{L}T(A) \lra A \otimes \blank \lra \Tor_{1}(A, \blank)[2]
\]
in the derived category $D(\Phi)$. Since $\mathbf{L}T(A)$ is a bounded below complex of projectives and the tensor embedding is fully faithful~\cite[Proposition~1.3]{GJ},
\[
\Hom_{D(\Phi)}\big(\mathbf{L}T(A), (N \otimes \blank)[i]\big) \simeq H^{i}\big(\Hom_{\Lambda}(P_{\bullet}, N)\big) = \Ext^{i}(A, N),
\]
while $\Hom_{D(\Phi)}(A \otimes \blank, (N \otimes \blank)[i]) \simeq \mathrm{Pext}^{i}(A, N)$, by~\cite[Proposition~1.3]{GJ}. Applying $\Hom_{D(\Phi)}(\blank, (N \otimes \blank)[i])$ to the triangle gives the long exact sequence. The map $\mathrm{Pext}^{i} \to \Ext^{i}$ is induced by $\mathbf{L}T(A) \to A \otimes \blank$, and comparing a projective resolution of~$A$ with a pure-projective one shows that it is the canonical map. To identify the map $\Ext^{2} \to \Ext^{1}_{\Phi}$, replace $\mathbf{L}T(A)$ by the quasi-isomorphic complex $Q := (P_{1} \otimes \blank \to P_{0} \otimes \blank)$ of the presentation~\eqref{Eq:hom-proj-pres}; the first map of the triangle becomes the inclusion~$j$ of $\Tor_{1}(A, \blank)$ in degree~$1$. As $P_{0} \otimes \blank$ is projective in~$\Phi$, the triangle $(P_{1} \otimes \blank)[1] \to Q \to P_{0} \otimes \blank \to$ gives $\Hom_{D(\Phi)}(Q, (N \otimes \blank)[2]) \simeq \Ext^{1}_{\Phi}(P_{1} \otimes \blank, N \otimes \blank) \simeq \Ext^{1}(P_{1}, N)$, which is identified with $\Ext^{2}(A, N)$ by~$\partial$, and restriction along~$j$ is~$j^{*}$. The identification is compatible with ordinary dimension shifting: the triangle $P_{1} \to P_{0} \to A \to P_{1}[1]$ in $D(\Lambda)$, whose connecting morphism gives $\partial$, is carried by the derived tensor embedding to the triangle $P_{1} \otimes \blank \to P_{0} \otimes \blank \to \mathbf{L}T(A) \to (P_{1} \otimes \blank)[1]$, because $P_{0}$ and~$P_{1}$ are flat, and its rotation is the triangle just used. Hence the map is~$\Theta$, up to the usual sign for rotated triangles.
\end{proof}

The image of the pure extensions has a description in the derived category $D(\Lambda)$ of right modules. A morphism $f : X \to Y$ in $D(\Lambda)$ is a \emph{phantom map} if $fc = 0$ for every morphism $c : C \to X$ from a perfect complex~$C$. The phantom maps form an ideal~$\mathfrak{P}$, and $\mathfrak{P}^{r}$ denotes the ideal of composites of $r$ phantom maps; by means of finite biproducts, a finite sum of such composites is again a composite of $r$ phantom maps, so $\mathfrak{P}^{r}$ is the $r$-th power of~$\mathfrak{P}$ in the usual sense. Christensen proved that if $A$ is a filtered colimit of modules with finite resolutions by finitely generated projectives, then the powers of the phantom ideal on $\Hom_{D(\Lambda)}(A, N[k])$ form the filtration of $\Ext^{k}(A, N)$ defined by pure resolutions; in particular, $\mathfrak{P}^{k}(A, N[k])$ is the image of $\mathrm{Pext}^{k}(A, N)$~\cite[Section~9.1 and Theorem~9.10]{Ch}. The last statement holds without any hypothesis on~$\Lambda$ or~$A$, with a different proof. For a comparison of the pure homological algebra of modules with that of~$D(\Lambda)$, see Bird~\cite{Bi}, who shows that the pure global dimension of $D(\Lambda)$ is at least that of~$\Lambda$ for every ring~\cite[Proposition~4.1]{Bi}.

\begin{proposition}\label{P:phantom-powers}
For modules $A$ and~$N$ and every $r \geq 1$, the image of the canonical map $\mathrm{Pext}^{r}(A, N) \to \Ext^{r}(A, N) = \Hom_{D(\Lambda)}(A, N[r])$ is $\mathfrak{P}^{r}(A, N[r])$.
\end{proposition}

\begin{proof}
Let $r = 1$, and let $\varepsilon : A \to N[1]$ be the class of an extension $0 \to N \to E \to A \to 0$. Represent a perfect complex by a bounded complex~$C$ of finitely generated projectives; a morphism $c : C \to A$ is then given by a homomorphism $C_{0} \to A$ that vanishes on the image of~$C_{1}$, so it factors through the finitely presented module $M = \Cok(C_{1} \to C_{0})$, regarded as a complex concentrated in degree~$0$. If the extension is pure, then $\varepsilon g = 0$ for every $g : M \to A$ with $M$ finitely presented, so $\varepsilon c = 0$, and $\varepsilon$ is phantom. Conversely, let $\varepsilon$ be phantom, let $g : M \to A$ with $M$ finitely presented, and let $C$ be the complex $P_{1} \to P_{0}$ of a presentation $P_{1} \to P_{0} \to M \to 0$ by finitely generated free modules, with its canonical morphism $\pi : C \to M$. Then $\varepsilon g \pi = 0$. As the map $\Ext^{1}(M, N) \to \Hom_{D(\Lambda)}(C, N[1]) = \Cok\big(\Hom(P_{0}, N) \to \Hom(P_{1}, N)\big)$ induced by~$\pi$ is injective, $\varepsilon g = 0$, that is, $g$ lifts to~$E$. Hence the extension is pure.

Let $r > 1$. A pure $r$-extension is a Yoneda product of $r$ pure short exact sequences, so its class is a composite of $r$ phantom maps, by the case $r = 1$. Conversely, let $\varphi \in \mathfrak{P}^{r}(A, N[r])$, say $\varphi = \varphi'\psi$ with $\psi \in \mathfrak{P}^{r-1}(A, X)$ and $\varphi' : X \to N[r]$ phantom. Choose a pure exact sequence $0 \to N \to J \to Q \to 0$ with $J$ pure-injective, for instance the double character module of~$N$, into which $N$ embeds as a pure submodule~\cite[Section~1]{GJ}. Phantom maps into a pure-injective object of a compactly generated triangulated category vanish~\cite[Lemma~1.4]{Kr}, and the stalk complex of a pure-injective module~$J$ is pure-injective in $D(\Lambda)$. Indeed, products and coproducts of stalk complexes are the stalk complexes of the corresponding products and coproducts of modules, and for a pure-injective module the summation map $J^{(I)} \to J$ extends along the canonical map $J^{(I)} \to J^{I}$ for every set~$I$, which is the criterion of~\cite[Theorem~1.8]{Kr}. The extension exists because $J$ is injective over pure embeddings~\cite[Theorem~2.8]{Pre} and $J^{(I)}$ is a pure submodule of~$J^{I}$: tensoring the inclusion with any left module~$Y$ gives a map $J^{(I)} \otimes Y \to J^{I} \otimes Y$ whose composite with the canonical map $J^{I} \otimes Y \to (J \otimes Y)^{I}$ is the injective map $(J \otimes Y)^{(I)} \to (J \otimes Y)^{I}$. Hence the composite of~$\varphi'$ with $N[r] \to J[r]$ is zero, and $\varphi'$ lifts against the connecting morphism $\delta : Q[r-1] \to N[r]$ of the sequence, say $\varphi' = \delta g'$. Then $\varphi = \delta g$ with $g = g'\psi \in \mathfrak{P}^{r-1}(A, Q[r-1])$. By induction, $g$ is the class of a pure $(r-1)$-extension of~$A$ by~$Q$, and splicing it with the pure sequence $0 \to N \to J \to Q \to 0$ gives a pure $r$-extension whose class is~$\varphi$.
\end{proof}

\begin{corollary}\label{C:hom-UCT-phantom}
The sequence~\eqref{Eq:hom-UCT} splits naturally in the coefficient module if and only if the $k$-invariant $\kappa_{n}(\mathbf{C}) : H_{n-1}(\mathbf{C}) \to H_{n}(\mathbf{C})[2]$ is a composite of two phantom maps in $D(\Lambda)$.
\end{corollary}

\begin{proof}
Combine Theorem~\ref{T:hom-UCT-splitting} with Proposition~\ref{P:phantom-powers} for $r = 2$.
\end{proof}

\begin{remark}\label{R:hom-Part-I}
The ``if'' part of Theorem~\ref{T:hom-UCT-splitting} is the argument of~\cite[Section~8]{Dec}, transplanted. There, the sequence~\eqref{Eq:hom-eps-delta} splits because $B_{n-1}$ is projective, and the splitting passes to~\eqref{Eq:hom-UCT} after tensoring. Here, \eqref{Eq:hom-eps-delta} is replaced by its pullback~$E'$ along a projective presentation of~$A$, which splits exactly when $\kappa_{n}(\mathbf{C}) = 0$, and the same reasoning applies. The ``only if'' part shows how far this argument reaches: apart from the pure part of $\kappa_{n}(\mathbf{C})$, which the coefficient functor cannot see, splitting the object is the only source of natural splittings of~\eqref{Eq:hom-UCT}.
\end{remark}

\begin{corollary}\label{C:hom-UCT-sufficient}
The sequence~\eqref{Eq:hom-UCT} splits naturally in the coefficient module in each of the following cases:
\begin{enumerate}[label=\textup{(\alph*)}, leftmargin=*]
\item\label{I:hom-hered} $\Lambda$ is right hereditary;
\item\label{I:hom-proj-bdry} $B_{n-1}$ is projective;
\item\label{I:hom-cotorsion} $H_{n}(\mathbf{C})$ is cotorsion, for instance pure-injective;
\item\label{I:hom-coherent} $\Lambda$ is right coherent and $H_{n-1}(\mathbf{C})$ is finitely presented.
\end{enumerate}
\end{corollary}

\begin{proof}
In each case, $\kappa_{n}(\mathbf{C}) = 0$. In~\ref{I:hom-hered}, $\Ext^{2}_{\Lambda} = 0$. In~\ref{I:hom-proj-bdry}, the sequence~\eqref{Eq:hom-eps-delta} splits. In~\ref{I:hom-cotorsion}, $\Ext^{2}(A, N) \simeq \Ext^{1}(P_{1}, N) = 0$, as $P_{1}$ is flat. In~\ref{I:hom-coherent}, $P_{0}$ and~$P_{1}$ may be chosen finitely generated; over a right coherent ring, $P_{1}$ is then finitely presented, hence projective, being flat, and $\Ext^{2}(A, N) = 0$.
\end{proof}

Case~\ref{I:hom-hered} recovers and extends the splitting result of~\cite[Section~8]{Dec}, from complexes of projectives to flat complexes with flat boundaries, and case~\ref{I:hom-proj-bdry} is the argument used there.

\begin{corollary}\label{C:hom-UCT-exact}
If $\mathrm{Pext}^{2}_{\Lambda}(A, N) = 0$, then~\eqref{Eq:hom-UCT} splits naturally in the coefficient module if and only if $\kappa_{n}(\mathbf{C}) = 0$. This is the case if $H_{n-1}(\mathbf{C})$ is countably presented, or if the ring~$\Lambda$ is countable.
\end{corollary}

\begin{proof}
The first statement is immediate from Theorem~\ref{T:hom-UCT-splitting}. A countably presented module~$A$ is the colimit of a sequence $F_{1} \to F_{2} \to \cdots$ of finitely presented modules, and the telescope sequence $0 \to \bigoplus_{i} F_{i} \to \bigoplus_{i} F_{i} \to A \to 0$ is pure exact with pure-projective terms. Hence $A$ has pure projective dimension at most one, and $\mathrm{Pext}^{2}(A, \blank) = 0$. Over a countable ring, the pure global dimension is at most one~\cite[Propositions~1.1 and~10.5]{GJ}, see also~\cite[Theorem~2.2]{KS} and~\cite[Section~12.P]{Pre}, so every module has pure projective dimension at most one.
\end{proof}

\begin{remark}\label{R:hom-vs-topology}
Theorem~\ref{T:hom-UCT-splitting} is the algebraic counterpart of Theorem~\ref{T:dual-splitting}, and the two arguments match: in both, the tensor functor is not injective, and the splitting comes from splitting the object being tensored, once its $k$-invariant vanishes. In the derived category, the $k$-invariant of a two-stage complex with homology $A$ and~$N$ lies in $\Ext^{2}_{\Lambda}(A, N)$, which vanishes over hereditary rings; this is why no condition appears for complexes over~$\Z$. For spectra, the $k$-invariant of a spectrum with homotopy groups $A'$ and~$B'$ in adjacent degrees lies in $[HA', \Sigma^{2}HB'] \simeq \Hom(A' \otimes \Z/2, B')$, as the argument in the proof of Lemma~\ref{L:k-invariant} shows, using $H_{2}(H\Z) \simeq \Z/2$; there, the obstruction is the Hopf map. In both cases, moreover, the coefficient functor sees only part of the $k$-invariant. In Theorem~\ref{T:dual-splitting}, only the restriction of~$\eta$ to the torsion subgroup matters, because $\Tor(\blank, A) = \Tor(\blank, tA)$, and the condition is that $\eta'_{X}$ be a phantom morphism in the sense of Herzog. In Theorem~\ref{T:hom-UCT-splitting}, the pure part of $\kappa_{n}(\mathbf{C})$ is invisible, and the condition is that $\kappa_{n}(\mathbf{C})$ be pure. Both are phantom-type conditions on the $k$-invariant, in the spirit of Section~\ref{S:phantoms}; by Corollary~\ref{C:hom-UCT-phantom}, purity of $\kappa_{n}(\mathbf{C})$ means precisely that it is a composite of two phantom maps in the derived category.
\end{remark}

\begin{example}\label{EG:pure-kappa}
The $k$-invariant can be nonzero and pure while the $\Tor$ term is nonzero.

(a) Let $I$ be an uncountable set, $R := \prod_{i \in I} \mathbb{F}_{2}$, and $J \subseteq R$ the ideal of elements with countable support. The ring~$R$ is commutative and von Neumann regular, so every $R$-module is flat and every short exact sequence of $R$-modules is pure. The ideal~$J$ is not projective. Indeed, suppose $(x_{\alpha}, f_{\alpha})$ is a dual basis for~$J$. A nonzero homomorphism $f : J \to R$ satisfies $f(e_{i}) \neq 0$ for some coordinate idempotent~$e_{i}$, since $f(e_{i}x) = e_{i}f(x)$. If infinitely many~$f_{\alpha}$ were nonzero, choose distinct $\alpha_{1}, \alpha_{2}, \ldots$ and indices $i_{k}$ with $f_{\alpha_{k}}(e_{i_{k}}) \neq 0$, and let $e \in J$ be the idempotent supported on $\{i_{k}\}$; then $e_{i_{k}} f_{\alpha_{k}}(e) = f_{\alpha_{k}}(e_{i_{k}}) \neq 0$ for all~$k$, which contradicts the finiteness of $\{\alpha : f_{\alpha}(e) \neq 0\}$. So $J$ would be finitely generated, hence generated by a single idempotent with countable support, which is absurd. Choose a free presentation $0 \to N \to P \overset{d}\to J \to 0$, which does not split, and put $A := R/J$. The two-term complex $P \to R$ consists of free modules with flat boundaries, its homology is $N$ and~$A$, and its $k$-invariant is nonzero, since the connecting homomorphism of $0 \to J \to R \to A \to 0$ is an isomorphism $\Ext^{1}(J, N) \to \Ext^{2}(A, N)$ carrying the class of the presentation of~$J$ to the $k$-invariant. As every sequence is pure, the $k$-invariant is pure; it is a nonzero composite of two phantom maps, as in Christensen's example over $k[x,y]$ with $k$ uncountable~\cite[Example~9.15]{Ch}. Here, however, $A$ is flat, so the $\Tor$ term vanishes.

(b) Let $\Lambda := R[t]$, regard $A$ and~$N$ as $\Lambda$-modules on which $t$ acts by zero, and extend the composite $P \to J \subseteq R$ to $d : P[t] \to \Lambda$. Let $\mathbf{C}$ be the complex of free $\Lambda$-modules
\[
P[t] \overset{d_{1}}\lra P[t] \oplus \Lambda \overset{d_{2}}\lra \Lambda,
\qquad
d_{1}(p) = \big(tp, -d(p)\big), \quad d_{2}(p, f) = d(p) + tf,
\]
in degrees $n+1$, $n$, and $n-1$. It is the mapping cone of multiplication by~$t$ on the complex $P[t] \to \Lambda$. Since multiplication by~$t$ is injective in each degree, the canonical map from its mapping cone to the quotient complex is a quasi-isomorphism, and the quotient complex is the complex of~(a), regarded as a complex of $\Lambda$-modules. Hence $H_{n}(\mathbf{C}) = N$, $H_{n-1}(\mathbf{C}) = A$, and the other homology vanishes. The boundaries are flat: $d_{1}$ is injective, so its image is free, and the image of~$d_{2}$ is the kernel of $\Lambda \to A$, which is flat because the sequence $0 \to A[t] \overset{t}\to A[t] \to A \to 0$, with $A[t] = A \otimes_{R} \Lambda$ flat, shows that $A$ has flat dimension at most one over~$\Lambda$. The quasi-isomorphism identifies $\kappa_{n}(\mathbf{C})$ with the class of the $2$-extension $0 \to N \to P \to R \to A \to 0$ of $\Lambda$-modules, whose restriction of scalars along $R \subseteq \Lambda$ is the nonzero $k$-invariant of~(a); so $\kappa_{n}(\mathbf{C}) \neq 0$. Its two short exact pieces are pure over~$\Lambda$: for a $\Lambda$-module~$Y$ on which $t$ acts by zero and a left $\Lambda$-module~$M$, $Y \otimes_{\Lambda} M \simeq Y \otimes_{R} M/tM$, and every sequence of $R$-modules is pure. So $\kappa_{n}(\mathbf{C})$ is pure. Finally, $\Tor^{\Lambda}_{1}(A, \Lambda/t\Lambda) \simeq A \neq 0$, so $A$ is not flat over~$\Lambda$, and the $\Tor$ term of~\eqref{Eq:hom-UCT} is nonzero. By Theorem~\ref{T:hom-UCT-splitting}, the universal coefficient sequence of~$\mathbf{C}$ splits naturally, although its $k$-invariant and its $\Tor$ term are both nonzero. In accordance with Corollary~\ref{C:hom-UCT-exact}, the ring~$\Lambda$ is uncountable. Since $t$ annihilates~$A$, no nonzero direct summand of~$A$ is flat over~$\Lambda$, so the example does not arise from a product of rings.
\end{example}

\section{Universal coefficients for shape homology}\label{S:shape}

Prasolov~\cite{Pr} asked which shape homology theories satisfy the universal coefficient formula
\[
0 \lra h_{n}(X;\Z) \otimes G \lra h_{n}(X;G) \lra \Tor\big(h_{n-1}(X;\Z), G\big) \lra 0
\]
for all abelian groups~$G$, naturally in~$X$ and~$G$. He considered four theories on the strong shape category: pro-homology, with values in abelian pro-groups; strong homology; and their balanced versions, in which the levelwise tensor product of chains with~$G$ is replaced by the tensor product defined through the adjunction of~\cite[Theorem~2.17]{Pr}, and $\Tor$ by its derived functors. All four satisfy the formula for finitely generated~$G$~\cite[Theorem~1.4]{Pr}. For arbitrary~$G$, only balanced pro-homology does~\cite[Theorems~1.5--1.8]{Pr}, and one of the counterexamples depends on set theory. In the sense of this series, however, the universal coefficient theorem holds for all four theories and all coefficient groups: what fails is a fragment. We first state the relevant facts for an arbitrary homological sequence of coefficient functors, and then apply them to Prasolov's theories.

\subsection{Coefficient functors}\label{SS:coefficient-functors}
Let $\mathcal{A}$ be an abelian category with arbitrary coproducts. For an object~$Y$ of~$\mathcal{A}$ and an abelian group~$G$, let $Y \otimes G$ be the object representing $\Hom_{\ab}(G, \Hom_{\mathcal{A}}(Y, \blank))$; it is $\bigoplus_{S} Y$ for $G = \Z^{(S)}$, and in general the cokernel of the map induced by a free presentation of~$G$, as in~\cite[Theorem~2.17]{Pr}. Let $\Tor_{i}(Y, \blank)$ be its left derived functors in the second variable. By a \emph{homological sequence of coefficient functors} we mean additive functors $F_{m} : \ab \to \mathcal{A}$, $m \in \Z$, together with natural long exact sequences
\[
\cdots \lra F_{m}(G') \lra F_{m}(G) \lra F_{m}(G'') \lra F_{m-1}(G') \lra \cdots
\]
for short exact sequences $0 \to G' \to G \to G'' \to 0$. Each~$F_{m}$ is then half-exact, and its fundamental sequences are exact~\cite{Dec}. The homomorphism $G \to \Hom_{\mathcal{A}}(F_{m}(\Z), F_{m}(G))$, $g \mapsto F_{m}(g)$, where $g$ is regarded as a homomorphism $\Z \to G$, corresponds to a natural \emph{pairing} $F_{m}(\Z) \otimes G \to F_{m}(G)$.

\begin{theorem}\label{T:shape-UCT}
Let $(F_{m})$ be a homological sequence of coefficient functors. For every abelian group~$G$, the first row of the left fundamental sequence of~$F_{n}$ is a short exact sequence
\[
0 \lra L_{0}F_{n}(G) \overset{\lambda}\lra F_{n}(G) \lra L_{1}F_{n-1}(G) \lra 0,
\]
natural in~$G$. Here $\lambda$ is the zeroth left-derived transformation, and its cokernel, the quot-stabilization of~$F_{n}$, is identified with the first left satellite $L_{1}F_{n-1} = S_{1}F_{n-1}$ of the neighboring functor. The pairing $F_{n}(\Z) \otimes G \to F_{n}(G)$ is the composition of the canonical map $F_{n}(\Z) \otimes G \to L_{0}F_{n}(G)$ with~$\lambda$.
\end{theorem}

\begin{proof}
Choose a free presentation $0 \to P_{1} \to P_{0} \to G \to 0$. Its long exact sequence contains
\[
F_{n}(P_{1}) \lra F_{n}(P_{0}) \lra F_{n}(G) \lra F_{n-1}(P_{1}) \lra F_{n-1}(P_{0}).
\]
The cokernel of the first map is $L_{0}F_{n}(G)$, which therefore injects into $F_{n}(G)$, and the kernel of the last map is $L_{1}F_{n-1}(G)$, which is also the first left satellite, as $P_{0}$ is projective. Naturality in~$G$ follows from the independence of the presentation. The last statement follows from the naturality of the pairing and the right exactness of~$\otimes$.
\end{proof}

The universal coefficient formula with tensor products and $\Tor$ of the values at~$\Z$ is thus the first row of the fundamental sequence, with its terms identified with $F_{n}(\Z) \otimes G$ and $\Tor_{1}(F_{n-1}(\Z), G)$. The next theorem says when this identification holds.

\begin{theorem}\label{T:sums-criterion}
For a homological sequence of coefficient functors, the following are equivalent:
\begin{enumerate}[label=\textup{(\roman*)}, leftmargin=*]
\item\label{I:sums-UCF} for every~$n$ and every abelian group~$G$, the pairing $F_{n}(\Z) \otimes G \to F_{n}(G)$ is a monomorphism with cokernel naturally isomorphic to $\Tor_{1}(F_{n-1}(\Z), G)$;
\item\label{I:sums-additive} every~$F_{m}$ commutes with direct sums of copies of~$\Z$, that is, the pairing $F_{m}(\Z) \otimes \Z^{(S)} \to F_{m}(\Z^{(S)})$ is an isomorphism for every set~$S$.
\end{enumerate}
More precisely, if $F_{n}$ and~$F_{n-1}$ commute with direct sums of copies of~$\Z$, then the formula of~\ref{I:sums-UCF} holds in degree~$n$; conversely, if it holds in degree~$n$, then $F_{n}$ commutes with them. The formula always holds for finitely generated~$G$. If, moreover, $\mathcal{A} = \ab$, or more generally filtered colimits in~$\mathcal{A}$ exist and are exact, then \ref{I:sums-UCF} and~\ref{I:sums-additive} are equivalent to
\begin{enumerate}[label=\textup{(\roman*)}, leftmargin=*, resume]
\item\label{I:sums-colimits} every~$F_{m}$ commutes with filtered colimits.
\end{enumerate}
\end{theorem}

\begin{proof}
If the pairing is an isomorphism on free groups, then, by naturality, $F_{m}$ and $F_{m}(\Z) \otimes \blank$ agree on free groups and the maps between them. Since $L_{0}$ and~$L_{1}$ are computed from these values, $L_{0}F_{n} \simeq F_{n}(\Z) \otimes \blank$ and $L_{1}F_{n-1} \simeq \Tor_{1}(F_{n-1}(\Z), \blank)$, and Theorem~\ref{T:shape-UCT} becomes the formula. Conversely, for a free group~$G$ the $\Tor$ term vanishes, so the formula says that the pairing is an isomorphism. For finitely generated~$G$, one uses finitely generated free presentations, and finite direct sums are preserved by every additive functor.

Finally, \ref{I:sums-colimits} implies~\ref{I:sums-additive}, because a direct sum is the filtered colimit of its finite subsums. Conversely, assume~\ref{I:sums-UCF}. Both outer terms of the formula commute with filtered colimits. For $Y \otimes \blank$, this holds because it is a left adjoint. For $\Tor_{1}(Y, \blank)$, use the functorial free presentation $0 \to P_{1}(G) \to P_{0}(G) \to G \to 0$, with $P_{0}(G)$ free on the underlying set of~$G$: both $P_{0}$ and~$P_{1}$ commute with filtered colimits, the first because the underlying-set functor preserves filtered colimits and the free abelian group functor preserves all colimits, and the second because filtered colimits are exact in~$\ab$, and $\Tor_{1}(Y, G)$ is the kernel of $Y \otimes P_{1}(G) \to Y \otimes P_{0}(G)$, which commutes with filtered colimits because they are exact in~$\mathcal{A}$. By the five lemma, the middle term commutes with filtered colimits as well, as the formula is natural in~$G$; this is the argument of Kernchen~\cite[Lemma~2.2]{Ke}.
\end{proof}

\subsection{Shape homology}\label{SS:shape-theories}
Fix a space~$X$ and one of Prasolov's four theories~$h$, with values in $\ab$ or in the category of abelian pro-groups, which is abelian~\cite[Proposition~2.10]{Pr} and has arbitrary coproducts~\cite[Example~2.8]{Pr}. Put $F_{m} := h_{m}(X; \blank)$. For balanced pro-homology, $F_{m}(\Z) \otimes G$ is Prasolov's tensor product~\cite[Theorem~2.17]{Pr}, and the pairing is his~\cite[Proposition~1.1]{Pr}.

\begin{lemma}\label{L:shape-long-exact}
For each of the four theories, a short exact sequence $0 \to G' \to G \to G'' \to 0$ of abelian groups induces a long exact sequence of the groups, or pro-groups, $h_{m}(X; \blank)$, natural in~$X$ and in the short exact sequence. Thus $(F_{m})$ is a homological sequence of coefficient functors.
\end{lemma}

\begin{proof}
For pro-homology and strong homology, the singular chain groups of the terms~$X_{i}$ of a strong polyhedral expansion are free, so the sequences
\[
0 \lra C_{*}(X_{i}; G') \lra C_{*}(X_{i}; G) \lra C_{*}(X_{i}; G'') \lra 0
\]
are exact and natural in~$i$. Their homology sequences form a long exact sequence of pro-groups, as kernels and images of level morphisms are computed levelwise~\cite[Proposition~2.10]{Pr}; and since homotopy inverse limits are formed from products of the levels, they preserve these exact sequences, which gives the long exact sequence of strong homology, as in~\cite[Section~5.2]{Pr}.

For balanced pro-homology, the chain pro-groups $C_{*}(X; \Z)$ are quasi-projective, hence flat~\cite[Proposition~2.30]{Pr}, so $0 \to C_{*}(X;\Z) \otimes G' \to C_{*}(X;\Z) \otimes G \to C_{*}(X;\Z) \otimes G'' \to 0$ is a short exact sequence of complexes of pro-groups, and its homology sequence is the required one~\cite[Proposition~2.10]{Pr}.

For balanced strong homology, one must pass from complexes of pro-groups to pro-objects of complexes, on which homotopy limits are defined~\cite[Definition~3.12]{Pr}. By the simultaneous level representation of finite diagrams without loops in pro-categories~\cite[Appendix]{AM}, see also~\cite{Is}, the morphisms $u : C_{*}(X;\Z) \otimes G' \to C_{*}(X;\Z) \otimes G$ and $v : C_{*}(X;\Z) \otimes G \to C_{*}(X;\Z) \otimes G''$ of pro-complexes can be represented by level morphisms over a common index category, with $vu = 0$ levelwise, after a further reindexing if necessary. Let~$K$ be the levelwise mapping cone of~$u$; then $v$ induces a morphism of pro-complexes $K \to C_{*}(X;\Z) \otimes G''$. By the balanced pro-homology case and the five lemma, it induces an isomorphism of pro-homology, hence of the $E_{2}$-terms of the spectral sequences of~\cite[Theorem~3.15]{Pr}, and therefore an isomorphism of the homology of homotopy limits~\cite[Theorem~3.15(5)]{Pr}. As homotopy limits are formed levelwise from products, they carry~$K$ to the mapping cone of the homotopy limit of~$u$, up to the standard sign isomorphism, and its homology sequence gives the required long exact sequence. The same levelling applies to morphisms of short exact sequences of coefficient groups and to the diagrams induced by morphisms of inverse systems, and the mapping cone is functorial on such diagrams. In all four cases, the construction is therefore natural on inverse systems of polyhedra and descends to the strong shape category by~\cite[Theorem~2.16 and Proposition~4.10]{Pr}, which gives naturality in~$X$.
\end{proof}

\begin{corollary}\label{C:shape}
For each of the four theories, Theorem~\ref{T:shape-UCT} holds: the fundamental sequences of the coefficient functors are exact, and their first rows are natural short exact sequences $0 \to L_{0}F_{n}(G) \to h_{n}(X; G) \to L_{1}F_{n-1}(G) \to 0$ for all abelian groups~$G$. The theory satisfies Prasolov's universal coefficient formula for all~$G$ if and only if every coefficient functor $h_{m}(X; \blank)$ commutes with direct sums of copies of~$\Z$, and it always satisfies it for finitely generated~$G$.
\end{corollary}

\begin{proof}
Combine Lemma~\ref{L:shape-long-exact} with Theorems~\ref{T:shape-UCT} and~\ref{T:sums-criterion}. Naturality in~$X$ holds because the long exact sequences are natural in~$X$.
\end{proof}

The last statement recovers~\cite[Theorem~1.4]{Pr}.

\begin{example}\label{EG:shape-counterexamples}
All of Prasolov's counterexamples~\cite[Sections~5.4--5.6]{Pr} use a free, countably generated group~$G$, so they test exactly the condition of Theorem~\ref{T:sums-criterion}. For such~$G$, the fundamental sequence holds trivially, with $L_{0}F_{n}(G) \simeq F_{n}(G)$ and $L_{1}F_{n-1}(G) = 0$, while the identification of $L_{0}F_{n}(G)$ with the tensor product fails. Let $X_{k}$, $k \geq 1$, be the Hawaiian earring of $k$-spheres, a shrinking wedge of countably many $k$-spheres, and let $P(G)$ denote the pro-group $G \leftarrow G \oplus G \leftarrow G \oplus G \oplus G \leftarrow \cdots$ \cite[Definition~5.1]{Pr}.
\begin{enumerate}[label=\textup{(\alph*)}, leftmargin=*]
\item Strong homology: $h_{k}(X_{k};G) \simeq \prod_{\omega} G$, while $h_{k}(X_{k};\Z) \otimes G \simeq (\prod_{\omega}\Z) \otimes G$, and the pairing is not onto~\cite[Section~5.5]{Pr}.
\item Pro-homology: $h_{k}(X_{k};G) = P(G)$, while $h_{k}(X_{k};\Z) \otimes G$ is the coproduct of countably many copies of~$P(\Z)$ in the category of pro-groups, which differs from~$P(G)$~\cite[Section~5.4]{Pr}.
\item Balanced strong homology, for $k \geq 2$: in degree $k-1$, the value on~$G$ is $\lim^{1}$ of that coproduct, nonzero under the assumption $\mathfrak{d} = \aleph_{1}$, while $h_{k-1}(X_{k};\Z) = 0$~\cite[Section~5.6.1]{Pr}; a counterexample in ZFC uses a space of Marde\v{s}i\'c~\cite[Section~5.6.2]{Pr}.
\end{enumerate}
Balanced pro-homology satisfies the condition of Theorem~\ref{T:sums-criterion} by construction, because its chains are the tensor product of the integral chains with~$G$, which commutes with colimits~\cite[Theorem~2.17]{Pr}, and homology commutes with coproducts of pro-complexes~\cite[Proposition~2.11]{Pr}. Prasolov's proof of the formula in that case~\cite[Theorem~2.37]{Pr} is the homology universal coefficient theorem of~\cite[Section~8]{Dec}, with quasi-projective pro-groups in place of projective modules.
\end{example}

\begin{remark}\label{R:shape-two-tensors}
For pro-homology, $L_{0}F_{n}(G)$ is the levelwise, or weak, tensor product $(H_{n}(X_{i};\Z) \otimes G)_{i}$~\cite[Definition~2.19]{Pr}, so Corollary~\ref{C:shape} is a universal coefficient theorem with the weak tensor product and the levelwise $\Tor$, valid for all~$G$. Prasolov's tensor product is the colimit-preserving extension of $F_{n}(\Z) \otimes \blank$ from~$\Z$, while $L_{0}F_{n}$ is determined by the values of~$F_{n}$ on all free groups, compare Proposition~\ref{P:Kan}; the formula asks the two extensions to agree. The obstruction, the failure of the coefficient functor to commute with infinite direct sums, is invisible on finitely generated coefficient groups, just as the pure part of the $k$-invariant in Theorem~\ref{T:hom-UCT-splitting} is invisible on finitely presented modules.
\end{remark}

\begin{remark}\label{R:shape-colimit}
Kernchen~\cite{Ke} anticipated the equivalence of~\ref{I:sums-UCF} and~\ref{I:sums-colimits} in Theorem~\ref{T:sums-criterion}, for homology theories on pointed compact metric spaces~\cite[Lemma~2.2]{Ke}, and showed that two functors $\ab \to \ab$ that commute with filtered colimits and agree on finitely generated groups agree everywhere~\cite[Lemma~2.4]{Ke}. Hence, for strong homology, the colimit extension~\cite[Section~10]{MR-1}
\[
\widehat{h}_{n}(X;G) := \varinjlim_{G_{\alpha}} h_{n}(X;G_{\alpha}),
\]
over the finitely generated subgroups $G_{\alpha} \subseteq G$, is strong shape invariant, agrees with~$h_{n}$ on finitely generated groups, and satisfies the formula for all~$G$: these are the three properties Prasolov required of a balanced theory~\cite[Section~0]{Pr}. It is, up to natural isomorphism, the only theory with values in~$\ab$ that agrees with~$h$ on finitely generated coefficient groups and satisfies the formula for all~$G$. In Kernchen's setting, Steenrod--Sitnikov homology on compact metric spaces, his results identify the colimit extension with Borel--Moore homology in the sense of~\cite{BM}, with compact supports, which on compact spaces are all closed supports: Borel--Moore homology satisfies the formula for all~$G$~\cite[Theorem~3.7]{BM} and agrees with Steenrod--Sitnikov homology for finitely generated coefficient groups~\cite[Sätze~4.2 and~4.3]{Ke}. On compact metric spaces, strong homology agrees with Steenrod--Sitnikov homology, so this also describes~$\widehat{h}$ there. What $\widehat{h}$ gives up is the wedge, or cluster, axiom
\[
h_{q}\Big(\mathrm{Cl}\bigvee_{i} X_{i};G\Big) \simeq \prod_{i} h_{q}(X_{i};G):
\] for the Hawaiian earring, $\widehat{h}_{k}(X_{k};G) = (\prod_{\omega}\Z) \otimes G$ rather than $\prod_{\omega} G$. This is unavoidable: a homology theory on pointed compact metric spaces that satisfies the formula for all~$G$ and the wedge axiom is trivial~\cite[Satz~2]{Ke}. The key step~\cite[Lemma~3.1]{Ke} shows that a theory whose wedge maps are surjective and whose coefficient functors commute with countable direct sums vanishes, so the wedge axiom forces exactly the failure of~\ref{I:sums-additive} in Theorem~\ref{T:sums-criterion}.
\end{remark}

\section{Fundamental sequences vs spectral sequences}\label{S:spectral}

The traditional route to a universal coefficient theorem is a spectral sequence: Grothendieck's spectral sequence of a composite functor~\cite{Gr}, or one of its relatives, such as the universal coefficient spectral sequence of a complex~\cite[Chapter~5]{We}. In this section, we compare that route with fundamental sequences in four respects: the hypotheses each needs, the identification of terms where both apply, the functors each can handle, and extension problems.

\subsection{Hypotheses}\label{SS:spectral-hypotheses}
Let $\mathbf{C}$ be a complex of projective right $\Lambda$-modules that is bounded below, and let $N$ be a right module. There is a universal coefficient spectral sequence
\begin{equation}\label{Eq:UCSS}
E_{2}^{p,q} = \Ext^{p}_{\Lambda}\big(H_{q}(\mathbf{C}), N\big) \Longrightarrow H^{p+q}\big(\Hom_{\Lambda}(\mathbf{C}, N)\big)
\end{equation}
\cite[Chapter~5]{We}. It collapses to short exact sequences when the homology modules $H_{q}(\mathbf{C})$ have projective dimension at most one, in particular over a right hereditary ring. Grothendieck's spectral sequence for a composite $G \circ F$ of left exact functors between abelian categories with enough injectives needs $F$ to carry injectives to $G$-acyclic objects~\cite{Gr}, \cite[Section~5.8]{We}. Fundamental sequences need no composite and no acyclicity condition: they exist for every additive functor on an abelian category with enough projectives or injectives, and in the settings treated in this series where a subcategory plays the role of projectives (Section~\ref{S:functors}); they are exact for half-exact functors, and for an arbitrary functor their homology is concentrated at the derived functors~\cite{Dec}. In particular, the right fundamental sequence of $H^{n}(\mathbf{C}, \blank)$ exists for an arbitrary complex~$\mathbf{C}$, with zeroth right-derived functor $\Hom(H_{n}(\mathbf{C}), \blank)$ and right-derived functors $\Ext^{i}(H_{n}(\mathbf{C}), \blank)$~\cite[Section~5]{Dec}.

\subsection{The dictionary}\label{SS:spectral-dictionary}
Where both apply, they give the same sequence, and the fundamental sequence names its terms.

\begin{proposition}\label{P:spectral-dictionary}
Let $\Lambda$ be right hereditary, and let $\mathbf{C}$ be a bounded below complex of projective right modules. The spectral sequence~\eqref{Eq:UCSS} collapses to short exact sequences
\[
0 \lra \Ext^{1}\big(H_{n-1}(\mathbf{C}), N\big) \lra H^{n}\big(\Hom(\mathbf{C}, N)\big) \lra \Hom\big(H_{n}(\mathbf{C}), N\big) \lra 0,
\]
and each of them is the first row of the right fundamental sequence of $H^{n}(\mathbf{C}, \blank)$: the edge map is the zeroth right-derived transformation~$\rho$, and its kernel is the sub-stabilization of $H^{n}(\mathbf{C}, \blank)$.
\end{proposition}

\begin{proof}
As $\Lambda$ is right hereditary, $E_{2}^{p,q} = 0$ for $p \geq 2$, and the spectral sequence collapses to the displayed sequences. For an injective module~$I$, the functor $\Hom(\blank, I)$ is exact, so $H^{n}(\mathbf{C}, I) = \Hom(H_{n}(\mathbf{C}), I)$. Computing the zeroth right-derived functor from the beginning $0 \to N \to I^{0} \to I^{1}$ of an injective coresolution therefore gives $R^{0}\big(H^{n}(\mathbf{C}, \blank)\big)(N) = \Hom(H_{n}(\mathbf{C}), N)$, and $\rho_{N}$ is induced by $N \to I^{0}$; that is, $\rho_{N}$ evaluates a cocycle on cycles. This is also the edge map of~\eqref{Eq:UCSS}~\cite[Chapter~5]{We}. Hence the kernel of the edge map is the kernel of~$\rho$, which is the sub-stabilization. It remains to compare the maps from $\Ext^{1}(H_{n-1}(\mathbf{C}), N)$. As $\Lambda$ is right hereditary, the cycles and boundaries of~$\mathbf{C}$ are projective, so $\Ext^{1}(H_{n-1}(\mathbf{C}), N)$ is the cokernel of $\Hom(Z_{n-1}, N) \to \Hom(B_{n-1}, N)$, and the inclusion in the fundamental sequence sends the class of $f : B_{n-1} \to N$ to the class of the cocycle $f d_{n} : C_{n} \to N$~\cite[Section~5]{Dec}. In the double complex $\Hom(C_{q}, I^{p})$, where $N \to I^{\bullet}$ is an injective coresolution, extend the composite of~$f$ with $N \to I^{0}$ to a homomorphism $a : C_{n-1} \to I^{0}$. The restriction of $d_{I}a$ to~$Z_{n-1}$ vanishes on~$B_{n-1}$ and represents the corresponding element of $E_{2}^{1,n-1}$, and in the total complex the cocycle $f d_{n}$ differs from this representative by a coboundary, up to sign. Hence the two inclusions agree, up to sign.
\end{proof}

Thus, for bounded below complexes of projectives over right hereditary rings, where both approaches apply, the spectral sequence produces the first row of the fundamental sequence, with the same maps, up to the conventional sign. The fundamental sequence adds the meaning of the terms, the description of the action of ideals on the middle term (Lemma~\ref{L:ideal-action}), and the higher rows.

\subsection{Beyond the derived category: acyclic complexes and complete resolutions}\label{SS:complete-resolutions}
An acyclic complex is zero in the derived category, but the cohomology of its $\Hom$ complex need not vanish. Fundamental sequences see this information; the universal coefficient spectral sequence does not.

\begin{proposition}\label{P:acyclic-complex}
Let $\mathbf{C}$ be an acyclic complex of projective right modules, and put $F^{n} := H^{n}(\Hom(\mathbf{C}, \blank))$. Then:
\begin{enumerate}[label=\textup{(\alph*)}, leftmargin=*]
\item every right-derived functor of~$F^{n}$, including the zeroth, vanishes, so $F^{n}$ coincides with its sub-stabilization; in particular, $F^{n}$ vanishes on injective modules;
\item $S^{1}F^{n} \simeq F^{n+1} \simeq \Ext^{1}(C_{n}/B_{n}, \blank) \simeq \Ext^{1}(B_{n-1}, \blank)$;
\item the functors $F^{n}$ all vanish if and only if $\mathbf{C}$ is contractible.
\end{enumerate}
Thus all the derived functors of~$F^{n}$ vanish, while its iterated satellites $S^{i}F^{n} \simeq F^{n+i}$ need not.
\end{proposition}

\begin{proof}
(a) By~\cite[Section~5]{Dec}, the zeroth right-derived functor of~$F^{n}$ is the functor $\Hom(H_{n}(\mathbf{C}), \blank)$, and its right-derived functors are the functors $\Ext^{i}(H_{n}(\mathbf{C}), \blank)$; all of them vanish because $\mathbf{C}$ is acyclic. If the zeroth right-derived functor of a functor vanishes, then the functor coincides with its sub-stabilization, and it vanishes on injectives, on which~$\rho$ is an isomorphism. (b) As~$\mathbf{C}$ consists of projectives, \cite[Lemma~5.3 and Proposition~5.4]{Dec} give isomorphisms $S^{1}F^{n} \simeq \ov{F^{n+1}} \simeq \Ext^{1}(C_{n}/B_{n}, \blank)$, and $\ov{F^{n+1}} = F^{n+1}$ by~(a). Finally, $C_{n}/B_{n} \simeq B_{n-1}$ because $\mathbf{C}$ is exact. (c) If $\mathbf{C}$ is contractible, so is $\Hom(\mathbf{C}, N)$. Conversely, by~(b), $F^{n+1}(B_{n}) \simeq \Ext^{1}(B_{n-1}, B_{n})$ contains the class of $0 \to B_{n} \to C_{n} \to B_{n-1} \to 0$; if all the~$F^{n}$ vanish, these sequences split, and $\mathbf{C}$ is contractible.
\end{proof}

Since $\mathbf{C}$ is acyclic, it is zero in the derived category~$D(\Lambda)$, so that $\mathbf{R}\Hom(\mathbf{C}, N) = 0$. A universal coefficient spectral sequence constructed in the derived category, whose $E_{2}$-term $\Ext^{p}(H_{q}(\mathbf{C}), N)$ vanishes, therefore has a zero target and cannot recover the nonzero cohomology of $\Hom(\mathbf{C}, N)$; note that the spectral sequence~\eqref{Eq:UCSS} itself does not apply, since a noncontractible acyclic complex of projectives is not bounded below. The functor~$F^{n}$ is defined by the complex itself, in the homotopy category, and by Proposition~\ref{P:acyclic-complex}(c) the family of functors~$F^{n}$ is not identically zero whenever $\mathbf{C}$ is not contractible; by~(b), $F^{n+1} = 0$ if and only if $B_{n-1}$ is projective. This information is discarded by the passage to the derived category; the fundamental sequence retains it. An acyclic complex is K-projective only if it is contractible; in particular, a noncontractible acyclic complex of projectives is not K-projective. Spectral sequences designed specifically for Tate cohomology are, of course, not excluded by this argument.

\begin{example}\label{EG:complete-resolution}
Let $\mathbf{C}$ be a complete resolution of a module~$M$, that is, an acyclic complex of projective modules that agrees in nonnegative degrees with a projective resolution of~$M$, so that $M \simeq C_{0}/B_{0}$; assume that $\mathbf{C}$ is not contractible. The standard example is the complete resolution of the trivial module~$\Z$ over the group ring of a finite group~$G$~\cite[Chapter~VI, Section~3]{Br}. The cohomology $H^{n}(\Hom(\mathbf{C}, N))$ is the Tate cohomology defined by~$\mathbf{C}$; for this standard example, it is $\widehat{H}^{n}(G; N)$, and, for instance, $\widehat{H}^{0}(G; \Z) \simeq \Z/\lvert G \rvert$~\cite[Chapter~VI, Section~4]{Br}. Over an arbitrary ring, a theory of Tate cohomology independent of the choice of~$\mathbf{C}$ needs further conditions, such as total acyclicity; the statements below concern the chosen complex. By Proposition~\ref{P:acyclic-complex}, the functor $\widehat{\Ext}{}^{n}(M, \blank) := H^{n}(\Hom(\mathbf{C}, \blank))$ coincides with its sub-stabilization, and
\[
\widehat{\Ext}{}^{n+1}(M, \blank) \simeq \Ext^{1}(\Omega^{n}M, \blank)
\]
for every integer~$n$, negative degrees included, where $\Omega^{n}M := B_{n-1}$ is the $n$th syzygy module of~$M$ for $n \geq 0$ and a cosyzygy module of~$M$ for $n < 0$. Thus the fundamental sequence recovers Tate cohomology in all degrees, in terms of the syzygy and cosyzygy modules of the complete resolution, while a universal coefficient spectral sequence constructed in the derived category has the zero target $\mathbf{R}\Hom(\mathbf{C}, N) = 0$.
\end{example}

\subsection{Functors that are not derived functors of a composite}\label{SS:spectral-scope}
A spectral sequence of Grothendieck type computes the derived functors of a composite. Many of the functors in this paper are not of that form.

\begin{remark}\label{R:spectral-scope}
Hilton's functor $\pi_{n}(\blank; B)$ lives on the homotopy category of Moore spaces, which is not abelian, and it is not, in general, a functor of the coefficient group; no Grothendieck spectral sequence can be set up for it directly, in the usual formulation for abelian categories. The universal coefficient spectral sequences available for spectra, such as Christensen's~\cite[Theorem~7.11]{Ch}, are conditionally convergent and have $E_{2}$-terms $\Ext$ over the graded ring of stable homotopy groups of spheres, not over~$\Z$. Hilton's sequence, with $\Hom$ and~$\Ext$ over~$\Z$, comes from the fundamental sequence on~$\cM_{n}$, relative to wedges of spheres of the single dimension~$n$ (Theorem~\ref{T:UCT} and Proposition~\ref{P:Kan}). For shape homology, Prasolov computes strong homology by a spectral sequence whose $E_{2}$-term consists of derived limits of pro-homology~\cite[Theorem~3.15]{Pr}. That spectral sequence computes the groups, but it does not explain why the traditional universal coefficient formula fails; Theorems~\ref{T:shape-UCT} and~\ref{T:sums-criterion} do.
\end{remark}

\subsection{Extension problems}\label{SS:spectral-extensions}
A suitably convergent spectral sequence determines its target up to extensions. Fundamental sequences, together with the ideal-action lemma and the identification of the obstruction, provide additional information about the extension problems that arise in this paper; in some cases, they determine the extension class itself.

\begin{remark}\label{R:spectral-extensions}
(a) For the mod~$2$ Moore space $B = M(\Z/2, n)$, the group $[B, B]$ is an extension of $\Hom(\Z/2, \Z/2) \simeq \Z/2$ by $\Ext(\Z/2, \Z/2) \simeq \Z/2$, and a spectral sequence that computes it from homology leaves open whether the extension splits. The fundamental sequence does not decide this by itself either: a square-zero ideal and its action do not determine an additive extension, as $\Z/4$ and $\mathbb{F}_{2}[\varepsilon]/(\varepsilon^{2})$ show. What it does, with Lemma~\ref{L:ideal-action} and Theorem~\ref{T:chi}, is identify the structure of the extension: the ideal $\cI(B, B) \simeq \Z/2$, which contains $2 \cdot \id_{B}$, is generated by the composition of the collapse map, the Hopf map, and the inclusion of the bottom cell. That $2 \cdot \id_{B}$ is this nonzero element, so that $[B, B] \simeq \Z/4$, is the known fact recalled in Example~\ref{EG:mod-2}.
(b) Theorem~\ref{T:hom-UCT-splitting} computes the class of the homology universal coefficient extension: it is $\Theta(\kappa_{n}(\mathbf{C}))$. Here the fundamental sequence does determine the extension.
(c) Descent and natural splitting, as in Theorems~C, D, and~E, are questions about naturality, which the associated graded object of a filtration does not record.
\end{remark}

\clearpage
\subsection{Comparison}\label{SS:spectral-comparison}
Table~\ref{Tb:comparison} collects the comparison.

\begin{table}[H]
\centering
\footnotesize
\renewcommand{\arraystretch}{1.25}
\begin{tabular}{@{}>{\raggedright\arraybackslash}p{0.17\textwidth}>{\raggedright\arraybackslash}p{0.385\textwidth}>{\raggedright\arraybackslash}p{0.385\textwidth}@{}}
\toprule
& Spectral Sequences & Fundamental Sequences \\
\midrule
Functors & Derived functors of a composite of left exact functors, or the cohomology of $\Hom(\mathbf{C}, \blank)$ for a suitable complex~$\mathbf{C}$ & Every additive functor on a category with enough projectives or injectives, or with a subcategory in their role, as in Section~\ref{S:functors} \\
\midrule[0.25pt]
Hypotheses & Grothendieck's: enough injectives, and injectives go to acyclic objects; for a complex: boundedness; convergence & None beyond the resolutions; exact for half-exact functors, with homology only at the derived functors otherwise~\cite{Dec} \\
\midrule[0.25pt]
Categories & Abelian categories; also triangulated categories with a homological ideal or a projective class~\cite{Ch, MN} & Abelian categories, and non-abelian ones with a subcategory in the role of projectives, such as the homotopy category~$\cM_{n}$ of Moore spaces, with wedges of $n$-spheres in that role (Proposition~\ref{P:Kan}) \\
\midrule[0.25pt]
The universal coefficient sequence & Obtained from a collapse, for instance over a hereditary ring & The first row; for bounded below complexes of projectives over right hereditary rings, where both apply, the same sequence with the same maps, up to sign (Proposition~\ref{P:spectral-dictionary}) \\
\midrule[0.25pt]
Meaning of the terms & $E_{2}$-terms and edge maps & Zeroth derived functor, stabilization, satellite of the neighboring functor \\
\midrule[0.25pt]
Extensions & The target only up to extensions, when the spectral sequence converges & The extension class of the homology universal coefficient sequence identified (Theorem~\ref{T:hom-UCT-splitting}); for Moore spaces, the structure of the known extension (Theorem~\ref{T:chi}) \\
\midrule[0.25pt]
Descent and natural splitting & Not determined by the associated graded object alone & Criteria (Theorems~C, D, and~E) \\
\midrule[0.25pt]
Hilton's theorem & Grothendieck's construction does not apply: it requires functors between abelian categories, and Hilton's functor is not one; for spectra, $E_{2}$ over the stable stems (Remark~\ref{R:spectral-scope}) & Theorem~A, on~$\cM_{n}$ \\
\midrule[0.25pt]
Shape homology & Relates strong homology to derived limits of pro-homology~\cite[Theorem~3.15]{Pr} & Natural exact sequences that compute the groups up to extension (Theorem~\ref{T:shape-UCT}) and, in addition, explain the failure of the traditional formula (Theorem~\ref{T:sums-criterion}) \\
\midrule[0.25pt]
Complete resolutions & $E_{2} = 0$ and the derived target is zero; nonzero Tate cohomology cannot be recovered & Recovers Tate cohomology in all degrees (Proposition~\ref{P:acyclic-complex} and Example~\ref{EG:complete-resolution}) \\
\bottomrule
\end{tabular}
\caption{Spectral Sequences vs Fundamental Sequences.}\label{Tb:comparison}
\end{table}

\section*{Acknowledgments}

Example~\ref{EG:pure-kappa} and several improvements are due to reports on earlier versions of this paper by ChatGPT (\mbox{OpenAI}). Claude (Anthropic) assisted throughout the research and the preparation of the manuscript.

\end{document}